\documentclass[11pt,a4paper]{article}

\usepackage[T1]{fontenc}
\usepackage[utf8]{inputenc}
\usepackage{lmodern}
\usepackage[margin=1in]{geometry}
\usepackage{amsmath,amssymb,amsthm,mathrsfs}
\usepackage{microtype,enumitem,array}
\usepackage{xcolor}
\usepackage{tikz}
\usepackage[numbers,sort&compress]{natbib}
\usepackage[hidelinks]{hyperref}

\ExplSyntaxOn
\seq_new:N \l__bib_surnames_seq
\prop_new:N \l__bib_entries_prop
\cs_new_protected:Npn \__bib_collect:nn #1#2
  {
    \prop_get:NnNTF \l__bib_entries_prop {#1} \l_tmpa_tl
      { \tl_put_right:Nn \l_tmpa_tl {#2} }
      {
        \seq_put_right:Nn \l__bib_surnames_seq {#1}
        \tl_set:Nn \l_tmpa_tl {#2}
      }
    \prop_put:NnV \l__bib_entries_prop {#1} \l_tmpa_tl
  }
\NewDocumentCommand \ByFirstAuthor {m +m}
  { \exp_args:Nf \__bib_collect:nn { \str_lowercase:n {#1} } {#2} }
\NewDocumentCommand \PrintByFirstAuthor {}
  {
    \seq_sort:Nn \l__bib_surnames_seq
      {
        \str_compare:nNnTF {##1} > {##2}
          { \sort_return_swapped: } { \sort_return_same: }
      }
    \seq_map_inline:Nn \l__bib_surnames_seq
      { \prop_item:Nn \l__bib_entries_prop {##1} }
  }
\ExplSyntaxOff

\theoremstyle{plain}
\newtheorem{theorem}{Theorem}[section]
\newtheorem{proposition}[theorem]{Proposition}
\newtheorem{lemma}[theorem]{Lemma}
\newtheorem{corollary}[theorem]{Corollary}
\theoremstyle{definition}
\newtheorem{remark}[theorem]{Remark}

\newcommand{\cC}{\mathcal{C}}
\newcommand{\cE}{\mathscr{E}}
\newcommand{\cF}{\mathcal{F}}
\newcommand{\eps}{\varepsilon}
\newcommand{\one}{\mathbf{1}}
\newcommand{\diam}{\operatorname{diam}}
\newcommand{\LL}{\mathbb{L}}
\newcommand{\ZZ}{\mathbb{Z}}
\newcommand{\EE}{\mathbb{E}}
\newcommand{\PP}{\mathbb{P}}
\newcommand{\ff}{\varnothing}
\newcommand{\Kc}{K_c(d)}
\newcommand{\Kcs}{K_c(d-1)}
\newcommand{\Jsp}{J_{\mathrm{sp}}}
\newcommand{\Slab}{\mathbb{S}}
\DeclareMathOperator{\artanh}{artanh}

\usepackage{titling}
\allowdisplaybreaks

\numberwithin{equation}{section}
\setlist{topsep=4pt,itemsep=3pt,parsep=0pt}
\allowdisplaybreaks[2]
\newcommand{\proofcase}[1]{\par\medskip\noindent
  \textbf{\boldmath #1}\par\nobreak\smallskip\noindent\ignorespaces}
\newcommand{\proofstep}[1]{\par\smallskip\noindent
  \emph{#1}\enspace\ignorespaces}

\title{
{ The Semi-Infinite Ising Model Revisited:\\ Sharpness of the Surface Phase Transition and \\Exponential Decay of Truncated Correlations off Criticality}}
\author{Hao Ge\thanks{Beijing International Center for Mathematical Research, Peking University, \href{mailto:haoge@pku.edu.cn}{haoge@pku.edu.cn}} \and Xinyi Li\thanks{Beijing International Center for Mathematical Research, Peking University, \href{mailto:xinyili@bicmr.pku.edu.cn}{xinyili@bicmr.pku.edu.cn}} \and Wenjiu Mei\thanks{School of Mathematical Sciences, Peking University, \href{mailto:meiwen9@outlook.com}{meiwen9@outlook.com}} \and Aoteng Xia\thanks{School of Mathematics and Statistics, Central South University, \href{mailto:xiaaoteng@csu.edu.cn}{xiaaoteng@csu.edu.cn}}}
\date{\today}

\begin{document}
\maketitle
\vspace{-2em}
\begin{abstract}
Consider the ferromagnetic
Ising model on the semi-infinite lattice $\ZZ^{d-1}\times\ZZ_{\ge0}$ in dimensions $d\ge3$,
with coupling constant $J$ between
neighbouring spins in the boundary layer and coupling constant $K$ on all other
edges. In the 1980s, Fr\"ohlich and Pfister studied various aspects of this model in a series of two papers~\cite{FP87-1,FP87-2}. In this work, we prove  the sharpness of the surface phase transition and show that truncated correlations decay exponentially
for all $J,K>0$, away from
the bulk critical line $K=K_c(d)$ and the surface transition curve $J=J_c(K)$, where $K_c(d)$ denotes the critical coupling constant for the Ising model on $\mathbb Z^d$, and $J_c(K)$ is the critical surface coupling constant for fixed $K$.
This confirms the physical expectation that the correlation length is finite throughout the off-critical phases~\cite{Diehl86}.
We also prove that
$K\mapsto J_c(K)$ is locally bi-Lipschitz on $(0,K_c(d))$ and that $J_c(K)=\Kcs -K^3+O(K^4)$ as $K\downarrow 0$.
\end{abstract}




\section{Introduction}\label{sec1}

\subsection{The semi-infinite Ising model}\label{sec:1.1}

The surface and the interior of a material can undergo separate magnetic phase
transitions. Experiments on a nickel--aluminium alloy~\cite{Polak1995},
CoAl~\cite{Rose2007}, CrSBr~\cite{Guo2024}, and $\beta$-UTe$_3$~\cite{Thomas2026}
indicate that surface spins can order while the bulk remains disordered.
Assuming that the surface coupling constant is sufficiently large relative
to its bulk value, Mills~\cite[p.~4424]{M73} showed within mean-field theory
that the surface can order before the bulk. This assumption is consistent
with analyses of experimental data suggesting a larger effective coupling
constant at the surface than in the bulk
(see \cite[p.~384, Eq.~(2)]{Polak1996} and \cite[p.~5]{Thomas2026}).


Going beyond mean-field theory, Binder and Hohenberg~\cite{BH74}
used high-temperature series expansions to study surface ordering in an Ising model on a semi-infinite lattice with nearest-neighbour interactions, in which the coupling constant for bonds within the surface layer may differ from its bulk value. They also developed a scaling theory of surface critical
behaviour~\cite{BH72,BH74}.

Set $\LL=\ZZ^{d-1}\times\ZZ_{\ge0}$ and
$\Sigma=\ZZ^{d-1}\times\{0\}$. For a finite set $\Lambda\subseteq\LL$,
let $\mathscr S_\Lambda=\{-1,+1\}^{\Lambda}$.
Given exterior spins $\xi\in\{-1,+1\}^{\LL\setminus\Lambda}$,
the finite-volume Hamiltonian is
\begin{equation}\label{def:Hamiltonian}
\begin{aligned}
 H_{\Lambda;J,K}^{\xi}(\sigma)
 =&-\hspace{-0.1cm}J\hspace{-0.05cm}\left[\sum_{\substack{\{x,y\}\subseteq\Lambda\cap\Sigma\\x\sim y}}
          \hspace{-0.1cm}\sigma_x\sigma_y+\hspace{-0.2cm}\sum_{\substack{x\in\Lambda\cap\Sigma,y\in\Sigma\setminus\Lambda\\ x\sim y}}
          \hspace{-0.2cm}\sigma_x\xi_y\right]\hspace{-0.1cm}-\hspace{-0.1cm}K\hspace{-0.05cm}\left[\sum_{\substack{\{x,y\}\subseteq\Lambda\\
                       \{x,y\}\nsubseteq\Sigma,x\sim y}}\hspace{-0.2cm}\sigma_x\sigma_y
    +\hspace{-0.2cm}\sum_{\substack{x\in\Lambda,\ y\in\LL\setminus\Lambda\\
                       \{x,y\}\nsubseteq\Sigma,x\sim y}}\hspace{-0.2cm}\sigma_x\xi_y\right]\hspace{-0.1cm},
\end{aligned}
\end{equation}
where $J,K\ge0$ are the surface and bulk coupling constants,
respectively. The associated Gibbs measure, partition function and expectation are
\begin{equation}\label{eq:finite-volume-Gibbs}
\begin{aligned}
 \mu_{\Lambda;J,K}^{\xi}(\sigma)
 &=\frac{\exp\{-H_{\Lambda;J,K}^{\xi}(\sigma)\}}
          {Z_{\Lambda;J,K}^{\xi}},\qquad
 Z_{\Lambda;J,K}^{\xi}=\sum_{\eta\in\mathscr S_\Lambda}
          \exp\{-H_{\Lambda;J,K}^{\xi}(\eta)\},\\
 \langle f\rangle_{\Lambda;J,K}^{\xi}
 &=\sum_{\sigma\in\mathscr S_\Lambda}
          f(\sigma)\mu_{\Lambda;J,K}^{\xi}(\sigma).
\end{aligned}
\end{equation}
The choices $\xi_x\equiv+1$ and $\xi_x\equiv-1$ give the plus and
minus boundary conditions (b.c.), respectively. Free b.c., denoted by
$\ff$, are obtained by omitting the two sums involving exterior spins in
\eqref{def:Hamiltonian}. For $\xi\in\{\ff,+,-\}$, we write
$\langle\cdot\rangle_{J,K}^{\xi}$ for the limit of
$\langle\cdot\rangle_{\Lambda;J,K}^{\xi}$ as
$\Lambda\uparrow\LL$~\cite{FP87-1}.

Let $K_c(d)$ denote the critical coupling constant of the homogeneous
Ising model on $\ZZ^d$. In dimension $d=2$, exact
solutions are available: McCoy and Wu treated the case $J=K$~\cite{MW73},
and Au-Yang the case $J\ne K$~\cite{AY73}. There is no separate surface
transition in this dimension. For $K<K_c(2)$, the surface remains
disordered for every finite $J$, whereas for $K>K_c(2)$, both the
surface and the bulk have spontaneous magnetization.
We henceforth assume $d\ge3$.

\subsection{The phase diagram}

\begin{figure}[t]
\centering
\begin{tikzpicture}[scale=0.95,>=stealth,font=\small]
 \draw[->] (0,0) -- (6.6,0) node[below] {$K$};
 \draw[->] (0,0) -- (0,6.3) node[left] {$J$};
 \coordinate (P) at (4,3.9);
 \fill[gray!18] (0,0) -- (4,0) -- (P) .. controls (3.0,4.6) and (1.6,5.1) .. (0,5.2) -- cycle;
 \fill[gray!6] (0,5.2) .. controls (1.6,5.1) and (3.0,4.6) .. (P)
   -- (4,6.1) -- (0,6.1) -- cycle;
 \draw[very thick] (4,0) -- (P);
 \draw[thick,densely dashed] (P) -- (4,6.1);
 \draw[very thick] (0,5.2) .. controls (1.6,5.1) and (3.0,4.6) .. (P);
 \draw[dotted] (0,3.9) -- (P);
 \node[left] at (0,5.2) {$K_c(d-1)$};
 \node[left] at (0,3.9) {$\Jsp$};
 \node[below] at (4,0) {$K_c(d)$};
 \fill (P) circle (2pt);
 \node[right] at (4.05,3.75) {$P$};
 \fill (0,5.2) circle (1.6pt);
 \node at (1.7,2.1) {$R_{\rm I}$};
 \node at (1.4,5.8) {$R_{\rm II}$};
 \node at (5.4,1.4) {$R_{\rm III}$};
 \node[above right] at (2.25,4.8) {$L_1$};
 \node[left] at (4,1.3) {$L_2$};
\end{tikzpicture}
\caption{The classical surface phase diagram.}
\label{fig:phase-diagram}
\end{figure}
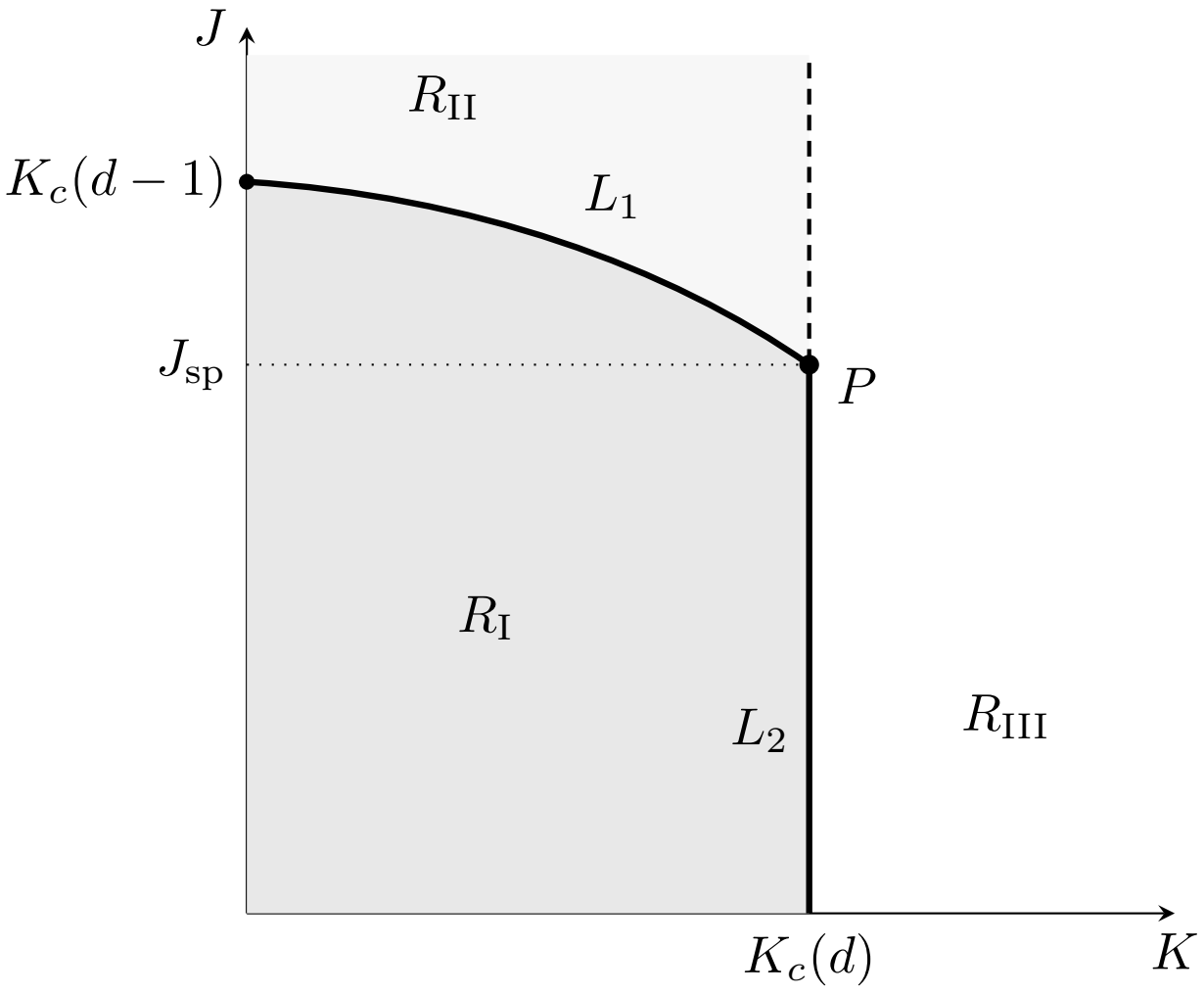

Define the surface transition threshold by
\begin{equation}\label{eq:critical}
 J_c(K)=\inf\{J\ge0:\langle\sigma_0\rangle^+_{J,K}>0\}, \qquad 0\le K\le K_c(d).
\end{equation}
The classical surface phase diagram~\cite{BH74,LR75,BM77,Diehl86} predicts three phases distinguished by whether $\langle\sigma_0\rangle^+_{J,K}>0$ and whether $K$
exceeds $\Kc$ (see Figure~\ref{fig:phase-diagram}):
\begin{align}
 R_{\rm I}&=\{(J,K):0<K<\Kc,\ 0<J<J_c(K)\}
 &&\text{(surface and bulk disordered)},\label{R1}\\
 R_{\rm II}&=\{(J,K):0<K<\Kc,\ J>J_c(K)\}
 &&\text{(surface ordered, bulk disordered)},\label{R2}\\
 R_{\rm III}&=\{(J,K):K>\Kc,\ J>0\}
 &&\text{(bulk ordered)}.\label{R3}
\end{align}
For $d\ge3$, Fr\"ohlich and Pfister~\cite[Section~2.4, Equation~(2.32)]{FP87-1} proved
$J_c(K)\in[\Kc,\Kcs]$ for $0\le K\le\Kc$.
These bounds confirm that the three regions of the classical phase
diagram are all nonempty. In the same paper, they also proved the existence of the thermodynamic
surface free energy and
its analyticity for suitable external fields. In a companion paper they
studied wetting and layering transitions in the presence of bulk
and surface fields~\cite{FP87-2}.

The curve
\begin{equation}\label{eq:surface-transition-line}
  L_1 = \bigl\{(J_c(K),K) : 0<K<\Kc\bigr\}
\end{equation}
separates $R_{\rm I}$ from $R_{\rm II}$ and is called the
\emph{surface transition} line.

The point
\begin{equation}\label{eq:special-point}
  P = (\Jsp,\Kc), \qquad \Jsp = \lim_{K\uparrow\Kc} J_c(K),
\end{equation}
is called the \emph{special point}.

Below $P$, the segment
\begin{equation}\label{eq:ordinary-transition-line}
  L_2 = \bigl\{(J,\Kc) : 0<J<\Jsp\bigr\}
\end{equation}
separates $R_{\rm I}$ from $R_{\rm III}$ and is called the
\emph{ordinary transition} line.
Above $P$, the part of the bulk critical line with $J>\Jsp$
separating $R_{\rm II}$ from $R_{\rm III}$ is the
\emph{extraordinary transition} line.
We follow the terminology of~\cite{LR75,BM77,Diehl86}.

Mean-field and scaling theories~\cite{BH74,LR75,BM77} and Monte Carlo
simulations~\cite{LB90,DBN05,H11} have been used to study these transitions
and their critical behaviour. Our main concern is instead the decay of
correlations within the three open regions, away from the transition lines.

\subsection{Exponential correlation lengths}
For observables $A,B$, write
$\langle A;B\rangle=\langle AB\rangle-\langle A\rangle\langle B\rangle$.
The truncated two-point function $\langle\sigma_x;\sigma_y\rangle$
subtracts the product of the local magnetizations from the two-point
function. We consider the following properties:
\begin{itemize}
\item \textbf{(EXP)}: for some $c_{J,K}>0$,
 $\langle\sigma_x\sigma_y\rangle^+_{J,K}\le c_{J,K}^{-1}e^{-c_{J,K}|x-y|}$
 for every $x,y\in\LL$.
\item \textbf{(EXP$_{\mathrm{T}}$)}: for some $c_{J,K}>0$,
 $\langle\sigma_x;\sigma_y\rangle^+_{J,K}\le c_{J,K}^{-1}e^{-c_{J,K}|x-y|}$
 for every $x,y\in\LL$.
\end{itemize}
When all local
magnetizations vanish, \textbf{(EXP$_{\mathrm{T}}$)} and
\textbf{(EXP)} are equivalent.
The parallel surface correlation length
$\xi_\Sigma^+(J,K)$ is defined through its inverse~\cite[Equation~(5.1)]{FP87-1},
\[
 \frac{1}{\xi_\Sigma^+(J,K)}
 := \liminf_{L\to\infty}
 \left(-\frac{1}{L}\log\langle\sigma_0;\sigma_{Le_1}\rangle^+_{J,K}\right),
\]
where $e_1=(1,0,\cdots,0)$.
In an ordered phase, truncation removes the contribution of spontaneous
magnetization, so that this length measures the range of fluctuations
along the surface~\cite[Equations~(1) and~(3)]{FC71}.
In particular, \textbf{(EXP$_{\mathrm{T}}$)} implies
that $\xi_\Sigma^+$ is finite.

Two observables used to study surface critical behaviour are the parallel
surface correlation length $\xi_\Sigma^+$ and the connected surface susceptibility~\mbox{$\chi_{11}=\sum_{y\in\Sigma}\langle\sigma_0;\sigma_y\rangle^+_{J,K}$}.
Away from the transition lines, truncated correlations are expected to decay
exponentially, giving a finite correlation length~\cite{LR75,Binder83}.
In Diehl's terminology, the loss of exponential decay, corresponding to an
infinite correlation length, is a criterion for criticality~\cite[footnote on p.~77]{Diehl86}.
At fixed $0<K<\Kc$, scaling theory predicts that $\xi_\Sigma^+$ diverges
with the $(d-1)$-dimensional Ising exponent $\nu_{d-1}$ as $J$ approaches $J_c(K)$
from either side~\cite{Diehl86}. In three dimensions, Landau and Binder
used Monte Carlo simulations to estimate the exponent $\gamma_{11}^{\mathrm{sp}}$
governing the divergence of $\chi_{11}$ at the special transition~\cite{LB90}.
By proving \textbf{(EXP$_{\mathrm{T}}$)} at every fixed $(J,K)$ in the
three open regions, we give a rigorous foundation for this off-critical
description of all three phases. In particular, $\xi_\Sigma^+$ and
$\chi_{11}$ are finite in each region.

Previous studies of correlation decay in the semi-infinite setting have used
mean-field theory, series expansions, and correlation inequalities.
Lubensky and Rubin~\cite[Sections~II--VII]{LR75}
studied enhanced surface interactions in a continuum mean-field
theory. For a scalar order parameter, their equations give finite correlation
lengths in the interior of each of the three phases, as expected for the
semi-infinite Ising model.

Fisher and Camp~\cite[Equations~(3)--(7)]{FC71} considered a free surface
obtained by restricting a translation-invariant Ising model on $\ZZ^d$ to $\LL$. Their high- and low-temperature transfer-matrix expansions
predict that the truncated correlation between two surface spins at distance $r$ decays like $r^{-p}e^{-\kappa r}$, with $\kappa>0$.
They do not provide the error estimates needed to justify this asymptotic rigorously.

For $K<\Kc$, Fr\"ohlich and Pfister proved that finiteness of the
surface susceptibility
\[
 X_\Sigma(J,K):=\sum_{x\in\Sigma}
                  \langle\sigma_0\sigma_x\rangle^\ff_{J,K}
\]
implies \textbf{(EXP)}~\cite[Lemmas~5.11--5.12]{FP87-1}.
However, Pfister explicitly noted that a divergent surface
susceptibility had not been excluded in $R_{\rm I}$~\cite[p.~768]{Pfi87}.
Thus their results left open whether \textbf{(EXP)} holds throughout
$R_{\rm I}$.
For $d=3$, Fr\"ohlich and Pfister pointed out that standard
low-temperature expansions give exponential decay of truncated
correlations between two surface spins when either
\textup{(1)}~$J$ is sufficiently large and $K$ sufficiently small, or
\textup{(2)}~both $J$ and $K$ are sufficiently large~\cite[Section~1.5(3)]{FP86}.

\subsection{Main results}

Our first theorem proves exponential decay in the disordered region
and establishes the regularity of the surface transition curve.

\begin{theorem}\label{thm:sharpness}
For every $(J,K)\in R_{\rm I}$, \emph{\textbf{(EXP)}} holds. In addition, the function $J_c$ is locally bi-Lipschitz on $(0,\Kc)$.
\end{theorem}

Since $J_c$ is non-increasing, Theorem~\ref{thm:sharpness}
implies that it is continuous and strictly decreasing on $(0,\Kc)$.

Our second theorem proves exponential decay of truncated
correlations in $ R_{\rm II}\cup R_{\rm III}$. Together with
Theorem~\ref{thm:sharpness}, it establishes \textbf{(EXP$_{\mathrm{T}}$)} throughout
$R_{\rm I}\cup R_{\rm II}\cup R_{\rm III}$.

\begin{theorem}\label{thm:truncated}
For every $(J,K)\in R_{\rm II} \cup R_{\rm III}$, \emph{\textbf{(EXP$_{\mathrm{T}}$)}} holds.
\end{theorem}

For the homogeneous Ising model on $\ZZ^d$, $d\ge3$,
Duminil-Copin, Goswami and Raoufi~\cite{DGR20} proved exponential
decay of truncated correlations throughout the ordered phase.
Their proof derives this from exponential FK mixing, with a key
estimate obtained through a multi-valued map involving detailed
modification and reconstruction of current configurations.
More recently, Gunaratnam, Panagiotis, Panis and Severo~\cite{GPPS26}
obtained an alternative proof by establishing local uniqueness for
double random currents through sprinkling. These arguments do not cover the surface-ordered regime
of our semi-infinite model; we discuss the obstacles at the beginning
of Section~\ref{sec:truncated}.

Instead, we estimate the probability that a long current cluster
remains disconnected from the boundary ghost. The
double-current/XOR-Ising coupling~\cite{HJK25,Lis22}, together with
local phase labels constructed through FK coarse graining, controls
the boxes visited by the ghost cluster. 

Our method also applies to the homogeneous model and recovers
the result of~\cite{DGR20}; see Remark~\ref{rem:homogeneous-truncated}.
It avoids the current-modification and reconstruction argument
of~\cite{DGR20} and does not require establishing local uniqueness
for double currents as in~\cite{GPPS26}.

We also obtain the following consequences for the surface transition threshold and
critical correlations.
\begin{itemize}
\item Near $K=0$, the curve has cubic behaviour (Proposition~\ref{prop:cubic-origin}):
\begin{equation}\label{eq:intro-cubic-origin}
 \Kcs-J_c(K)= K^3+O(K^4) \qquad(K\downarrow0).
\end{equation}
\item At the limiting endpoint $P=(\Jsp,\Kc)$,
Remark~\ref{rem:special-point} gives
\begin{equation}\label{eq:intro-special-point-bounds}
 \Kc<\Jsp<\Kcs.
\end{equation}
The strict upper bound confirms the inequality anticipated by
Burkhardt and Diehl~\cite[note~18]{BD94} for the special surface
coupling constant. For $d=3$, numerical estimates give
$\Jsp/K_c(3)\approx1.502$~\cite{LB90,DBN05,H11}.
\item 
On the surface transition line, Remark~\ref{rem:critical-surface-lower-bound}
shows that, for every $0<K<\Kc$, there is $c_K>0$ such that
\begin{equation}\label{eq:intro-critical-surface-lower-bound}
 \langle\sigma_0\sigma_x\rangle^\ff_{J_c(K),K}
 \ge c_K(1+|x|)^{-(d-2)}\qquad(x\in\Sigma).
\end{equation}
\item 
For integers $H\ge1$, let $j_H(K)$ denote the critical surface
coupling constant for the restriction of the model to
$\ZZ^{d-1}\times\{0,\ldots,H\}$
(see detailed definition in~\eqref{eq:slab-threshold}).
By Theorem~\ref{thm:slab-approximation}, $j_H(K)$ decreases to $J_c(K)$ locally uniformly
with an exponential rate: for every compact interval
$I\subseteq(0,\Kc)$, there are $C_I,c_I>0$ and $H_I<\infty$ such that
\begin{equation}\label{eq:intro-slab-approximation}
 0\le j_H(K)-J_c(K)\le C_Ie^{-c_IH}
 \qquad(K\in I,\ H\ge H_I).
\end{equation}
Hasenbusch~\cite[Section~IV, Table~X]{H11} anticipated a similar
exponential decay of finite-thickness corrections in a three-dimensional
Blume--Capel model in the Ising universality class when he used films
much thicker than the bulk correlation length to estimate the critical surface
coupling constant.
\par
\end{itemize}
Finally, the ordinary, surface and special transitions are expected to be
continuous~\cite{BM77,Diehl86}. For $d\ge4$, it is possible to adapt the random-current
argument of Aizenman, Duminil-Copin and Sidoravicius~\cite{ADS15} to show that
\begin{equation}\label{eq:intro-critical-magnetization-zero}
 \langle\sigma_x\rangle^+_{J,K}=0
 \qquad\bigl(x\in\LL,\ (J,K)\in L_1\cup L_2\cup\{P\}\bigr).
\end{equation}
Recall $L_1,L_2,P$ from~\eqref{eq:surface-transition-line},~\eqref{eq:ordinary-transition-line} and~\eqref{eq:special-point}.
The key step in the adaptation is to apply the infrared bound of
Fr\"ohlich, Simon and Spencer~\cite{FSS76} in the $d-1$ horizontal
directions. We omit the details. A parallel application of the horizontal
infrared bound appears in recent work of Jiang and Lang~\cite{JL26},
who use it to bound the variance of the total spin along a vertical
segment in an antiperiodic Ising slab.

This has the following consequences for $d\geq 4$:
\begin{enumerate}[label=\textup{(\roman*)}]
\item For every $(J_0,K_0)\in L_1\cup L_2\cup\{P\}$,
there is a unique Gibbs state, denoted by $\mu_{J_0,K_0}$.
If $(J_n,K_n)\to(J_0,K_0)$ and
$\mu_n$ is any Gibbs state at coupling constants $(J_n,K_n)$, then
\begin{equation}\label{eq:intro-critical-local-convergence}
 \lim_{n\to\infty}\mu_n(f)=\mu_{J_0,K_0}(f)
 \qquad\text{for every local function }f.
\end{equation}

\item The surface transition curve $J_c$ is left-continuous at $\Kc$:
\begin{equation}\label{eq:intro-special-point-continuity}
 J_c(\Kc)=\Jsp.
\end{equation}

\end{enumerate}
\par
Let us remark that the infrared bound gives the required control only when there
are at least three directions of translation invariance.
In our geometry, $d\ge4$
is thus required. 

\paragraph{Open problems.}
We list a few of the many natural questions that remain open for this model.
\begin{enumerate}[label=\textup{(\arabic*)}]
\item 
Does the critical continuity statement above extend to $d=3$?
In particular, prove that
\[
 \langle\sigma_0\rangle^+_{J_c(K),K}=0
 \quad(0<K\le K_c(3)), \qquad J_c(K_c(3))=\Jsp.
\]

\item 
The surface transition is expected to have the critical exponents of a $(d-1)$-dimensional Ising model~\cite{BH74,LB90}. As a starting point, for $d=3$ and every $0<K<K_c(3)$, can one prove
\[
 \langle\sigma_0\sigma_x\rangle^\ff_{J_c(K),K}
 = |x|^{-1/4+o(1)}\qquad(|x|\to\infty,\ x\in\Sigma)?
\]

\item For $(J,K)\in R_{\rm I}\cup R_{\rm II}\cup R_{\rm III}$, determine when
\[
 \langle\sigma_0;\sigma_{ne_1}\rangle^+_{J,K}
 \sim A n^{-p}e^{-\tau n}\qquad(n\to\infty)
\]
holds with $A,\tau>0$ and $p\in\mathbb R$, and identify $p$ and $\tau$.
High-temperature asymptotics were given
in~\cite[Equations~(1.18)--(1.19)]{FP86} for $0<K\ll J\ll1$ and
$0<J\le K\ll\Kc$.

\item For $d\ge3$, determine how the surface transition line approaches the
special point. Can one prove that
\[
 J_c(\Kc-t)-\Jsp \sim A_d
 \begin{cases}
   t^{\Phi(3)}, & d=3,\\
   t^{1/2}\bigl[\log(1/t)\bigr]^{1/6}, & d=4,\\
   t^{1/2}, & d\ge5
 \end{cases}
 \qquad (t\downarrow0)?
\]
Here $A_d>0$ is a model-dependent constant. In three dimensions, numerical estimates give $\Phi(3)\approx0.45$ for the
surface crossover exponent~\cite[Equations~(4), (33) and~(40)]{H11}.
The continuum mean-field calculation of Lubensky and Rubin gives
$\Phi_{\rm MF}=1/2$~\cite[Figure~2 and Section~VIII]{LR75}, the value
expected for $d\ge5$. In $d=4$, the surface crossover scaling variable
predicts the logarithmic factor~\cite[Equations~(3.156b) and~(3.253)]{Diehl86}.

We plan to investigate this problem in a subsequent paper.
\end{enumerate}

\subsection{Proof strategy}

The proof of Theorem~\ref{thm:sharpness} begins with directional sharpness,
obtained by adapting the $\varphi_\beta$ method of Duminil-Copin and
Tassion~\cite{DCT16,DCT18}. To control $J_c$, we compare derivatives of
$\langle\sigma_x\sigma_y\rangle^\ff_{J,K}$, $x,y\in\Sigma$:
\begin{equation}\label{eq:inequalityofderivatives}
     c\,\partial_J\langle\sigma_x\sigma_y\rangle^\ff_{J,K}
 \le\partial_K\langle\sigma_x\sigma_y\rangle^\ff_{J,K}
 \le C\,\partial_J\langle\sigma_x\sigma_y\rangle^\ff_{J,K}.
\end{equation}
This holds locally in $R_{\rm I}$ near the transition curve.
Along $(J-Cs,K+s)$ the upper bound in \eqref{eq:inequalityofderivatives} gives
$\frac{d}{ds}
\langle\sigma_x\sigma_y\rangle^\ff_{J-Cs,K+s}\le0$.
Starting just below the curve, such a segment stays in the disordered
region and yields $J_c(K_1)-J_c(K_2)\le C(K_2-K_1)$ for nearby
$K_1<K_2$. The lower bound in \eqref{eq:inequalityofderivatives} gives $J_c(K_1)-J_c(K_2)\ge c(K_2-K_1)$,
and hence local bi-Lipschitz continuity.

The main difficulty is the upper bound in \eqref{eq:inequalityofderivatives}. 
Differentiation gives
\[
\begin{aligned}
 \partial_J\langle\sigma_x\sigma_y\rangle^\ff_{J,K}
 &=\sum_{\{u,v\}\in E(\Sigma)}\langle\sigma_x\sigma_y;\sigma_u\sigma_v\rangle^\ff_{J,K},\qquad \partial_K\langle\sigma_x\sigma_y\rangle^\ff_{J,K}
 =\sum_{\{u,v\}\in E(\LL)\setminus E(\Sigma)}\langle\sigma_x\sigma_y;\sigma_u\sigma_v\rangle^\ff_{J,K}.
\end{aligned}
\]
The switching lemma expresses $\langle\sigma_x\sigma_y;\sigma_u\sigma_v\rangle^\ff_{J,K}$ as the
contributions where $x$ is connected to $u$ and $y$ to $v$ in
distinct current components, or with $u,v$ interchanged.
Using a computation similar to those in~\cite{ABF87,DCT16}, we
decompose these components in turn and stop each associated backbone
when it first reaches $\Sigma$ from its bulk endpoint.
Bulk subcriticality then gives

\[
 \partial_K\langle\sigma_x\sigma_y\rangle^\ff_{J,K}
 \le C_0\sum_{a,b\in\Sigma}e^{-c_0|a-b|}\langle\sigma_x\sigma_y;\sigma_a\sigma_b\rangle^\ff_{J,K}.
\]
Here $a,b$ may be arbitrarily far apart, whereas
$\partial_J\langle\sigma_x\sigma_y\rangle^\ff_{J,K}$ only
involves neighbouring pairs. We establish a source-moving inequality
(Lemma~\ref{lem:3switching}) that bridges this gap at a cost controlled by
inverse two-point functions. Near the surface transition, slow exponential
lower bounds on surface correlations allow a dyadic iteration to
bound $\sum_{a\in\Sigma} \langle\sigma_x\sigma_y;\sigma_a\sigma_{a+r}\rangle^\ff_{J,K}$ by $C_r\partial_J\langle\sigma_x\sigma_y\rangle^\ff_{J,K}$ for each $r\in\ZZ^{d-1}$, with $C_r$ summable against $e^{-c_0|r|}$, giving the comparison.

For Theorem~\ref{thm:truncated}, we first consider
$(J,K)\in R_{\rm II}$ with $x,y\in\Sigma$. The random-current representation reduces the problem
to showing that the $x$--$y$ double-current cluster avoids the boundary ghost
with probability exponentially small in $r=|x-y|$.
The intuition is classical: in supercritical FK coarse graining,
a cluster of large diameter is unlikely to remain finite because it
has many opportunities to join the macroscopic cluster.
We likewise seek order $r$ boxes visited by both an $x$--$y$ current
path and the ghost cluster, each offering a uniformly positive
chance to join them. Each joining opportunity uses the randomness left in a current
after its edge parities have been fixed:
odd edges are open, while even edges are independently open with
probability $1-1/\cosh K_e$, where $K_e$ is the edge coupling constant. The main difficulty is therefore to prove that the ghost cluster
visits sufficiently many large boxes near the surface.

Following the classical idea of using spins in a box to identify
the local phase~\cite{Pis02}, we label each surface box by the majority
sign of well-separated surface spins in it. The label gives a local estimate
of the sign of the XOR phase selected by the boundary.
Under the plus-boundary XOR-Ising law in $R_{\rm II}$, the label of a sufficiently
large surface box is $+1$ with high probability.
We apply the same labelling rule to the spin configuration obtained by
colouring a double current: we assign
independent fair signs to nonghost clusters and sign $+1$ to the
ghost cluster. The law of the resulting spin configuration has a uniformly bounded density
relative to the plus-boundary XOR law. For this coloured double current, however, conditional on the ghost cluster missing
a box, sign symmetry makes its label equally
likely to be $+1$ or $-1$. Comparing this with the preference for positive labels
under the XOR law suggests that sufficiently large surface boxes are
rarely missed by the ghost cluster of the double random current. 

In $R_{\rm II}$, these estimates and the exponential cost of long
bulk excursions give the required number of joining opportunities outside an exponentially unlikely event. In $R_{\rm III}$ the same mechanism operates
throughout the bulk.

\subsection[Organization]{Organization}

Section~\ref{sec:background} introduces the random-cluster and
random-current representations and the correlation inequalities used below.
Sections~\ref{subsec:main-sharpness}--\ref{subsec:derivative-comparison}
first deduce Theorem~\ref{thm:sharpness} from the main ingredients,
then prove those ingredients.
Section~\ref{subsec:quantitative-regularity} establishes the cubic
behaviour of $J_c$ at zero, and Section~\ref{subsec:slab-model}
proves the slab approximation.
Section~\ref{sec:truncated} proves Theorem~\ref{thm:truncated} by combining
the double-current/XOR-Ising coupling, a construction of local phase labels and an
energy--entropy estimate. The surface and bulk good-box estimates are
proved in Appendix~\ref{sec:goodbox}.

\paragraph{Acknowledgements.}
We thank Youjin Deng for drawing our attention to this problem, and thank him as well as Jianping Jiang, Sike Lang and Jian-Ping Lv for inspiring discussions. HG and WM are supported by National Natural Science Foundation of China (T2225001). XL is supported by Beijing Natural Science Foundation (JQ26001), the National Key R\&D Program of China (No.~2021YFA1002700) and National Natural Science Foundation of China (No.~12631006).

\paragraph{AI Statement.}
Most of this work was done without AI assistance. We wrote the manuscript
ourselves, and our use of large language models was limited mainly to
identifying relevant literature and polishing the draft. The only mathematical
suggestion we adopted from a commercial large language model came during a
discussion in September 2026, when it suggested using phase labels in the
proof of the XOR estimate in Section~\ref{subsec:voting}. We developed that
proof ourselves and take full responsibility for its correctness.

\section{Preliminaries}\label{sec:background}

We recall the random-cluster and random-current representations, state
the properties used below, and derive the covariance estimates needed
for the comparison between bulk and surface correlations.

\subsection{Notation}\label{subsec:notation}

We write vertices of $\LL$ as $(u,z)$, where $z\ge0$ is the height,
and identify $\Sigma$ with $\ZZ^{d-1}$.
The coordinate vectors are
$e_1,\ldots,e_d$, with $e_d$ pointing into the bulk;
$|\cdot|$ and $|\cdot|_\infty$ denote the $\ell^1$ and
$\ell^\infty$ norms. 
Constants $c,C$ may change between occurrences.

Let $G=(\mathcal V,\mathcal E)$ be the underlying infinite locally finite
graph.
Unless otherwise specified, $G$ is the nearest-neighbour graph on
$\LL$. Write $x\sim y$ when $\{x,y\}\in \mathcal E$.
For a finite $U\subseteq\mathcal V$, write
$\partial_{\mathcal V}U=\{x\in U:\exists y\in\mathcal V\setminus U,\ x\sim y\}$.
For $V\subseteq\mathcal V$, let $E(V)$ be the set of edges of $G$
with both endpoints in $V$, and write $\sigma_A=\prod_{x\in A}\sigma_x$ for finite $A\subseteq V$.
Throughout, $\mathbf K=(K_e)_{e\in \mathcal E}$ denotes nonnegative edge coupling constants on
the graph under consideration.
For finite $V$, the spin configuration space is $\mathscr S_V=\{-1,+1\}^V$. For $h\ge0$ and
an exterior spin configuration $\xi\in\{-1,+1\}^{\mathcal V\setminus V}$, define
\begin{equation}\label{eq:gibbs-expectation}
 \begin{aligned}
 H_{V;\mathbf K,h}^{\xi}(\sigma)
 &=-\sum_{\{x,y\}\in E(V)}K_{\{x,y\}}\sigma_x\sigma_y
   -\sum_{\substack{x\in V,\ y\in\mathcal V\setminus V\\\{x,y\}\in \mathcal E}}
      K_{\{x,y\}}\sigma_x\xi_y-h\sum_{x\in V}\sigma_x,\\
 \mu_{V;\mathbf K,h}^{\xi}(\sigma)
 &{}=\frac{e^{-H_{V;\mathbf K,h}^{\xi}(\sigma)}}
        {\displaystyle\sum_{\eta\in\mathscr S_V}
          e^{-H_{V;\mathbf K,h}^{\xi}(\eta)}},\qquad
 \langle f\rangle_{V;\mathbf K,h}^{\xi}
 {}=\sum_{\sigma\in\mathscr S_V}
          f(\sigma)\mu_{V;\mathbf K,h}^{\xi}(\sigma).
 \end{aligned}
\end{equation}
Plus and minus b.c. fix every exterior spin to $+1$ and $-1$,
respectively. Free b.c., denoted by $\ff$, omit the sum over edges joining
$V$ to $\mathcal V\setminus V$ in the Hamiltonian. 
For $\xi\in\{\ff,+,-\}$ and a local observable $f$, the infinite-volume measure is given by
\[
 \langle f\rangle_{\mathbf K,h}^{\xi}
 =\lim_{n\to\infty}\langle f\rangle_{V_n;\mathbf K,h}^{\xi},
 \qquad V_n\uparrow\mathcal V.
\]
We omit $h$ from the notation when $h=0$.

For the semi-infinite model, let $K_e(J,K)=J$ for $e\in E(\Sigma)$ and
$K_e(J,K)=K$ for all other edges. We use $\langle\cdot\rangle^\xi_{V;J,K,h}$
for the expectation in \eqref{eq:gibbs-expectation} with these coupling constants
and uniform external field $h$. The infinite-volume limit is denoted by $\langle\cdot\rangle^\xi_{J,K,h}$. 

When comparing surface and bulk correlations, we use the two-point
functions of the Ising model with the surface edges removed to bound
contributions from paths that use only bulk edges
(see, e.g.,~\eqref{eq:truncated-surface-reduction}).
For finite $V\subseteq\LL$, set
\begin{equation}\label{eq:bulk-free-state}
  V^{\mathrm b}=V,\qquad E^{\mathrm b}(V)=E(V)\setminus E(\Sigma).
\end{equation}
The Ising measure with the surface edges removed, denoted by
$\langle\cdot\rangle_{V;\mathbf K}^{\ff,\mathrm b}$, is the Gibbs
measure on $(V^{\mathrm b},E^{\mathrm b}(V))$ with free b.c. and
no external field. Each retained edge $e$ carries its original
coupling constant $K_e^{\mathrm b}=K_e$.

For the random-cluster and random-current representations, introduce the following notation. For finite $V\subseteq\mathcal V$, use
$V^\ff=V$ and $E^\ff(V)=E(V)$ for free b.c.
For plus b.c., the \emph{boundary ghost} $\mathbf g_V$ is the set of
vertices outside $V$ with a neighbour in $V$. The plus graph has vertex and edge sets

\[
 V^+=V\cup\mathbf g_V,\qquad E^+(V)=\{e\in \mathcal E:e\cap V\ne\varnothing\}.
\]

For an edge configuration, ``cluster'' means an open component before any vertices are identified under a boundary partition
unless we explicitly write $\leftrightarrow^{\mathbf g}$-cluster, in which case the vertices of $\mathbf g_V$ are identified for connectivity. The union of all open components meeting $\mathbf g_V$ is the \emph{ghost cluster}. It is the $\leftrightarrow^{\mathbf g}$-cluster of each $z\in\mathbf g_V$.

For the homogeneous nearest-neighbour Ising model on $\ZZ^d$, write
$\langle\cdot\rangle_{\ZZ^d,K}^{\ff}$ for the infinite-volume
measure
with free b.c. at coupling constant $K$. We also write $\langle\cdot\rangle_{B(r),K}^{+}$ for the measure with plus b.c. on $B(r)=\{-r,\ldots,r\}^d$
with coupling constant $K$. Classical sharpness~\cite{ABF87,DCT16} implies that, for $0\le K<\Kc$, there are
constants $C_b(K),c_b(K)>0$ such that, for every $x,y\in\ZZ^d$ and integer $r\ge1$,
\begin{equation}\label{eq:bulk-two-point-decay}
 \langle\sigma_x\sigma_y\rangle_{\ZZ^d,K}^{\ff}\le C_b(K)e^{-c_b(K)|x-y|}, \qquad \langle\sigma_0\rangle_{B(r),K}^{+}\le C_b(K)e^{-c_b(K)r}.
\end{equation}

\subsection{The random-cluster representation}\label{subsec:random-cluster}

Let $G=(V,E)$ be a finite (multi-)graph, and put $p_e=1-e^{-2K_e}$.
A boundary condition is specified by a partition $\pi$ of $V$:
vertices in the same block are identified when counting clusters.
For $\omega\in\{0,1\}^E$, let $k^\pi(\omega)$ be the number of
connected components of the open graph after these identifications.
The FK--Ising measure is
\begin{equation}\label{eq:FK-definition}
 \Phi_{G;\mathbf K}^{\pi}(\omega)
 =\frac{2^{k^\pi(\omega)}}{Z_{\mathrm{FK},G}^{\pi}}
   \prod_{\substack{e\in E:\omega_e=1}}p_e
   \prod_{\substack{e\in E:\omega_e=0}}(1-p_e),
\end{equation}
where $Z_{\mathrm{FK},G}^{\pi}$ is the normalizing constant.
The singleton partition, denoted by $\ff$, gives free b.c. The wired boundary condition on a specified set
is given by the partition $\mathrm w$ that identifies all vertices of
that set and leaves all other vertices as singletons.

We use the following properties.
\begin{itemize}[leftmargin=1.4em]
\item Positive association. An event is increasing if opening additional edges
preserves its occurrence. For increasing events $A,B\subseteq\{0,1\}^E$, the Fortuin--Kasteleyn--Ginibre (FKG)
inequality~\cite{FKG71} gives
\begin{equation}\label{eq:FK-positive-association}
 \Phi_{G;\mathbf K}^{\pi}(A\cap B)
 \ge \Phi_{G;\mathbf K}^{\pi}(A)\,
      \Phi_{G;\mathbf K}^{\pi}(B).
\end{equation}

\item Monotonicity in the coupling constants.
For an increasing event $A$, its probability is nondecreasing in the
edge coupling constants, by Holley's inequality~\cite{Hol74}:
\begin{equation}\label{eq:FK-coupling-monotonicity}
 K_e\le K'_e\quad(e\in E)
 \quad\Longrightarrow\quad
 \Phi_{G;\mathbf K}^{\pi}(A)
 \le \Phi_{G;\mathbf K'}^{\pi}(A).
\end{equation}

\item Comparison of boundary conditions.
Write $\pi\preceq\pi'$ when every block of $\pi$ is contained in a
block of $\pi'$. By Holley's inequality~\cite{Hol74}, for every increasing event $A$, 
\begin{equation}\label{eq:FK-boundary-monotonicity}
 \pi\preceq\pi'
 \quad\Longrightarrow\quad
 \Phi_{G;\mathbf K}^{\pi}(A)
 \le \Phi_{G;\mathbf K}^{\pi'}(A).
\end{equation}

\item Domain Markov property.
Let $G'=(V',E')$ be a subgraph of $G$, and fix $\eta\in\{0,1\}^{E\setminus E'}$.
The induced partition $\pi^\eta$ of $V'$ identifies vertices joined
by open edges of $\eta$ in addition to the identifications in $\pi$.
For every $\zeta\in\{0,1\}^{E'}$, whenever the conditioning event
has positive probability,
\begin{equation}\label{eq:FK-domain-Markov}
 \Phi_{G;\mathbf K}^{\pi}
   (\omega_{E'}=\zeta\mid\omega_{E\setminus E'}=\eta)
 =\Phi_{G';\mathbf K|_{E'}}^{\pi^\eta}(\zeta).
\end{equation}

\item Finite energy.
For an edge $e=\{x,y\}\in E$, the domain Markov property gives, uniformly over configurations $\omega_{E\setminus\{e\}}$ outside $e$ with positive probability,
\begin{equation}\label{eq:FK-finite-energy}
 \tanh K_e
 \le \Phi_{G;\mathbf K}^{\pi}
       (\omega_e=1\mid\omega_{E\setminus\{e\}})
 \le 1-e^{-2K_e}.
\end{equation}

\end{itemize}

For the semi-infinite model, denote by $\Phi_{V;\mathbf K}^\xi$
the FK law on $(V^\xi,E^\xi(V))$ with the coupling constants defined above, for $\xi\in\{\ff,+\}$.
For $\xi=+$, the partition in \eqref{eq:FK-definition} groups the vertices of $\mathbf g_V$ and leaves those of $V$ as singletons.
When all surface coupling constants equal $J$ and all bulk coupling constants equal $K$, write $\Phi_{V;J,K}^\xi$.

The Edwards--Sokal coupling~\cite{ES88} relates this law to the Ising
model. Given an FK configuration, assign independent fair spins in
$\{\pm 1\}$ to its clusters, except that the ghost cluster is assigned
$+1$ when $\xi=+$. Assigning each vertex its cluster's spin gives
the Ising measure $\langle\cdot\rangle_{V;J,K}^\xi$.
We write $x\leftrightarrow y$ for connection by an open path. For plus b.c.,
$x\leftrightarrow^{\mathbf g}y$ means that $x\leftrightarrow y$ or that both vertices are connected to $\mathbf g_V$.
Consequently, for $x,y\in V$,
\begin{align}
 \langle\sigma_x\sigma_y\rangle_{V;J,K}^{\xi}
 &=\begin{cases}
   \Phi_{V;J,K}^{\ff}(x\leftrightarrow y), & \xi=\ff,\\
   \Phi_{V;J,K}^{+}(x\leftrightarrow^{\mathbf g}y), & \xi=+,
 \end{cases}\label{eq:ES-two-point}\\
 \langle\sigma_x\rangle_{V;J,K}^{+}
 &=\Phi_{V;J,K}^{+}(x\leftrightarrow \mathbf g_V).\label{eq:ES-magnetization}
\end{align}

\subsection{The random-current representation}\label{subsec:random-current}

Fix a finite $V\subseteq\mathcal V$ and $\xi\in\{\ff,+\}$. A current on $(V^\xi,E^\xi(V))$ assigns a nonnegative integer to
each edge. Its configuration space is
$\Omega_V^\xi=\ZZ_{\ge0}^{E^\xi(V)}$. Its weight is
\[
 w_V^\xi(\mathbf n)=\prod_{e\in E^\xi(V)}
                        \frac{K_e^{\mathbf n_e}}{\mathbf n_e!}.
\]
The source set is
$\partial\mathbf n=\{x\in V:\sum_{e\ni x}\mathbf n_e\text{ is odd}\}$.
For plus b.c., no parity constraint is imposed at any $z\in\mathbf g_V$.
By a slight abuse of notation, a list of sources $\{x_1,\ldots,x_r\}$ denotes the
symmetric difference $\{x_1\}\triangle\cdots\triangle\{x_r\}$. For $A\subseteq V$, define
$\mathcal Z_V^\xi(A)=\sum_{\partial\mathbf n=A}w_V^\xi(\mathbf n)$
and $\mathcal Z_V^\xi=\mathcal Z_V^\xi(\varnothing)$. The high-temperature expansion gives
\begin{equation}\label{eq:current-spin-representation}
 \langle\sigma_A\rangle_{V;\mathbf K}^{\xi}
 =\frac{\mathcal Z_V^\xi(A)}{\mathcal Z_V^\xi}.
\end{equation}
Whenever $\mathcal Z_V^\xi(A)>0$, the random current measure
with sources $A$ is
\begin{equation}\label{eq:current-measure}
 \PP_V^{\xi;A}(\mathbf n)
 =\frac{w_V^\xi(\mathbf n)}{\mathcal Z_V^\xi(A)}
    \one_{\{\partial\mathbf n=A\}}.
\end{equation}
The double-current measure is the law of two independent currents
with the indicated sources:
\begin{equation}\label{eq:double-current-measure}
 \PP_V^{\xi;A,B}=\PP_V^{\xi;A}\otimes\PP_V^{\xi;B}.
\end{equation}
The corresponding expectations are denoted by $\EE_V^{\xi;A}$ and
$\EE_V^{\xi;A,B}$.
Connections in a current use its support
$\widehat{\mathbf n}=\{e\in E^\xi(V):\mathbf n_e>0\}$.
For the double random current, connections use
$\widehat{\mathbf n_1+\mathbf n_2}$.

For $B\subseteq V$, let $\mathcal F_B$ be the event that the
current contains a subcurrent with sources $B$:
\[
 \mathcal F_B=
 \bigl\{\mathbf n\in\Omega_V^\xi:
    \exists\mathbf m\in\Omega_V^\xi,\
    0\le\mathbf m_e\le\mathbf n_e\ (e\in E^\xi(V)),\
    \partial\mathbf m=B\bigr\}.
\]
In particular, for distinct $x,y\in V$,
$\mathcal F_{\{x,y\}}$ is $\{x\leftrightarrow y\}$ for free b.c. and
$\{x\leftrightarrow^{\mathbf g}y\}$ for plus b.c.
We now state the celebrated switching lemma.

\begin{lemma}[Switching lemma~\cite{Aiz82}]\label{lem:switch}
Let $\xi\in\{\ff,+\}$ and $A,B\subseteq V$. Let $F$ be a
bounded function on $\Omega_V^\xi$. Then
\[
 \sum_{\substack{\partial\mathbf n_1=A\\
                  \partial\mathbf n_2=B}}
 w_V^\xi(\mathbf n_1)w_V^\xi(\mathbf n_2)F(\mathbf n_1+\mathbf n_2)
 =\sum_{\substack{\partial\mathbf n_1=A\triangle B\\
                  \partial\mathbf n_2=\varnothing}}
 w_V^\xi(\mathbf n_1)w_V^\xi(\mathbf n_2)F(\mathbf n_1+\mathbf n_2)
 \one_{\mathcal F_B}(\mathbf n_1+\mathbf n_2).
\]
\end{lemma}

\subsection{Correlation inequalities}\label{subsec:correlation-inequalities}

This subsection collects the correlation inequalities used in
Sections~\ref{sec:sharpness} and~\ref{sec:truncated}. We recall GKS
and the modified Simon inequality, derive two variants of the latter,
and then prove a bound controlling bulk covariances by
surface covariances and a source-moving lemma.

We first work on an arbitrary locally finite graph
$G=(\mathcal V,\mathcal E)$, with coupling constants and boundary conditions as in
Section~\ref{subsec:notation}. In subsequent applications, $G$ is the nearest-neighbour graph on $\LL$, $\ZZ^d$ or a slab.
\begin{lemma}[{Griffiths--Kelly--Sherman (GKS) inequalities~\cite{Gri67,KS68}}]\label{lem:gks}
Let $\Lambda\subseteq\mathcal V$ be finite, let $\mathbf K$ be ferromagnetic
coupling constants, and let $h\ge0$. For all $A,B\subseteq\Lambda$ and
$\xi\in\{\ff,+\}$,
\[
 \langle\sigma_A\rangle_{\Lambda;\mathbf K,h}^{\xi}\ge0,
 \qquad
 \langle\sigma_A;\sigma_B\rangle_{\Lambda;\mathbf K,h}^{\xi}\ge0.
\]
\end{lemma}

\begin{lemma}[{Modified Simon inequality~\cite[proof of Lemma~2.7]{DCT16}; cf.~\cite{Simon80}}]\label{lem:modified-simon}
Let $\Lambda\subseteq\mathcal V$ be finite and $h\ge0$. For
$u\in S\subseteq\Lambda$ and $z\in\Lambda\setminus S$,
\begin{equation}\label{eq:modified-simon}
 \langle\sigma_u\sigma_z\rangle_{\Lambda;\mathbf K,h}^{\ff}
 \le\sum_{\substack{x\in S,\ y\in\Lambda\setminus S}}
 \langle\sigma_u\sigma_x\rangle_{S;\mathbf K,h}^{\ff}
 \langle\sigma_x\sigma_y\rangle_{\{x,y\};\mathbf K,h}^{\ff}
 \langle\sigma_y\sigma_z\rangle_{\Lambda;\mathbf K,h}^{\ff}.
\end{equation}
\end{lemma}

Lemma~\ref{lem:modified-simon} also gives the following inequality for plus b.c.

\begin{corollary}\label{lem:plus-simon}
Let $u\in S\subseteq\Lambda\subseteq\mathcal V$, with $\Lambda$ finite,
and suppose that every neighbour in $G$ of a vertex of $S$
belongs to $\Lambda$. For $z\in\Lambda\setminus S$,
\begin{equation}\label{eq:plus-simon}
 \langle\sigma_u\sigma_z\rangle_{\Lambda;\mathbf K}^{+}
 \le\sum_{\substack{x\in S,\ y\in\Lambda\setminus S\\x\sim y}}
 \tanh K_{\{x,y\}}\,
 \langle\sigma_u\sigma_x\rangle_{S;\mathbf K}^{\ff}
 \langle\sigma_y\sigma_z\rangle_{\Lambda;\mathbf K}^{+}.
\end{equation}
\end{corollary}

\begin{proof}
Identify the vertices of $\mathbf g_\Lambda$ with a single vertex $g_\Lambda$.
Since no vertex of $S$ is adjacent to $g_\Lambda$, Lemma~\ref{lem:modified-simon} applied to the Ising measure on $\Lambda\cup\{g_\Lambda\}$ with free b.c. gives the inequality.
\end{proof}

We next extend Lemma~\ref{lem:modified-simon} to allow the second endpoint in $S$,
retaining the contribution of backbones that never leave $S$.

\begin{lemma}\label{lem:stopped-two-point}
Let $U\subseteq\mathcal V$ be finite. For $S\subseteq U$, $r\in S$ and $s\in U$,
\begin{equation}\label{eq:stopped-two-point}
 \langle\sigma_r\sigma_s\rangle_{U;\mathbf K}^{\ff}\le \one_{\{s\in S\}}\langle\sigma_r\sigma_s\rangle_{S;\mathbf K}^{\ff}
 +\sum_{\substack{u\in S,\ v\in U\setminus S\\u\sim v}}
       \langle\sigma_r\sigma_u\rangle_{S;\mathbf K}^{\ff}\tanh K_{\{u,v\}}\,\langle\sigma_v\sigma_s\rangle_{U;\mathbf K}^{\ff}.
\end{equation}
\end{lemma}

\begin{proof}
We use the backbone representation of~\cite{AF86} and~\cite[Section~2.3]{DCT16}. The case $r=s$ is immediate, so assume
$r\ne s$. Fix an ordering of the oriented edges and let
$\omega(\mathbf n)$ be the backbone selected from the odd edges of
a current $\mathbf n\in\Omega_U^\ff$ with sources $\{r,s\}$.
For a backbone $\omega$, define its weight by
\[
 \rho_U^\ff(\omega)=\frac{1}{\mathcal Z_U^\ff}
   \sum_{\partial\mathbf n=\{r,s\}}w_U^\ff(\mathbf n)
      \one_{\{\omega(\mathbf n)=\omega\}}.
\]
Property P1 of~\cite[Section~2.3]{DCT16} gives
\[
  \langle\sigma_r\sigma_s\rangle_{U;\mathbf K}^{\ff}=\sum_{\omega:r\to s}\rho_U^\ff(\omega).
 \]
Split according to whether the backbone
stays in $S$ or exits $S$. The first class is empty if $s\notin S$.
If $s\in S$, properties P3 and P1 in~\cite[Section~2.3]{DCT16} give
\[
 \sum_{\substack{\omega:r\to s\\\omega\subseteq S}}\rho_U^\ff(\omega)
 \le \sum_{\omega:r\to s}\rho_S^\ff(\omega)
 =\langle\sigma_r\sigma_s\rangle_{S;\mathbf K}^{\ff}.
\]
For backbones that leave $S$, the first-exit decomposition in~\cite[Lemma~2.7]{DCT16} yields
\[
 \sum_{\substack{\omega:r\to s\\\omega\text{ exits }S}}\rho_U^\ff(\omega)
 \le\sum_{\substack{u\in S,\ v\in U\setminus S\\u\sim v}}
       \langle\sigma_r\sigma_u\rangle_{S;\mathbf K}^{\ff}\tanh K_{\{u,v\}}\,\langle\sigma_v\sigma_s\rangle_{U;\mathbf K}^{\ff}.
\]
Combining the two bounds proves \eqref{eq:stopped-two-point}.
\end{proof}

For the rest of the section, we take $G$ to be the nearest-neighbour graph on $\LL$.

The component decomposition described in the proof strategy
gives the following bounds on truncated two-point functions and covariances
of spin products.

\begin{lemma}\label{lem:clusterexpand}
\label{lem:truncated-reduction}
Let $V\subseteq\LL$ be finite, and recall the measure
$\langle\cdot\rangle_{V;\mathbf K}^{\ff,\mathrm b}$ defined
in~\eqref{eq:bulk-free-state}. For all $x,y\in V$,
\begin{equation}\label{eq:truncated-surface-reduction}
 \langle\sigma_x;\sigma_y\rangle_{V;\mathbf K}^{+}\le \langle\sigma_x\sigma_y\rangle_{V;\mathbf K}^{\ff,\mathrm b}+\sum_{a,b\in V\cap\Sigma}
          \langle\sigma_x\sigma_a\rangle_{V;\mathbf K}^{\ff,\mathrm b}\langle\sigma_y\sigma_b\rangle_{V;\mathbf K}^{\ff,\mathrm b}\langle\sigma_a;\sigma_b\rangle_{V;\mathbf K}^{+}.
\end{equation}
For $o,w\in V\cap\Sigma$ and $x,y\in V$,
\begin{equation}\label{eq:bulk-to-surface}
 \langle\sigma_o\sigma_w;\sigma_x\sigma_y\rangle_{V;\mathbf K}^{\ff}\le\sum_{a,b\in V\cap\Sigma}
          \langle\sigma_a\sigma_y\rangle_{V;\mathbf K}^{\ff,\mathrm b}\langle\sigma_b\sigma_x\rangle_{V;\mathbf K}^{\ff,\mathrm b}\langle\sigma_o\sigma_w;\sigma_a\sigma_b\rangle_{V;\mathbf K}^{\ff}.
\end{equation}
\end{lemma}

\begin{proof}
We first decompose the currents over a connected component as in~\cite{ABF87,DCT16}.
For $u,v,r,s\in V$, define
\[
 \mathcal W_V^\ff(u,v;r,s)=\frac1{(\mathcal Z_V^\ff)^2}
 \sum_{\substack{\partial\mathbf n_1=\{u,v,r,s\}\\
                 \partial\mathbf n_2=\varnothing}}
 w_V^\ff(\mathbf n_1)w_V^\ff(\mathbf n_2)
 \one_{\{u\leftrightarrow v,\ r\leftrightarrow s,\ u\not\leftrightarrow r\}}.
\]
Throughout this proof, connections use $\widehat{\mathbf n_1+\mathbf n_2}$.
Let $T_C^\ff(u,v)$ denote the sum of the weights
$w_C^\ff(\mathbf n_1)w_C^\ff(\mathbf n_2)$ over pairs in
$\Omega_C^\ff\times\Omega_C^\ff$ with sources $\{u,v\}$ and
$\varnothing$, respectively, such that $\widehat{\mathbf n_1+\mathbf n_2}$ connects $u$ to every
vertex of $C$.
If the cluster of $u$ in $\widehat{\mathbf n_1+\mathbf n_2}$ is $C$, then both currents vanish across the boundary of $C$. Decomposing them on $E(C)$ and $E(V\setminus C)$ therefore gives
\begin{equation}\label{eq:pairing-component-factorization}
 \mathcal W_V^\ff(u,v;r,s)=\frac1{(\mathcal Z_V^\ff)^2}
 \sum_{\substack{C\subseteq V:\ u,v\in C\\r,s\notin C}}
 T_C^\ff(u,v)(\mathcal Z_{V\setminus C}^\ff)^2\langle\sigma_r\sigma_s\rangle_{V\setminus C;\mathbf K}^{\ff}.
\end{equation}

To bound the two-point function in~\eqref{eq:pairing-component-factorization},
fix $U\subseteq V$ and $r,s\in U$. Apply
Lemma~\ref{lem:stopped-two-point} with $S=U\setminus\Sigma$.
For $r\in S$, every exit edge has the form
$\{a+e_d,a\}$, where $a\in U\cap\Sigma$, and GKS gives
\[
 \langle\sigma_r\sigma_{a+e_d}\rangle_{S;\mathbf K}^{\ff}\tanh K_{\{a+e_d,a\}}
 \le \langle\sigma_r\sigma_{a+e_d}\rangle_{V;\mathbf K}^{\ff,\mathrm b}\tanh K_{\{a+e_d,a\}}\le \langle\sigma_r\sigma_a\rangle_{V;\mathbf K}^{\ff,\mathrm b}.
\]
Therefore \eqref{eq:stopped-two-point} gives
\begin{equation}\label{eq:first-surface-two-point}
 \langle\sigma_r\sigma_s\rangle_{U;\mathbf K}^{\ff}\le\one_{\{r,s\notin\Sigma\}}\langle\sigma_r\sigma_s\rangle_{V;\mathbf K}^{\ff,\mathrm b}
       +\sum_{a\in U\cap\Sigma}\langle\sigma_r\sigma_a\rangle_{V;\mathbf K}^{\ff,\mathrm b}\langle\sigma_a\sigma_s\rangle_{U;\mathbf K}^{\ff}.
\end{equation}
The indicator includes $r\notin\Sigma$ because, when $r\in\Sigma$, the inequality is immediate from the term $a=r$ in the sum.

Inserting \eqref{eq:first-surface-two-point} into
\eqref{eq:pairing-component-factorization} gives
\begin{align}
 \mathcal W_V^\ff(u,v;r,s)
 &\le \frac1{(\mathcal Z_V^\ff)^2}
 \sum_{\substack{C\subseteq V:\ u,v\in C\\r,s\notin C}}
 T_C^\ff(u,v)(\mathcal Z_{V\setminus C}^\ff)^2 \notag\\
 &\qquad\times\Bigl(\one_{\{r,s\notin\Sigma\}}\langle\sigma_r\sigma_s\rangle_{V;\mathbf K}^{\ff,\mathrm b}
       +\sum_{a\in (V\setminus C)\cap\Sigma}\langle\sigma_r\sigma_a\rangle_{V;\mathbf K}^{\ff,\mathrm b}
       \langle\sigma_a\sigma_s\rangle_{V\setminus C;\mathbf K}^{\ff}\Bigr) \notag\\
 &\le\one_{\{r,s\notin\Sigma\}}\langle\sigma_r\sigma_s\rangle_{V;\mathbf K}^{\ff,\mathrm b}
       \frac1{(\mathcal Z_V^\ff)^2}
 \sum_{C\subseteq V:\ u,v\in C}
 T_C^\ff(u,v)(\mathcal Z_{V\setminus C}^\ff)^2 \notag\\
 &\quad+\sum_{a\in V\cap\Sigma}\langle\sigma_r\sigma_a\rangle_{V;\mathbf K}^{\ff,\mathrm b}
       \frac1{(\mathcal Z_V^\ff)^2}
 \sum_{\substack{C\subseteq V:\ u,v\in C\\a,s\notin C}}
 T_C^\ff(u,v)(\mathcal Z_{V\setminus C}^\ff)^2
 \langle\sigma_a\sigma_s\rangle_{V\setminus C;\mathbf K}^{\ff} \notag\\
 &\le\one_{\{r,s\notin\Sigma\}}\langle\sigma_r\sigma_s\rangle_{V;\mathbf K}^{\ff,\mathrm b}
       \langle\sigma_u\sigma_v\rangle_{V;\mathbf K}^{\ff}
       +\sum_{a\in V\cap\Sigma}\langle\sigma_r\sigma_a\rangle_{V;\mathbf K}^{\ff,\mathrm b}
       \mathcal W_V^\ff(u,v;a,s).
       \label{eq:pairing-one-endpoint}
\end{align}

For \eqref{eq:bulk-to-surface}, the switching lemma
and two applications of \eqref{eq:pairing-one-endpoint}, using $o,w\in\Sigma$, give
\begin{align*}
 \langle\sigma_o\sigma_w;\sigma_x\sigma_y\rangle_{V;\mathbf K}^{\ff}
 &=\mathcal W_V^\ff(o,x;w,y)+\mathcal W_V^\ff(o,y;w,x)\\
 &\le\sum_{a\in V\cap\Sigma}\langle\sigma_a\sigma_y\rangle_{V;\mathbf K}^{\ff,\mathrm b}
       \bigl(\mathcal W_V^\ff(o,x;w,a)+\mathcal W_V^\ff(o,a;w,x)\bigr)\\
 &\le\sum_{a,b\in V\cap\Sigma}\langle\sigma_a\sigma_y\rangle_{V;\mathbf K}^{\ff,\mathrm b}\langle\sigma_b\sigma_x\rangle_{V;\mathbf K}^{\ff,\mathrm b}
       \bigl(\mathcal W_V^\ff(o,b;w,a)+\mathcal W_V^\ff(o,a;w,b)\bigr)\\
 &=\sum_{a,b\in V\cap\Sigma}\langle\sigma_a\sigma_y\rangle_{V;\mathbf K}^{\ff,\mathrm b}\langle\sigma_b\sigma_x\rangle_{V;\mathbf K}^{\ff,\mathrm b}\langle\sigma_o\sigma_w;\sigma_a\sigma_b\rangle_{V;\mathbf K}^{\ff}.
\end{align*}

To prove \eqref{eq:truncated-surface-reduction}, under $\PP_V^{+;\varnothing,\varnothing}$ let
$U=\{z\in V:z\not\leftrightarrow\mathbf g_V\text{ in }\widehat{\mathbf n_1+\mathbf n_2}\}$.
Conditional on $U$, both currents vanish on every edge of $E^+(V)$ leaving $U$,
and their restrictions to $E(U)$
have law $\PP_U^{\ff;\varnothing,\varnothing}$.
The switching lemma, followed by decomposition over $U$,
gives
\begin{equation}\label{eq:ghost-mixture}
 \langle\sigma_x;\sigma_y\rangle_{V;\mathbf K}^{+}
 =\EE_V^{+;\varnothing,\varnothing}
    \bigl[\one_{\{x,y\in U\}}
           \langle\sigma_x\sigma_y\rangle_{U;\mathbf K}^{\ff}\bigr].
\end{equation}
Apply \eqref{eq:first-surface-two-point} twice,
first to $x$ and then to $y$; the second bulk term vanishes because $a\in\Sigma$:
\begin{equation}\label{eq:useful}
 \langle\sigma_x\sigma_y\rangle_{U;\mathbf K}^{\ff}\le \langle\sigma_x\sigma_y\rangle_{U;\mathbf K}^{\ff,\mathrm b}+\sum_{a,b\in U\cap\Sigma}
                 \langle\sigma_x\sigma_a\rangle_{U;\mathbf K}^{\ff,\mathrm b}\langle\sigma_y\sigma_b\rangle_{U;\mathbf K}^{\ff,\mathrm b}\langle\sigma_a\sigma_b\rangle_{U;\mathbf K}^{\ff},\qquad x,y\in U.
\end{equation}
In fact, this inequality holds for every finite $U\subseteq\LL$ and all $x,y\in U$.
Insert it into \eqref{eq:ghost-mixture}, use GKS and apply \eqref{eq:ghost-mixture}
again to obtain
\begin{align*}
 \langle\sigma_x;\sigma_y\rangle_{V;\mathbf K}^+
 &\le \langle\sigma_x\sigma_y\rangle_{V;\mathbf K}^{\ff,\mathrm b}+\sum_{a,b\in V\cap\Sigma}\langle\sigma_x\sigma_a\rangle_{V;\mathbf K}^{\ff,\mathrm b}\langle\sigma_y\sigma_b\rangle_{V;\mathbf K}^{\ff,\mathrm b}
       \EE_V^{+;\varnothing,\varnothing}
       [\one_{\{a,b\in U\}}\langle\sigma_a\sigma_b\rangle_{U;\mathbf K}^{\ff}]\\
 &=\langle\sigma_x\sigma_y\rangle_{V;\mathbf K}^{\ff,\mathrm b}+\sum_{a,b\in V\cap\Sigma}\langle\sigma_x\sigma_a\rangle_{V;\mathbf K}^{\ff,\mathrm b}\langle\sigma_y\sigma_b\rangle_{V;\mathbf K}^{\ff,\mathrm b}\langle\sigma_a;\sigma_b\rangle_{V;\mathbf K}^+,
\end{align*}
proving \eqref{eq:truncated-surface-reduction}.
\end{proof}

We conclude with the source-moving inequality mentioned in the
proof strategy.

\begin{lemma}\label{lem:3switching}
Let $V\subseteq\LL$ be finite and let $A,B,C\subseteq  V$. Then
\begin{equation}\label{eq:generalizedthree-source}
 \langle\sigma_A\rangle_{V;\mathbf K}^{\ff}\langle\sigma_B;\sigma_C\rangle_{V;\mathbf K}^{\ff}
 \le \langle\sigma_A;\sigma_B\rangle_{V;\mathbf K}^{\ff}+\langle\sigma_B;\sigma_A\sigma_C\rangle_{V;\mathbf K}^{\ff}.
\end{equation}
In particular, for $o,w,x,y,z\in V$,
\begin{equation}\label{eq:three-source}
 \langle\sigma_x\sigma_z\rangle_{V;\mathbf K}^{\ff}\langle\sigma_o\sigma_w;\sigma_x\sigma_y\rangle_{V;\mathbf K}^{\ff}
 \le \langle\sigma_o\sigma_w;\sigma_x\sigma_z\rangle_{V;\mathbf K}^{\ff}+\langle\sigma_o\sigma_w;\sigma_y\sigma_z\rangle_{V;\mathbf K}^{\ff}.
\end{equation}
\end{lemma}

\begin{proof}
\begingroup
The difference between the right- and left-hand sides of
\eqref{eq:generalizedthree-source} can be written as
\[
 (1-\langle\sigma_C\rangle_{V;\mathbf K}^{\ff})\langle\sigma_A;\sigma_B\rangle_{V;\mathbf K}^{\ff}+R,\quad
 R=\langle\sigma_C\rangle_{V;\mathbf K}^{\ff}\langle\sigma_A\sigma_B\rangle_{V;\mathbf K}^{\ff}
   +\langle\sigma_B;\sigma_A\sigma_C\rangle_{V;\mathbf K}^{\ff}
   -\langle\sigma_A\rangle_{V;\mathbf K}^{\ff}\langle\sigma_B\sigma_C\rangle_{V;\mathbf K}^{\ff}.
\]
The first term is nonnegative by GKS. For the remainder $R$, the
switching lemma gives
\[
 R=\frac{1}{(\mathcal Z_V^\ff)^2}
 \sum_{\substack{\partial\mathbf n_1=A\triangle B\triangle C\\ \partial\mathbf n_2=\varnothing}}
 w_V^\ff(\mathbf n_1)w_V^\ff(\mathbf n_2)
 \bigl(1+\one_{\mathcal F_C}-\one_{\mathcal F_B}-\one_{\mathcal F_A}\bigr)
 (\mathbf n_1+\mathbf n_2).
\]
It suffices to show that if
$\mathbf n\in\mathcal F_A\cap\mathcal F_B$ has source set $A\Delta B\Delta C$, then $\mathbf n\in \mathcal F_C$.
To see this, consider the multigraph with vertex set $V$ and with $\mathbf n_e$ copies of each edge $e$. Let $E_{\mathbf n}$
be the full edge set and choose $E_A,E_B\subseteq E_{\mathbf n}$ with odd-degree
sets $A,B$, respectively, provided by $\mathcal F_A,\mathcal F_B$. The odd-degree set of $E_{\mathbf n}\triangle E_A\triangle E_B$
is $C$, so $\mathbf n\in\mathcal F_C$.
This proves \eqref{eq:generalizedthree-source}. 

Taking
$A=\{x,z\}$, $B=\{o,w\}$ and $C=\{x,y\}$ gives \eqref{eq:three-source}.
\endgroup
\end{proof}

\section{Sharpness and the surface transition curve}\label{sec:sharpness}
\label{sec:curve}

In Section~\ref{subsec:main-sharpness}, we state three ingredients and combine them to prove Theorem~\ref{thm:sharpness}. The next three subsections prove these ingredients. Section~\ref{subsec:quantitative-regularity} establishes the cubic behaviour of $J_c$ at zero. Section~\ref{subsec:slab-model} gives the finite-height slab approximation used in the proof of Theorem~\ref{thm:truncated}.

\subsection{Proof of Theorem~\ref{thm:sharpness}}
\label{subsec:main-sharpness}

Define
\begin{equation}\label{eq:exponential-region-definition}
 \cE=\{(J,K)\mathrel{\in} (0,\infty)\times(0,\Kc):\text{\textbf{(EXP)} holds}\}.
\end{equation}

We begin with directional sharpness.

\begin{proposition}\label{prop:radial}
If $J>0$, $0<K<\Kc$ and
$\langle\sigma_0\rangle^+_{J,K}=0$, then
$(\beta J,\beta K)\in\cE$ for every $0<\beta<1$.
\end{proposition}

Proposition~\ref{prop:radial} gives directional sharpness, but does
not by itself establish \textbf{(EXP)} throughout $R_{\rm I}$.
For example, suppose that
$J_c(K)>\lim_{k\downarrow K}J_c(k)$ for some
$K\in(0,\Kc)$. If
$\lim_{k\downarrow K}J_c(k)<J<J_c(K)$,
the proposition does not yet establish \textbf{(EXP)} at $(J,K)$. We choose a line segment $\gamma$ from a nearby point of $\cE$ to $(J,K)$
so that its slope in the $(K,J)$-plane is $-C_{(J,K)}$
(see~\eqref{eq:somesegment}).
The derivative comparison~\eqref{eq:bulk-surface-derivative} ensures that
the free surface two-point functions do not increase as we move along
$\gamma$ towards $(J,K)$, as long as we remain in $\cE$
(see~\eqref{eq:compensating-line}). The properties of $\cE$ stated in Proposition~\ref{thm:decay-region} exclude
a first exit from $\cE$, so the entire segment, including
$(J,K)$, lies in $\cE$. This rules out the jump described above. The proof below makes this argument precise.
\par

\begin{proposition}
\phantomsection\label{thm:decay-region}
\begin{enumerate}[label=\textup{(\alph*)}]
\item For $J>0$ and $0<K<\Kc$, \textbf{(EXP)}
 holds if and only if there exist $C,c>0$ such that
 \begin{equation}\label{eq:surface-exp-region}
 \langle\sigma_x\sigma_y\rangle^\ff_{J,K}
 \le Ce^{-c|x-y|}\qquad(x,y\in\Sigma).
 \end{equation}
\item The set $\cE$ is open and coordinatewise downward closed.
 
\item \textbf{(EXP)} holds locally uniformly in $\cE$: for every
 compact set $A\subseteq\cE$, there are
 $C_A,c_A>0$ such that
 \[
 \langle\sigma_x\sigma_y\rangle^+_{J,K}
 \le C_Ae^{-c_A|x-y|}
 \qquad((J,K)\in A,\ x,y\in\LL).
 \]
 In addition, the Gibbs state is unique throughout $\cE$.
\end{enumerate}
\end{proposition}

\begin{lemma}\phantomsection\label{lem:derivative-comparison}
\begin{enumerate}[label=\textup{(\alph*)}]
\item For every fixed $x,y\in\LL$, the two-point function with free b.c.,
 $(J,K)\mapsto\langle\sigma_x\sigma_y\rangle^\ff_{J,K}$,
 is $C^1$ on $\cE$.
\item Let $(J_0,K_0)\in\boldsymbol{\partial}\cE:=\partial\cE \cap \bigl((0,\infty)\times(0,\Kc)\bigr)$. There are a neighbourhood
 $U\subseteq(0,\infty)\times(0,\Kc)$ of $(J_0,K_0)$ and $C=C_{(J_0,K_0)}>0$
 such that
 \begin{equation}\label{eq:bulk-surface-derivative}
 \partial_K\langle\sigma_x\sigma_y\rangle^\ff_{J,K}
 \le C\partial_J\langle\sigma_x\sigma_y\rangle^\ff_{J,K}
 \qquad((J,K)\in U\cap\cE,\ x,y\in\Sigma).
 \end{equation}
\item For every $(J,K)\in\cE$ and $x,y\in\Sigma$,
 \begin{equation}\label{eq:reverse-derivative-comparison}
 \kappa(K)\partial_J\langle\sigma_x\sigma_y\rangle^\ff_{J,K}
 \le\partial_K\langle\sigma_x\sigma_y\rangle^\ff_{J,K},
 \qquad \kappa(K)=\frac{\tanh^2K}{(d-1)(1+\tanh K)}.
 \end{equation}
\end{enumerate}
\end{lemma}

We now combine these three ingredients to prove Theorem~\ref{thm:sharpness}.

\begin{proof}[Proof of Theorem~\ref{thm:sharpness}]
\proofstep{Step 1. Exponential decay.} We first prove \textbf{(EXP)} throughout $R_{\rm I}$.
Suppose, to the contrary, that some $(J,K)\in R_{\rm I}$ does
not belong to $\cE$. Since $\langle\sigma_0\rangle^+_{J,K}=0$,
Proposition~\ref{prop:radial} gives
\((\beta J,\beta K)\in\cE\) for every $0<\beta<1$.
Letting $\beta\uparrow1$ shows that $(J,K)\in\boldsymbol{\partial}\cE$.
Let $C=C_{(J,K)},U$ be given by Lemma~\ref{lem:derivative-comparison}(b)
at this point, and choose $J<J_2<J_c(K)$.
\par

For sufficiently small $\varepsilon\in(0,K)$, we have
$J+C\varepsilon<(1-\varepsilon/K)J_2$. Decreasing $\varepsilon$ if necessary, we may assume that the segment
\begin{equation}\label{eq:somesegment}
     \gamma(s)=(J+C(\varepsilon-s),K-\varepsilon+s),
 \qquad 0\le s\le\varepsilon,
\end{equation}
lies in $U$. 
Applying Proposition~\ref{prop:radial} at $(J_2,K)$ gives
\(((1-\varepsilon/K)J_2,K-\varepsilon)\in\cE\).
Downward closure therefore puts
$(J+C\varepsilon,K-\varepsilon)$ in $\cE$.
Since $\gamma(0)\in\cE$ and $\gamma(\varepsilon)\notin\cE$,
openness gives a first exit time $s_*\in(0,\varepsilon]$,
with $\gamma(s)\in\cE$ for $s<s_*$ and
$\gamma(s_*)\notin\cE$. For $0\le s<s_*$, \eqref{eq:bulk-surface-derivative} gives
\begin{equation}\label{eq:compensating-line}
 \frac{d}{ds}\langle\sigma_x\sigma_y\rangle^\ff_{\gamma(s)}
 =-C\partial_J\langle\sigma_x\sigma_y\rangle^\ff_{\gamma(s)}
   +\partial_K\langle\sigma_x\sigma_y\rangle^\ff_{\gamma(s)}
 \le0\qquad(x,y\in\Sigma).
\end{equation}
Hence the free surface two-point functions along the segment before $s_*$
satisfy the same exponential bound as at $\gamma(0)$.
This bound also holds at $\gamma(s_*)$: free correlations are
lower semicontinuous, being suprema of their continuous
finite-volume counterparts. Proposition~\ref{thm:decay-region}(a)
then gives $\gamma(s_*)\in\cE$, a contradiction.
Thus every $(J,K)\in R_{\rm I}$ belongs to $\cE$, proving
\textbf{(EXP)} throughout $R_{\rm I}$. Conversely, suppose $(J,K)\in\cE$. Then openness implies that $(J',K)\in \cE$ for some $J'>J$. \textbf{(EXP)}
forces $\langle\sigma_0\rangle^+_{J',K}=0$, hence $J<J_c(K)$.
Consequently,
\begin{equation}\label{eq:decay-region-identification}
 (J,K)\in\cE\quad\Longleftrightarrow\quad J<J_c(K)
 \qquad(J>0,\ 0<K<\Kc).
\end{equation}
\proofstep{Step 2. Local Lipschitz continuity of $J_c$.}
Fix $K_0\in(0,\Kc)$ and
put $J_0=J_c(K_0)$. By \eqref{eq:decay-region-identification},
$(J_0,K_0)\in\boldsymbol{\partial}\cE$. Let $C=C_{(J_0,K_0)},U$ be given by
Lemma~\ref{lem:derivative-comparison}(b). Choose $a>0$
and an open interval $I\ni K_0$ such that
\[
 [J_0-2a,J_0+2a]\times\overline I\subseteq U,
 \qquad C|I|<a/2,
\]
and $(J_0-a,K)\in\cE$ for every $K\in I$; the last condition
follows from openness at $(J_0-a,K_0)$.
Thus $J_c(K)>J_0-a$ on $I$. For $K_1<K_2$ in $I$ and $\varepsilon>0$ sufficiently small, the
segment
\[
 (\min \{J_c(K_1),J_0+a\}-\varepsilon-Cs,K_1+s),
 \qquad 0\le s\le K_2-K_1,
\]
stays in $U$. Since its starting point belongs to $\cE$,
the same argument gives
\begin{equation}\label{eq:magic}
     \min \{J_c(K_1),J_0+a\}-\varepsilon-C(K_2-K_1)<J_c(K_2).
\end{equation}
For $K_1<K_0$ in $I$, set $K_2=K_0$ in \eqref{eq:magic} and let
$\varepsilon\downarrow0$. Since $C|I|<a/2$, we obtain

\[
 \min\{J_c(K_1),J_0+a\}\le J_0+C(K_0-K_1)<J_0+a.
\]
Thus $J_c(K_1)<J_0+a$. For $K_1\ge K_0$ in $I$, monotonicity gives
$J_c(K_1)\le J_0$. Returning to \eqref{eq:magic} and letting
$\varepsilon\downarrow0$, we get

\[
 J_c(K_1)-J_c(K_2)\le C(K_2-K_1)
 \qquad(K_1<K_2,\ K_1,K_2\in I).
\]
This proves local Lipschitz continuity.

\proofstep{Step 3. Lower bound on the decrease of $J_c$.}
Take $0<K_1<K_2<\Kc$ and $0<j<J_c(K_2)$,
and consider
\[
 \gamma(s)=\left(j+\int_{K_2-s}^{K_2}\kappa(u)\,du,\ K_2-s\right),
 \qquad 0\le s\le K_2-K_1.
\]
While $\gamma(s)\in\cE$, Lemma~\ref{lem:derivative-comparison}(a) and (c) give $\frac{d}{ds}\langle\sigma_x\sigma_y\rangle^\ff_{\gamma(s)}\le 0$ for every $x,y\in\Sigma$. By \eqref{eq:decay-region-identification}, $\gamma(0)\in\cE$.
The same first-exit argument therefore keeps the whole
path in $\cE$. Thus $J_c(K_1)-j\ge\int_{K_1}^{K_2}\kappa(u)\,du$. Letting $j\uparrow J_c(K_2)$ yields 
\begin{equation}\label{eq:quantitative-decrease}
 J_c(K_1)-J_c(K_2)\ge\int_{K_1}^{K_2}\kappa(u)\,du, \qquad (0<K_1<K_2<K_c(d)).
\end{equation}
This completes the proof of Theorem~\ref{thm:sharpness}.
\end{proof}

\subsection{Directional sharpness}\label{subsec:radial-sharpness}

We prove Proposition~\ref{prop:radial} by adapting the
$\varphi_\beta$ method of Duminil-Copin and Tassion~\cite{DCT16} to the semi-infinite setting.
For finite $S\subseteq\LL$ containing $0$, define
\begin{equation}\label{eq:radial-flux}
 \varphi_{J,K}(S)=
 \sum_{\substack{x\in S,\ y\in\LL\setminus S\\x\sim y}}
 \tanh K_{\{x,y\}}\,
 \langle\sigma_0\sigma_x\rangle^\ff_{S;J,K}.
\end{equation}

Recall the notation $\langle\cdot\rangle^\ff_{\Lambda;\alpha t,t,h}$ from
Section~\ref{subsec:notation}; it is the free b.c. Ising measure on $\Lambda$ with coupling constant $\alpha t$ on surface edges and $t$ on bulk edges, and with external fields $h$ on every vertex.
Before proving Proposition~\ref{prop:radial}, we recall the following lemma. For its proof, see~\cite[Lemma~2.6 and Remark~2.3]{DCT16} and the correction~\cite{DCT18}.

\begin{lemma}[{\cite{DCT16,DCT18}}]\label{lem:radial-differential}
Fix $\alpha,h>0$.
Let $\Lambda_n\uparrow\LL$ be finite boxes containing $0$, and set
$m_{\Lambda_n}(t)=\langle\sigma_0\rangle^\ff_{\Lambda_n;\alpha t,t,h}$ for $t>0$.
For every $n\ge1$ and $t>0$,
\begin{equation}\label{eq:radial-differential}
 m_{\Lambda_n}'(t)
 \ge\frac{1-m_{\Lambda_n}(t)^2}{t}
 \inf_{\substack{S\subseteq\Lambda_n\\0\in S}}\varphi_{\alpha t,t}(S)
 -\frac{\epsilon_{\Lambda_n}(t,h)}{\tanh h}.
\end{equation}
Here, for fixed $t,h>0$, the boundary error satisfies
\begin{equation}\label{eq:boundary-error-limit}
 \begin{gathered}
 \epsilon_{\Lambda_n}(t,h):=\sum_{\substack{x\in\Lambda_n,\ y\in\LL\setminus\Lambda_n\\x\sim y}}
 \frac{K_{\{x,y\}}}t
 \langle\sigma_0;\sigma_x\rangle^\ff_{\Lambda_n;\alpha t,t,h}\longrightarrow0,\quad 
 0\le\epsilon_{\Lambda_n}(t,h)\le\frac{2d\max\{1,\alpha\}}h.
 \end{gathered}
\end{equation}
Note that in \eqref{eq:boundary-error-limit}, $K_{\{x,y\}}$ is $\alpha t$ for surface edges and $t$ for bulk edges.
\end{lemma}

\begin{proof}[Proof of Proposition~\ref{prop:radial}]
We follow the proof of~\cite[Theorem~2.1]{DCT16}, adapting the finite-size
criterion to our semi-infinite setting.
Fix $0<k_-\le k_+<\Kc$. Write
$B_L=\{-L,\ldots,L\}^d$ and
$\partial B_L=\{x\in\ZZ^d:|x|_\infty=L\}$.
Choose an integer $L\ge1$ such that
\begin{equation}\label{eq:radial-bulk-scale}
 b_L:=2d\tanh k_+\sum_{x\in\partial B_L}
 \langle\sigma_0\sigma_x\rangle^\ff_{\ZZ^d,k_+}<1.
\end{equation}
Such an $L$ exists by \eqref{eq:bulk-two-point-decay}. Set $\vartheta=(\tanh k_-)^L$. We claim the following finite-size criterion: for every $J>0$ and $K\in[k_-,k_+]$,
if some finite $S\subseteq\LL$ containing $0$ satisfies
$\varphi_{J,K}(S)<\vartheta$, then $(J,K)\in\cE$.

To prove this implication, suppose that such a set $S$ exists.
The set $S$ must contain $(\mathbf0,l)$ for $0\le l\le L$.
Otherwise, at the first missing height $l_0\le L$, the vertical
path and GKS give
\[
 \varphi_{J,K}(S)
 \ge\tanh K\,
 \langle\sigma_0\sigma_{(\mathbf0,l_0-1)}\rangle^\ff_{S;J,K}
 \ge(\tanh K)^{l_0}\ge\vartheta,
\]
a contradiction. For $z=(\mathbf u,l)$, take
$S_z=S+(\mathbf u,0)$ when $l\le L$, and $S_z=z+B_L$ otherwise. 
Put $\delta=\max\{\varphi_{J,K}(S)/\vartheta,b_L\}<1$.
For $l\le L$, GKS and 
$\langle\sigma_0\sigma_{(\mathbf0,l)}\rangle^\ff_{S;J,K}
\ge\vartheta$ imply
\begin{equation}\label{eq:key-bound}
 \sum_{\substack{x\in S_z,\ y\in\LL\setminus S_z\\x\sim y}}
 \tanh K_{\{x,y\}}\,
 \langle\sigma_z\sigma_x\rangle^\ff_{S_z;J,K}\le\delta.
\end{equation}
For $l>L$, GKS and \eqref{eq:radial-bulk-scale} give the same bound.
All sets $S_z$ have diameter at most
$R=\max\{\diam S,2dL\}$ in the $\ell^1$ metric.
Apply \eqref{eq:plus-simon} in volumes containing these sets
and their neighbours, then exhaust $\LL$. Iteration of
\eqref{eq:key-bound} gives
\begin{equation}\label{eq:radial-contraction-decay}
 \langle\sigma_x\sigma_y\rangle^+_{J,K}
 \le\delta^{\lfloor|x-y|/(R+1)\rfloor}
 \qquad(x,y\in\LL).
\end{equation}
This proves the finite-size criterion.

Suppose $\langle\sigma_0\rangle^+_{J,K}=0$ yet $(\beta J,\beta K)\notin\cE$ for some $\beta\in (0,1)$. Take $\alpha=J/K$.
GKS implies
$(\alpha t,t)\notin\cE$ for $t\in[\beta K,K]$. 
Applying the finite-size criterion just proved with $k_-=\beta K$
and $k_+=K$ gives $\vartheta>0$ such that
\begin{equation}\label{eq:added}
     \varphi_{\alpha t,t}(S)\ge\vartheta
     \qquad(t\in[\beta K,K],\ S\subseteq\LL\text{ finite},\ 0\in S).
\end{equation}

Fix $h>0$ and use the notation of
Lemma~\ref{lem:radial-differential}.
By \eqref{eq:radial-differential} and \eqref{eq:added}, we obtain
\[
 m_{\Lambda_n}'(t)\ge\frac{\vartheta}{t}\bigl(1-m_{\Lambda_n}(t)^2\bigr)
 -\frac{\epsilon_{\Lambda_n}(t,h)}{\tanh h}.
\]
Since $m_{\Lambda_n}(t)<1$ uniformly in $n\ge1$ and $t\in[\beta K,K]$,
divide by $1-m_{\Lambda_n}(t)^2$ and integrate from $\beta K$ to $K$.
Estimate~\eqref{eq:boundary-error-limit} permits dominated convergence
along $\Lambda_n\uparrow\LL$, giving
\[
 \artanh\langle\sigma_0\rangle^\ff_{J,K,h}
 \ge\vartheta\log(1/\beta).
\]
Letting $h\downarrow0$ gives\footnote{Here we use the fact that
$\langle\cdot\rangle^+_{J,K}=\lim_{h\downarrow0}\langle\cdot\rangle^\ff_{J,K,h}$
for every local function. At $h>0$ the plus and free measures coincide~\cite[Lemma~3.7]{FP87-1}. For an increasing local function $f$, monotonicity gives 
$\langle f\rangle^+_{J,K}
=\inf_\Lambda\inf_{h>0}\langle f\rangle^+_{\Lambda;J,K,h}
=\inf_{h>0}\inf_\Lambda\langle f\rangle^+_{\Lambda;J,K,h}
=\lim_{h\downarrow0}\langle f\rangle^\ff_{J,K,h}$.
Increasing cylinder events span all local functions.}
\[
 0=\langle\sigma_0\rangle^+_{J,K}
 \ge\tanh\bigl(\vartheta\log(1/\beta)\bigr)>0.\qedhere
\]

\end{proof}

\begin{remark}\label{rem:critical-surface-lower-bound}
The same method as in~\cite[Section~2.2]{DCT16}
gives a polynomial lower bound at surface criticality.
For every $0<K<K_c(d)$, there exists $c_K>0$ such that
\[
\langle\sigma_0\sigma_x\rangle^\varnothing_{J_c(K),K}
\ge c_K(1+|x|)^{-(d-2)}
\qquad (x\in\Sigma).
\]
Indeed, the criterion above
and~\eqref{eq:decay-region-identification} give
$\varphi_{J_c(K),K}(S)\ge(\tanh K)^L>0$
for every finite $S\ni0$, where $L$ is chosen as
in~\eqref{eq:radial-bulk-scale} with $k_-=k_+=K$.
For $S_n=\{-n,\ldots,n\}^{d-1}\times\{0,\ldots,n\}$, \eqref{eq:first-surface-two-point}, GKS and \eqref{eq:bulk-two-point-decay} give
\[
 \langle\sigma_0\sigma_{(u,h)}\rangle^\ff_{S_n;J_c(K),K}
 \le Ce^{-ah}\sum_{v\in\ZZ^{d-1}}e^{-a|u-v|}
       \langle\sigma_0\sigma_{(v,0)}\rangle^\ff_{J_c(K),K}.
\]
On the sides of $S_n$, $|u|_\infty=n$. If $|u-v|<n/2$, the Messager--Miracle-Sol\'e inequalities~\cite{MMS77,Heg77} give
$\langle\sigma_0\sigma_{(v,0)}\rangle^\ff_{J_c(K),K}\le\langle\sigma_0\sigma_{\lfloor n/2\rfloor e_1}\rangle^\ff_{J_c(K),K}$.
The remaining terms in the sum contribute $O(e^{-bn})$ for some $0<b<a$.
Summing over vertices on the sides and on the top of $S_n$ thus gives
\[
 (\tanh K)^L\le\varphi_{J_c(K),K}(S_n)
 \le Cn^{d-2}\langle\sigma_0\sigma_{\lfloor n/2\rfloor e_1}\rangle^\ff_{J_c(K),K}
     +Cn^{d-1}e^{-bn}.
\]
For $x\in\Sigma$, the Messager--Miracle-Sol\'e inequalities give
$\langle\sigma_0\sigma_x\rangle^\ff_{J_c(K),K}\ge\langle\sigma_0\sigma_{|x|e_1}\rangle^\ff_{J_c(K),K}$.
\end{remark}

\subsection{The decay region}
\label{subsec:coupling-comparison}
\label{subsec:exponential-region}

Now we prove Proposition~\ref{thm:decay-region}.

\begin{proof}[Proof of Proposition~\ref{thm:decay-region}(a)]
Necessity follows from GKS. Conversely, suppose
\eqref{eq:surface-exp-region} holds.
Applying \eqref{eq:useful} in finite volumes $U$, using GKS and letting $U\uparrow\LL$ gives
\[
 \langle\sigma_x\sigma_y\rangle^\ff_{J,K}
 \le\langle\sigma_x\sigma_y\rangle^\ff_{\ZZ^d,K}
 +\sum_{a,b\in\Sigma}
 \langle\sigma_x\sigma_a\rangle^\ff_{\ZZ^d,K}
 \langle\sigma_y\sigma_b\rangle^\ff_{\ZZ^d,K}
 \langle\sigma_a\sigma_b\rangle^\ff_{J,K}.
\]
The bounds \eqref{eq:bulk-two-point-decay} and
\eqref{eq:surface-exp-region} imply exponential decay of the free
two-point function $\langle\sigma_x\sigma_y\rangle^\ff_{J,K}$ for all $x,y\in\LL$.
Thus, for $S_R(z)=(z+\{-R,\ldots,R\}^d)\cap\LL$ and sufficiently large $R$,
\begin{equation}\label{eq:uniform-flux-criterion}
 \sup_{z\in\LL}
 \sum_{\substack{x\in S_R(z),\ y\in\LL\setminus S_R(z)\\x\sim y}}
 \tanh K_{\{x,y\}}\,
 \langle\sigma_z\sigma_x\rangle^\ff_{S_R(z);J,K}<1.
\end{equation}
The iteration of
\eqref{eq:plus-simon} used in the proof of
Proposition~\ref{prop:radial}, now with the sets $S_R(z)$,
gives \textbf{(EXP)}.
\end{proof}

\begin{proof}[Proof of Proposition~\ref{thm:decay-region}(b)]
Downward closure follows from GKS. At any $(J,K)\in\cE$,
choose $R$ satisfying \eqref{eq:uniform-flux-criterion} and
$q\in(0,1)$ strictly larger than its left-hand side. Up to horizontal
translation, this is a finite collection of strict inequalities:
the heights $0,\ldots,R$, and one bulk type for heights greater than
$R$. Finite-volume continuity preserves them, with the same $q<1$,
in a neighbourhood of $(J,K)$. Iterating \eqref{eq:plus-simon} as in the proof of
Proposition~\ref{prop:radial} gives \textbf{(EXP)} throughout
this neighbourhood, proving openness.
\end{proof}

\begin{proof}[Proof of Proposition~\ref{thm:decay-region}(c)]
The neighbourhood just obtained has a common scale $R$ and
contraction constant $q<1$. Since the exponential bound from the
iteration depends only on $R,q$, it holds uniformly in this
neighbourhood. \textbf{(EXP)} implies that the plus magnetization vanishes at every vertex. This gives uniqueness.
\end{proof}

\subsection{Comparison of derivatives}\label{subsec:derivative-comparison}

We first justify the differentiation formulas in infinite volume on $\cE$.
We then prove the two comparison inequalities in
Lemma~\ref{lem:derivative-comparison}.

\begin{lemma}
\label{lem:coupling-differentiation}
For fixed $x,y\in\LL$, the free two-point function is $C^1$
on $\cE$, with
\begin{equation}\label{eq:bulk-derivative-identities}
 \partial_J\langle\sigma_x\sigma_y\rangle^\ff_{J,K}
 =\sum_{\substack{\{u,v\}\in E(\LL)\\\{u,v\}\subseteq\Sigma}}
 \langle\sigma_x\sigma_y;\sigma_u\sigma_v\rangle^\ff_{J,K},\quad \partial_K\langle\sigma_x\sigma_y\rangle^\ff_{J,K}
 =\sum_{\substack{\{u,v\}\in E(\LL)\\\{u,v\}\nsubseteq\Sigma}}
 \langle\sigma_x\sigma_y;\sigma_u\sigma_v\rangle^\ff_{J,K}.
\end{equation}
\end{lemma}

\begin{proof}
Finite-volume differentiation gives \eqref{eq:bulk-derivative-identities} with the
sums restricted to edges of the volume.
To pass to infinite volume, work in a small parameter neighbourhood $U$
whose closure is contained in $\cE$. The local uniform decay in Proposition~\ref{thm:decay-region}(c) gives constants $C_0,c_0>0$
such that
\[
 \langle\sigma_u\sigma_v\rangle^+_{J,K}
 \le C_0e^{-c_0|u-v|}
 \qquad((J,K)\in U,\ u,v\in\LL).
\]
GKS and the Lebowitz inequality~\cite{Leb74} imply
\begin{equation}\label{eq:summable}
     0\le
 \langle\sigma_x\sigma_y;\sigma_u\sigma_v\rangle_{\Lambda;J,K}^{\ff}
 \le C_0^2\left(
 e^{-c_0(|x-u|+|y-v|)}+e^{-c_0(|x-v|+|y-u|)}\right).
\end{equation}
The right-hand side is summable over nearest-neighbour pairs $u,v$,
uniformly in the volume $\Lambda$ and in $U$.
For every finite $A\subseteq\LL$, the maps
$(J,K)\mapsto\langle\sigma_A\rangle^\ff_{J,K}$ and
$(J,K)\mapsto\langle\sigma_A\rangle^+_{J,K}$ are lower and upper
semicontinuous, respectively, by their monotone finite-volume approximations.
Uniqueness on $\cE$ makes these expectations equal and continuous.
GKS and Dini's theorem therefore give locally uniform convergence of
each covariance $\langle\sigma_x\sigma_y;\sigma_u\sigma_v\rangle_{\Lambda;J,K}^{\ff}$. By~\eqref{eq:summable}, the finite-volume sums
converge locally uniformly to the corresponding sums in
\eqref{eq:bulk-derivative-identities}. Thus the
infinite-volume two-point functions are $C^1$ on $\cE$,
and \eqref{eq:bulk-derivative-identities} holds there.
\end{proof}

\begin{proof}[Proof of Lemma~\ref{lem:derivative-comparison}(a)]
This follows directly from Lemma~\ref{lem:coupling-differentiation}.
\end{proof}

The next proposition combines Lemmas~\ref{lem:clusterexpand}
and~\ref{lem:3switching} and will be applied at points of $R_{\rm I}$
near the surface transition curve. The proof makes the role of each
lemma clear.

\begin{proposition}
\label{prop:bulk-surface-derivative-comparison}
Fix $0<K_*<\Kc$, and let $c_*=c_b(K_*)$ be the rate
in \eqref{eq:bulk-two-point-decay}. Given
$v\in\Sigma\setminus\{0\}$ and $0<\eta<c_*/(4d)$, there is a
constant $C=C(d,K_*,v,\eta)$ such that
\[
 \partial_{K}\langle\sigma_x\sigma_y\rangle^\ff_{J,K}
 \le C\partial_{J}\langle\sigma_x\sigma_y\rangle^\ff_{J,K}
 \qquad(x,y\in\Sigma)
\]
whenever $(J,K)\in\cE$, $0<K\le K_*$ and
\begin{equation}\label{eq:correlation-lower-bound}
 \langle\sigma_0\sigma_v\rangle^\ff_{J,K}>e^{-\eta|v|}.
\end{equation}
\end{proposition}

\begin{proof}
We first transfer the bulk covariance sum to the surface.
Fix $x,y\in\Sigma$. Set
\begin{equation}\label{eq:def-A}
 A(r)=\sum_{a\in\Sigma}
 \langle\sigma_x\sigma_y;\sigma_a\sigma_{a+r}\rangle_{J,K}^{\ff},
 \qquad
 S=\sum_{i=1}^{d-1} A(e_i)
   =\partial_{J}\langle\sigma_x\sigma_y\rangle_{J,K}^{\ff}.
\end{equation}

Define
\[
 Q(r)=
 \sum_{\substack{u,v\in\LL,\ u\sim v\\\{u,v\}\nsubseteq\Sigma}}
 \langle\sigma_0\sigma_v\rangle_{\ZZ^d,K_*}^{\ff}
 \langle\sigma_r\sigma_u\rangle_{\ZZ^d,K_*}^{\ff}.
\]
Apply \eqref{eq:bulk-to-surface} and 
compare with the Ising model on $\ZZ^d$ with coupling constant $K_*$; then take the infinite-volume limit to obtain
\begin{equation}\label{eq:bulk-derivative-kernel}
 \partial_{K}\langle\sigma_x\sigma_y\rangle_{J,K}^{\ff}
 \le \sum_{r\in\Sigma}Q(r)A(r).
\end{equation}
For $u\sim v$, we have $|v|+|u-r|\ge |r|-1$.
Using~\eqref{eq:bulk-two-point-decay},
\begin{equation}\label{eq:Qbound}
     Q(r)
 \le C_1e^{-c_*|r|/2}
 \sum_{\substack{u,v\in\LL,\ u\sim v\\\{u,v\}\nsubseteq\Sigma}}
 e^{-c_*|v|/2}e^{-c_*|u-r|/2} \le C_2e^{-c_*|r|/2}.
\end{equation}

It remains to bound $A(r)$ in terms of $S$.
We have $A(0)=0$, $A(-r)=A(r)$, and
$A(\pm e_i)\le S$. Lemma~\ref{lem:3switching}, horizontal
translation invariance, and summation over $a$ give
\begin{equation}\label{eq:abstract-source-moving}
 \langle\sigma_0\sigma_s\rangle_{J,K}^{\ff}A(r)
 \le A(s)+A(r-s).
\end{equation}

Set $\alpha=\eta|v|/|v|_\infty$.
By the Messager--Miracle-Sol\'e inequalities and \eqref{eq:correlation-lower-bound},
\[
 \langle\sigma_0\sigma_{|v|_\infty e_1}\rangle^\ff_{J,K}
 \ge \langle\sigma_0\sigma_v\rangle^\ff_{J,K}>e^{-\eta|v|}.
\]
For $s\in\Sigma$, let $q=\lceil |s|/|v|_\infty\rceil$.
Since $q|v|_\infty\ge |s|\ge (q-1)|v|_\infty$, the Messager--Miracle-Sol\'e inequalities and GKS give
\[
 \begin{aligned}
 \langle\sigma_0\sigma_s\rangle^\ff_{J,K}
 \ge \langle\sigma_0\sigma_{q|v|_\infty e_1}\rangle^\ff_{J,K}\ge \bigl(\langle\sigma_0\sigma_{|v|_\infty e_1}\rangle^\ff_{J,K}\bigr)^q
 \ge e^{-\eta q|v|} \ge e^{-\eta|v|} e^{-\alpha|s|}.
 \end{aligned}
\]
We prove by induction on $\ell=|r|\ge1$ that
\begin{equation}\label{eq:induction}
     A(r)\le
 \ell\,e^{\eta\lceil\log_2\ell\rceil|v|}
 e^{\alpha(\ell-1)}S.
\end{equation}
Indeed, the case $\ell=1$ follows from $A(\pm e_i)\le S$.
For $\ell\ge2$, choose $w$ so that 
$|w|=\lfloor\ell/2\rfloor$ and $|r-w|=\lceil\ell/2\rceil$.
Applying \eqref{eq:abstract-source-moving} and then using the induction hypothesis gives
\[
 A(r)
 \le e^{\eta|v|}e^{\alpha \lfloor\ell/2\rfloor}\bigl(A(w)+A(r-w)\bigr) \le e^{\eta|v|}e^{\alpha \lfloor\ell/2\rfloor}
       \ell e^{\eta(\lceil\log_2\ell\rceil-1)|v|}
       e^{\alpha(\lceil\ell/2\rceil-1)}S.
\]
This proves \eqref{eq:induction}. Since
$\lceil\log_2\ell\rceil\le 1+\log_2\ell$ and $\alpha\le d\eta$,
we obtain
\begin{equation}\label{eq:A-transport}
 A(r)\le
 e^{\eta|v|}(1+|r|)^{1+\log_2(e)\eta|v|} e^{d\eta|r|}S.
\end{equation}

Notice that $\eta, v$ are fixed, substituting \eqref{eq:Qbound} and \eqref{eq:A-transport} into
\eqref{eq:bulk-derivative-kernel} and using $d\eta<c_*/4$
proves the proposition.
\end{proof}

We now deduce Lemma~\ref{lem:derivative-comparison}(b) from
Proposition~\ref{prop:bulk-surface-derivative-comparison} and prove part~(c)
by applying Lemma~\ref{lem:3switching} directly.

\begin{proof}[Proof of Lemma~\ref{lem:derivative-comparison}(b)]
Choose $K_0<K_*<\Kc$ and
$0<\eta<c_b(K_*)/(4d)$. Since $\cE$ is open,
$(J_0,K_0)\notin\cE$. By
Proposition~\ref{thm:decay-region}(a), free surface exponential
decay fails there. This gives
$v\in\Sigma\setminus\{0\}$ with
$\langle\sigma_0\sigma_v\rangle^\ff_{J_0,K_0}>e^{-\eta|v|}$.
Thus there is a finite
$V\supseteq\{0,v\}$ such that $\langle\sigma_0\sigma_v\rangle^\ff_{V;J_0,K_0}>e^{-\eta|v|}$.
By finite-volume continuity, this inequality persists in a
neighbourhood $U\subseteq(0,\infty)\times(0,K_*)$ of $(J_0,K_0)$. 
Proposition~\ref{prop:bulk-surface-derivative-comparison} now gives
the claimed derivative comparison on $U\cap\cE$.
\end{proof}

\begin{proof}[Proof of Lemma~\ref{lem:derivative-comparison}(c)]
Fix $(J,K)\in\cE$ and $x,y\in\Sigma$. Write $t=\tanh K$.
For a surface edge $\{a,b\}$ with $b=a+e_i$, $1\le i\le d-1$,
put $a'=a+e_d$ and $b'=b+e_d$. Taking the infinite-volume limit in
Lemma~\ref{lem:3switching} and using 
$\langle\sigma_a\sigma_{a'}\rangle^\ff_{J,K}\ge t$ and
$\langle\sigma_b\sigma_{b'}\rangle^\ff_{J,K}\ge t$ gives
\[
\begin{aligned}
 t\langle\sigma_x\sigma_y;\sigma_a\sigma_b\rangle^\ff_{J,K}
 &\le\langle\sigma_x\sigma_y;\sigma_a\sigma_{a'}\rangle^\ff_{J,K}
     +\langle\sigma_x\sigma_y;\sigma_b\sigma_{a'}\rangle^\ff_{J,K},\\
 t\langle\sigma_x\sigma_y;\sigma_b\sigma_{a'}\rangle^\ff_{J,K}
 &\le\langle\sigma_x\sigma_y;\sigma_b\sigma_{b'}\rangle^\ff_{J,K}
     +\langle\sigma_x\sigma_y;\sigma_{a'}\sigma_{b'}\rangle^\ff_{J,K}.
\end{aligned}
\]
Consequently,
\[
\begin{aligned}
 t^2\langle\sigma_x\sigma_y;\sigma_a\sigma_b\rangle^\ff_{J,K}
 &\le t\langle\sigma_x\sigma_y;\sigma_a\sigma_{a'}\rangle^\ff_{J,K}
      +\langle\sigma_x\sigma_y;\sigma_b\sigma_{b'}\rangle^\ff_{J,K}+\langle\sigma_x\sigma_y;\sigma_{a'}\sigma_{b'}\rangle^\ff_{J,K}.
\end{aligned}
\]
Summing over $a\in\Sigma$ and $i=1,\ldots,d-1$ counts each edge from
height zero to height one $d-1$ times in each of the first two terms,
and each horizontal
edge at height one once in the last term. With $A(r)$ as in \eqref{eq:def-A}, \eqref{eq:bulk-derivative-identities} gives
\[
 t^2\sum_{i=1}^{d-1} A(e_i)
 \le (d-1)(1+t)\partial_K\langle\sigma_x\sigma_y\rangle^\ff_{J,K}.
\]
Since $\sum_{i=1}^{d-1} A(e_i)=\partial_J\langle\sigma_x\sigma_y\rangle^\ff_{J,K}$ and
$\kappa(K)=t^2/[(d-1)(1+t)]$, this proves
\eqref{eq:reverse-derivative-comparison}.
\end{proof}

\begin{remark}[Location of the special point]\label{rem:special-point}
Recall that $\Jsp=\lim_{K\uparrow\Kc}J_c(K)$. Define

\[
b_{d-1}(t)=\frac{1}{d-1}\int_0^t\frac{\tanh^2u}{1+\tanh u}\,du.
\]
We have
\begin{equation}\label{eq:special-point-bounds}
\Kc+b_{d-1}(\Kc)
\le J_c(\Kc)\le\Jsp
\le\Kcs-b_{d-1}(\Kc).
\end{equation}

The upper bound follows from \eqref{eq:quantitative-decrease}
and $J_c(K_1)\le\Kcs$ by letting $K_1\downarrow0$ and $K_2\uparrow\Kc$.

For the lower bound, add the layer $\ZZ^{d-1}\times\{-1\}$ and set
$\LL^-=\ZZ^{d-1}\times\{-1,0,1,\ldots\}$.
Assign coupling constant $J$ to the edges in $E(\Sigma)$, $K$ to the edges in
$E(\LL)\setminus E(\Sigma)$, and $s$ to the edges in $E(\LL^-)\setminus E(\LL)$.
The last set consists of the horizontal edges in the new layer and the vertical edges
joining it to $\Sigma$.
Write $\mathbf K^-(J,K,s)$ for the resulting coupling constant vector. For $n\ge1$ and $\varepsilon>0$, set
\[
 \Lambda_n^-=\{-n,\ldots,n\}^{d-1}\times\{-1,\ldots,n\},\qquad
 m_{n,\varepsilon}(J,K,s)
 =\langle\sigma_0\rangle^\ff_{
   \Lambda_n^-;\mathbf K^-(J,K,s),\varepsilon}.
\]
The boundary condition is free and an external field
$\varepsilon$ is applied at every vertex of $\Lambda_n^-$.
After representing the external field by a common ghost vertex, the argument in the proof of
Lemma~\ref{lem:derivative-comparison}(c) gives
\[
 \partial_s m_{n,\varepsilon}(J,K,s)
 \ge\kappa(s)\partial_J m_{n,\varepsilon}(J,K,s).
\]
For fixed $K$, increase $s$ from $0$ to $K$ while decreasing the
coupling constant on $\Sigma$ along $J(s)=K+b_{d-1}(K)-b_{d-1}(s)$.
Thus $\frac{d}{ds}m_{n,\varepsilon}(J(s),K,s)\ge 0$.
At $s=0$ the new layer is decoupled, and the coupling constant on $\Sigma$ is
$K+b_{d-1}(K)$. At $s=K$ every edge in $\Lambda_n^-$
has coupling constant $K$. Comparing with the Ising model on
$\ZZ^d$ by GKS and letting $n\to\infty$ followed by
$\varepsilon\downarrow0$ gives
\[
\langle\sigma_0\rangle^+_{K+b_{d-1}(K),K}
\le\langle\sigma_0\rangle^+_{\mathbb Z^d,K}.
\]
At $K=\Kc$, the right-hand side vanishes by~\cite{ADS15}.
The definition~\eqref{eq:critical} then gives
$\Kc+b_{d-1}(\Kc)\le J_c(\Kc)$.
The middle inequality follows from monotonicity.
\end{remark}

\subsection{Cubic behaviour at zero}
\label{subsec:quantitative-regularity}
\label{subsec:strict-decrease}

The goal of this subsection is to prove the following proposition.

\begin{proposition}\label{prop:cubic-origin}
There are constants $C,K_0>0$, depending only on $d$, such that
\begin{equation}\label{eq:cubic-origin}
 \big|J_c(K)-(\Kcs-K^3)\big|\le CK^4\qquad(0\le K\le K_0).
\end{equation}
\end{proposition}

The intuition behind the cubic scale is that, when $K$ is small,  the leading bulk contribution
between neighbouring surface vertices comes from a shortest excursion into the bulk. For  $a,a+e_1\in\Sigma$, this excursion is
\(
 a\longrightarrow a+e_d\longrightarrow a+e_d+e_1\longrightarrow a+e_1 .
\)
The following lemma uses classical cluster expansion results to control the higher-order terms. We first use it to prove
Proposition~\ref{prop:cubic-origin} and then give its proof.

For $m,H\ge1$, define $V_{m,H}=\{-m,\cdots,m\}^{d-1}\times\{0,\ldots,H\}$.

\begin{lemma}\label{lem:small-bulk-derivative}
Fix $J_*>0$. There exist $C_1>0,K_1\in (0,K_c(d))$, depending only on $d,J_*$,
such that for every $m,H\ge1$
and distinct $x,y\in V_{m,H}\cap \Sigma$,
\begin{equation}\label{eq:small-bulk-derivative}
 \left|(\partial_K-3K^2\partial_J)
       \langle\sigma_x\sigma_y\rangle^\ff_{V_{m,H};J,K}\right|
 \le C_1K^3\partial_J\langle\sigma_x\sigma_y\rangle^\ff_{V_{m,H};J,K}
 \qquad(J\ge J_*,\ 0\le K\le K_1).
\end{equation}
\end{lemma}

\begin{proof}[Proof of Proposition~\ref{prop:cubic-origin}]
At $K=0$, the surface is the homogeneous Ising model on $\ZZ^{d-1}$, so $J_c(0)=\Kcs$.
Take $J_*=\Kcs/2$ in Lemma~\ref{lem:small-bulk-derivative} and put $C=C_1/4$.
For $J$ in a neighbourhood of $\Kcs$ and $K_2>0$ sufficiently small, the curves
\[
 J_\pm(K)=J+K_2^3-K^3\pm C(K_2^4-K^4),\qquad 0\le K\le K_2,
\]
stay above $J_*$. By \eqref{eq:small-bulk-derivative},
$\langle\sigma_x\sigma_y\rangle^\ff_{V_{m,H};J_+(K),K}$ is nonincreasing in $K$
and $\langle\sigma_x\sigma_y\rangle^\ff_{V_{m,H};J_-(K),K}$ is nondecreasing.
At $K=0$ the surface decouples. Letting $V_{m,H}\uparrow\LL$ thus gives
\begin{equation}\label{eq:cubic-surface-comparison}
 \langle\sigma_x\sigma_y\rangle^\ff_{\ZZ^{d-1},\,J+K_2^3-CK_2^4}
 \le \langle\sigma_x\sigma_y\rangle^\ff_{J,K_2}
 \le \langle\sigma_x\sigma_y\rangle^\ff_{\ZZ^{d-1},\,J+K_2^3+CK_2^4}
 \qquad(x,y\in\Sigma).
\end{equation}
Homogeneous Ising model on $\ZZ^{d-1}$ with coupling constant $\beta$ has exponentially decaying two point functions in free b.c. if and only if $\beta<K_c(d-1)$~\cite{ABF87,DCT16}. This shows that $(J,K_2)\notin \cE$ when $J+K_2^3-CK_2^4\ge K_c(d-1)$ and $(J,K_2)\in \cE$ when $J+K_2^3+CK_2^4< K_c(d-1)$ by Proposition~\ref{thm:decay-region}(a). Thus~\eqref{eq:decay-region-identification} concludes the proof.
\end{proof}

\begin{proof}[Proof of Lemma~\ref{lem:small-bulk-derivative}]
Recall from Section~\ref{subsec:notation} that
$E^{\mathrm b}(V_{m,H})=E(V_{m,H})\setminus E(\Sigma)$.
For an edge set $G$, let
$\delta G$ be the set of its odd-degree vertices.

For $\tau\in\{\pm 1\}^{V_{m,H}\cap\Sigma}$, define $W_{J,K}(\tau)$ as the sum of
$\exp\{-H^\ff_{V_{m,H};J,K}(\sigma)\}$ over all $\sigma\in\{\pm 1\}^{V_{m,H}}$
whose restriction to $V_{m,H}\cap\Sigma$ is $\tau$. The marginal law of the surface
spins is therefore $\mu^\ff_{V_{m,H};J,K}(\sigma|_{V_{m,H}\cap\Sigma}=\tau)\propto W_{J,K}(\tau)$.
As in \cite[Section~3.7.3, (3.44)--(3.45)]{FV17}, we expand each factor on
$E^{\mathrm b}(V_{m,H})$ using
$e^{K\sigma_u\sigma_v}=\cosh K\,(1+\sigma_u\sigma_v\tanh K)$ and sum over the bulk spins to obtain
\[
 W_{J,K}(\tau)
 =2^{|V_{m,H}\setminus\Sigma|}(\cosh K)^{|E^{\mathrm b}(V_{m,H})|}
  \exp\left(J
      \sum_{\{a,b\}\in E(V_{m,H}\cap\Sigma)}\tau_a\tau_b\right)
  \sum_{\substack{G\subseteq E^{\mathrm b}(V_{m,H})\\
                   \delta G\subseteq V_{m,H}\cap\Sigma}}
       (\tanh K)^{|G|}\tau_{\delta G}.
\]
Here we adopt the notation $\tau_B=\prod_{i\in B}\tau_i$. 

We now apply the classical cluster expansion (see~\cite[Proposition~5.3]{FV17}).
A polymer is a nonempty connected edge set \(\gamma\subseteq E^{\mathrm b}(V_{m,H})\) such that \(\delta\gamma\subseteq V_{m,H}\cap\Sigma\). Every admissible edge set \(G\) decomposes uniquely into pairwise vertex-disjoint polymers. Each polymer contributes
$(\tanh K)^{|\gamma|}\tau_{\delta\gamma}$. 

Let $\Gamma=(\gamma_1,\ldots,\gamma_k)$ be an ordered sequence of polymers,
repetitions allowed. Define $I_\Gamma$ to be the graph
with vertex set $\{1,\ldots,k\}$ in which two distinct vertices $i$ and $j$
are adjacent if and only if $\gamma_i$ and $\gamma_j$ share a vertex.
We call $\Gamma$ a cluster if $I_\Gamma$ is connected; (equivalently, if $\bigcup_{i=1}^k \gamma_i$ is connected). In particular,
a single polymer forms a cluster. 

For each cluster $\Gamma$, set $n(\Gamma)=\sum_{i=1}^k |\gamma_i|$ and $B_\Gamma=\delta(\gamma_1\triangle\cdots\triangle\gamma_k)$, where the symmetric difference retains precisely those edges that
occur an odd number of times in $\Gamma$. 
Since each $\delta\gamma_i$ is contained in $V_{m,H}\cap\Sigma$, so is
$B_\Gamma$. 
For sufficiently small $K$, the cluster expansion gives
\begin{equation}\label{eq:cubic-effective-weight}
 \begin{aligned}
 \log W_{J,K}(\tau)
    =C_{m,H,K}+\bigl(J+(\tanh K)^3\bigr)
      \sum_{\{a,b\}\in E(V_{m,H}\cap\Sigma)}\tau_a\tau_b
      +R_K(\tau),\\
 R_K(\tau)
    =\sum_{\substack{\Gamma:\,n(\Gamma)\ge4\\ B_\Gamma\ne\varnothing}}
       c_\Gamma(\tanh K)^{n(\Gamma)}\tau_{B_\Gamma},\quad 
 c_\Gamma
    =\frac{1}{k!}
       \sum_{\substack{L:\text{ connected spanning}\\ \text{subgraph of }I_\Gamma}}
          (-1)^{|E(L)|},\quad c_{(\gamma)}=1.
 \end{aligned}
\end{equation}
Here $C_{m,H,K}$ contains the $\tau$-independent terms.
Each cluster with $n(\Gamma)=3$ is a three-edge path through the bulk
joining the endpoints of a surface edge. There is exactly one such path
per surface edge, giving the $(\tanh K)^3$ term in \eqref{eq:cubic-effective-weight}.
The remainder $R_K(\tau)$ is the sum over clusters with $n(\Gamma)\ge 4$
and is therefore of higher order as $K\downarrow 0$.

The argument in~\cite[Theorem~5.4 and (5.29)]{FV17}
(see also~\cite[Section~2]{KP86}) gives some $r=r(d)>0$ such that,
for all $m,H\ge1$ and $v\in V_{m,H}$,
\begin{equation}\label{eq:controlovercgamma}
    \sum_{\Gamma\ni v}|c_\Gamma|r^{n(\Gamma)}\le1.
\end{equation}
Here $r$ can be chosen to depend only on $d$ because at most $(2d)^{2n}$
connected $n$-edge sets contain any given vertex.

For $\tanh K<r$, \eqref{eq:controlovercgamma} permits differentiation
in \eqref{eq:cubic-effective-weight}. This gives
\[
 \begin{aligned}
 \partial_K\langle\sigma_x\sigma_y\rangle^\ff_{V_{m,H};J,K}
 &=\frac{d}{dK}(\tanh K)^3\,
   \partial_J\langle\sigma_x\sigma_y\rangle^\ff_{V_{m,H};J,K}
   +\big\langle\sigma_x\sigma_y;\partial_KR_K(\sigma|_{V_{m,H}\cap\Sigma})
      \big\rangle^\ff_{V_{m,H};J,K},\\
 \partial_J\langle\sigma_x\sigma_y\rangle^\ff_{V_{m,H};J,K}
 &=\sum_{\{a,b\}\in E(V_{m,H}\cap\Sigma)}
   \langle\sigma_x\sigma_y;\sigma_a\sigma_b\rangle^\ff_{V_{m,H};J,K}.
 \end{aligned}
\]
Since $\frac{d}{dK}(\tanh K)^3=3K^2+O(K^4)$, it suffices to prove
\begin{equation}\label{eq:cubic-remainder-covariance}
 \left|\big\langle\sigma_x\sigma_y;\partial_KR_K(\sigma|_{V_{m,H}\cap\Sigma})
       \big\rangle^\ff_{V_{m,H};J,K}\right|
 \le CK^3\,\partial_J\langle\sigma_x\sigma_y\rangle^\ff_{V_{m,H};J,K}
\end{equation}
with $C$ depending only on $d,J_*$.

Project the horizontal edges of $\Gamma$ onto $V_{m,H}\cap\Sigma$, and let $T_\Gamma$ consist of
the surface edges covered an odd number of times. Then $|T_\Gamma|\le n(\Gamma)$
and $\delta T_\Gamma=B_\Gamma$.
For every $n\ge1$ and every $\{a,b\}\in E(V_{m,H}\cap\Sigma)$,~\eqref{eq:controlovercgamma} readily gives the following
\begin{equation}\label{eq:cubic-cluster-coefficients}
 \sum_{\substack{\Gamma:\,n(\Gamma)=n,\ B_\Gamma\ne\varnothing\\ \{a,b\}\in T_\Gamma}}
 |c_\Gamma|\le(n+1)r^{-n}.
\end{equation}
Indeed, each cluster satisfying the summing condition must meet $v=a+he_d$ for some $0\le h\le n$. Summing~\eqref{eq:controlovercgamma} over the at most $n+1$ possible heights gives \eqref{eq:cubic-cluster-coefficients}.

For $T\subseteq T_\Gamma$ and
$\{a,b\}\in T$, \eqref{eq:generalizedthree-source} and GKS give
\[
 (\tanh J_*)\langle\sigma_x\sigma_y;\sigma_{\delta T}\rangle^\ff_{V_{m,H};J,K}
 \le \langle\sigma_x\sigma_y;\sigma_a\sigma_b\rangle^\ff_{V_{m,H};J,K}
   +\langle\sigma_x\sigma_y;\sigma_{\delta T\triangle\{a,b\}}
     \rangle^\ff_{V_{m,H};J,K}.
\]
Iteration over the bonds of $T_\Gamma$ gives
\begin{equation}\label{eq:cubic-monomial-bound}
\langle\sigma_x\sigma_y;\sigma_{B_\Gamma}\rangle^\ff_{V_{m,H};J,K}
 \le(\tanh J_*)^{-|T_\Gamma|}
    \sum_{\{a,b\}\in T_\Gamma}\langle\sigma_x\sigma_y;\sigma_a\sigma_b\rangle^\ff_{V_{m,H};J,K}.
\end{equation}

Applying~\eqref{eq:cubic-cluster-coefficients} and
\eqref{eq:cubic-monomial-bound} to the derivative of $R_K$ gives
\[
 \left|\big\langle\sigma_x\sigma_y;\partial_KR_K(\sigma|_{V_{m,H}\cap\Sigma})
       \big\rangle^\ff_{V_{m,H};J,K}\right|
 \le\left[\sum_{n\ge4}
       \frac{n(n+1)(\tanh K)^{n-1}}{(r\tanh J_*)^n}\right]
       \partial_J\langle\sigma_x\sigma_y\rangle^\ff_{V_{m,H};J,K}.
\]
For $\tanh K\le r\tanh J_*/2$, the series is bounded by $C K^3$. This proves~\eqref{eq:cubic-remainder-covariance}
and hence~\eqref{eq:small-bulk-derivative}.
\end{proof}

\subsection{Exponential approximation by finite-height slabs}
\label{subsec:slab-model}

We prove a slab approximation used in the proof of Proposition~\ref{prop:surface-good-box}
to obtain an ordered finite-height slab in $R_{\rm II}$, as required for
Theorem~\ref{thm:truncated}. For an integer $H\ge1$, let
$\Slab_H=\ZZ^{d-1}\times\{0,\ldots,H\}$, with coupling constant $J$
on surface edges and $K$ on all other edges. With $\Slab_H$ as the underlying graph,
define the finite-volume Gibbs measures for $\Lambda\subseteq \Slab_H$ as in Section~\ref{subsec:notation}. We write
$\langle\cdot\rangle_{\Slab_H;J,K}^{\xi}$, $\xi\in\{\ff,+\}$,
for their infinite-volume limits.
Set
\begin{equation}\label{eq:slab-threshold}
 j_H(K)=\inf\{J\ge0:\langle\sigma_0\rangle_{\Slab_H;J,K}^{+}>0\}.
\end{equation}

\begin{theorem}\label{thm:slab-approximation}
As $H\to\infty$, $j_H(K)$ decreases to $J_c(K)$ locally uniformly
in $K\in(0,\Kc)$, with an exponential rate: for every compact interval
$I\subseteq(0,\Kc)$ there are $C_I,c_I>0$ and $H_I<\infty$ such that
\begin{equation}\label{eq:finitecovering}
 0\le j_H(K)-J_c(K)\le C_Ie^{-c_IH}
 \qquad(K\in I,\ H\ge H_I).
\end{equation}
\end{theorem}

Unlike the slab-percolation theorem for the homogeneous Ising model~\cite{Bod05,Severo24}, here the quantitative estimate comes from the
subcritical bulk: cutting
the edges between heights $H$ and $H+1$ has an effect on the surface that decays exponentially in $H$.

\begin{proof}
GKS gives $J_c(K)\le j_H(K)\le\Kcs$ and monotonicity in $H$.
To compare a slab with $\LL$, let us introduce the following interpolation.

\proofstep{The interpolation.}
Let
$D_H=\{\{(u,H),(u,H+1)\}:u\in\ZZ^{d-1}\}$ and define, for $e\in E(\LL)$,
\begin{equation}\label{eq:cut-model}
 K_e(j,k,\lambda;H)=
 \begin{cases}
 j,&e\subseteq\Sigma,\\
 \lambda k,&e\in D_H,\\
 k,&\text{otherwise},
 \end{cases}
 \qquad j\ge0,\quad 0\le k<\Kc,\quad 0\le\lambda\le1.
\end{equation}
Write $\langle\cdot\rangle_{j,k,\lambda;H}^{\xi}$, $\xi\in\{\ff,+\}$, for its
infinite-volume measure on $\LL$, with the finite-volume measures defined as in
Section~\ref{subsec:notation}. At $\lambda=1$ this is the
semi-infinite model; at $\lambda=0$ its restriction to $\Slab_H$ is
the slab measure, for both free and plus b.c.
Let $\cE_H$ consist of the triples $(j,k,\lambda)\mathrel{\in} \mathbb R_{>0}\times(0,\Kc)\times[0,1]$ for which
\textbf{(EXP)} holds on all of $\LL$ for this interpolation, namely, there exist $C,c>0$ such that
\[
 \langle\sigma_x\sigma_y\rangle_{j,k,\lambda;H}^{+}
 \le Ce^{-c|x-y|}\qquad(x,y\in\LL).
 \tag*{\textbf{(EXP)}}
\]

For every integer $H\ge1$, the preceding results extend to this interpolation as follows.
\begin{enumerate}[label=\textup{(\alph*)},ref=(\alph*)]
\item\label{item:slab-decay} The set $\cE_H$ is relatively open and coordinatewise
downward closed in $\mathbb R_{>0}\times(0,\Kc)\times[0,1]$. The Gibbs measure is unique on $\cE_H$, and \textbf{(EXP)}
holds locally uniformly there: for every compact $B\subseteq\cE_H$,
the constants $C_B,c_B>0$ in \textbf{(EXP)} can be chosen uniformly over $(j,k,\lambda)\in B$.
Moreover, for all $j>0$, $0<k<\Kc$ and $0\le\lambda\le1$, $(j,k,\lambda)\in\cE_H$ if and
only if there are $C,c>0$ such that
\[
 \langle\sigma_x\sigma_y\rangle_{j,k,\lambda;H}^{\ff}
 \le Ce^{-c|x-y|}\qquad(x,y\in\Sigma).
\]

\item\label{item:slab-differentiation} For fixed $x,y\in\LL$, the free two-point function is
lower semicontinuous in $(j,k,\lambda)$ on
$\mathbb R_{>0}\times(0,\Kc)\times[0,1]$ and continuous on $\cE_H$.
At fixed $k\in(0,\Kc)$, it is $C^1$ in
$(j,\lambda)$ on $\cE_H$, with one-sided derivatives at $\lambda=0,1$,
and
\[
 \begin{aligned}
 \partial_j\langle\sigma_x\sigma_y\rangle_{j,k,\lambda;H}^{\ff}
 &{}=\sum_{\{u,v\}\in E(\Sigma)}
   \langle\sigma_x\sigma_y;\sigma_u\sigma_v\rangle_{j,k,\lambda;H}^{\ff},\\
 \partial_\lambda\langle\sigma_x\sigma_y\rangle_{j,k,\lambda;H}^{\ff}
 &=k\sum_{\{u,v\}\in D_H}
   \langle\sigma_x\sigma_y;\sigma_u\sigma_v\rangle_{j,k,\lambda;H}^{\ff}.
 \end{aligned}
\]

\item\label{item:slab-comparison} Fix $0<K_*<\Kc$, put $c_*=c_b(K_*)$, and
choose $v\in\Sigma\setminus\{0\}$ and $0<\eta<c_*/(4d)$.
Suppose that
\begin{equation}\label{eq:cut-comparison-conditions}
 \begin{gathered}
 H\ge 1,\quad (j,k,\lambda)\in\cE_H,\quad
 0<k\le K_*,\quad
 \langle\sigma_0\sigma_v\rangle_{j,k,\lambda;H}^{\ff}
 >e^{-\eta|v|}.
 \end{gathered}
\end{equation}
For fixed $x,y\in\Sigma$ and $r\in\Sigma$, define
\[
 A_H(r)=\sum_{a\in\Sigma}
 \langle\sigma_x\sigma_y;\sigma_a\sigma_{a+r}\rangle_{j,k,\lambda;H}^{\ff},\quad 
 Q_H(r)=\sum_{z\in\ZZ^{d-1}}
 \langle\sigma_0\sigma_{(z,H)}\rangle_{\ZZ^d,K_*}^{\ff}
 \langle\sigma_r\sigma_{(z,H+1)}\rangle_{\ZZ^d,K_*}^{\ff}.
\]
Then $\sum_{i=1}^{d-1} A_H(e_i)
 =\partial_j\langle\sigma_x\sigma_y\rangle_{j,k,\lambda;H}^{\ff}$, 
and
\[
 \partial_\lambda
 \langle\sigma_x\sigma_y\rangle_{j,k,\lambda;H}^{\ff}
 \le k\sum_{r\in\Sigma}Q_H(r)A_H(r),
 \qquad Q_H(r)\le C_0e^{-c_*H}e^{-c_*|r|/2},
\]
where $C_0$ depends only on $d,K_*$. Applying Lemma~\ref{lem:3switching} again, we obtain constants
$C,c>0$, depending only on $d,K_*,v,\eta$, such that
\begin{equation}\label{eq:cut-surface-derivative}
 \partial_\lambda\langle\sigma_x\sigma_y\rangle_{j,k,\lambda;H}^{\ff}
 \le Ce^{-cH}\partial_j
       \langle\sigma_x\sigma_y\rangle_{j,k,\lambda;H}^{\ff}.
\end{equation}
Estimate~\eqref{eq:cut-surface-derivative} holds uniformly for all
$x,y\in\Sigma$ and all $H,j,k,\lambda$ satisfying
\eqref{eq:cut-comparison-conditions}.

\item\label{item:slab-sharpness}
If $J>0$, $0<K<\Kc$ and $\langle\sigma_0\rangle_{\Slab_H;J,K}^{+}=0$, then
$(\beta J,\beta K,0)\in\cE_H$ for every $0<\beta<1$.
\end{enumerate}

Assertions~\ref{item:slab-decay}--\ref{item:slab-comparison} follow by the same arguments as
Proposition~\ref{thm:decay-region},
Lemma~\ref{lem:coupling-differentiation}, and
Proposition~\ref{prop:bulk-surface-derivative-comparison}, respectively.
We only explain the directional sharpness assertion~\ref{item:slab-sharpness}. For finite
$S\subseteq\Slab_H$ containing $0$, put
\[
 \varphi^H_{J,K}(S)=
 \sum_{\substack{x\in S,\ y\in\Slab_H\setminus S\\x\sim y}}
 \tanh K_{\{x,y\}}
 \langle\sigma_0\sigma_x\rangle_{S;J,K}^{\ff}.
\]
If some $S$ satisfies $\varphi^H_{J,K}(S)<(\tanh K)^H$, then it
contains the full column $\{(0,l):0\le l\le H\}$. Thus iteration of
\eqref{eq:plus-simon} gives exponential decay of two-point functions in the slab.

Fix $\alpha=J/K$.
Suppose, to the contrary, that $(\alpha t_0,t_0,0)\notin\cE_H$ for some $t_0\in (0, K)$, then $\varphi^H_{\alpha t,t}(S)\ge(\tanh t_0)^H$ for every
such $S$ and $t\in[t_0, K]$. Equations~\eqref{eq:radial-differential}
and~\eqref{eq:boundary-error-limit} apply with edge sums restricted to
$\Slab_H$. Integrating as in the proof of
Proposition~\ref{prop:radial} proves assertion~\ref{item:slab-sharpness} by contradiction.

It suffices to prove \eqref{eq:finitecovering} locally in $K$.
Fix $K_0\in(0,\Kc)$. Choose $K_*\in (K_0,\Kc)$ and
$0<\eta<c_b(K_*)/(4d)$. Since
$(J_c(K_0),K_0)\notin\cE$, there are $v\in\Sigma\setminus\{0\}$
and a finite $V\subseteq\LL$ containing $0,v$ such that
\[
 \langle\sigma_0\sigma_v\rangle_{V;J_c(K_0),K_0}^{\ff}
 >e^{-\eta|v|}.
\]
By continuity of $J_c$, we can choose an
open interval $I_0\subseteq(0,K_*)$ containing $K_0$ such that
\(\langle\sigma_0\sigma_v\rangle_{V;J_c(K),K}^{\ff}
 >e^{-\eta|v|}\) for $K\in I_0$. 
Let $H_V=\max_{x\in V}x_d$. For $H\ge H_V$, GKS gives
\[
 \langle\sigma_0\sigma_v\rangle_{j,K,\lambda;H}^{\ff}>e^{-\eta|v|}
\]
for every $K\in I_0$, $j\ge J_c(K)$ and $\lambda\in[0,1]$.
Estimate \eqref{eq:cut-surface-derivative} now
holds for all $x,y\in\Sigma$ whenever $K\in I_0$,
$H\ge H_V$, $j\ge J_c(K)$, $\lambda\in[0,1]$ and
$(j,K,\lambda)\in\cE_H$,
with common $C,c$, independently of $K,H,\lambda,j,x,y$.
We shall prove \eqref{eq:finitecovering} for $K\in I_0$ and $H\ge H_V$, with $C_I=C$ and $c_I=c$.

Put $\varepsilon_H=Ce^{-cH}$. Suppose $K\in I_0$ and $j_H(K)>J_c(K)+\varepsilon_H$.
Choose $J\in (J_c(K)+\varepsilon_H, j_H(K))$. Then
$\langle\sigma_0\rangle_{\Slab_H;J,K}^{+}=0$. By continuity of $J_c$, we can choose $\beta<1$
sufficiently close to one that
\[
 \beta K\in I_0,\qquad
 \beta J>J_c(\beta K)+\varepsilon_H.
\]
By \ref{item:slab-sharpness},
$(\beta J,\beta K,0)\mathrel{\in}\cE_H$; downward closure then gives
$(J_c(\beta K)+\varepsilon_H,\beta K,0)\mathrel{\in}\cE_H$.
Along
\begin{equation}\label{eq:slab-cone-path}
 j(s)=J_c(\beta K)+\varepsilon_H(1-s),\qquad
 k=\beta K,\qquad\lambda(s)=s,\qquad 0\le s\le1,
\end{equation}
the first-exit argument in Step~1 of the proof of
Theorem~\ref{thm:sharpness}, now using \eqref{eq:cut-surface-derivative},
gives
$(J_c(\beta K),\beta K)\in\cE$, a contradiction.
Thus we have proved the result.
\end{proof}

\section{\texorpdfstring{Exponential decay of truncated correlations in $R_{\rm II}$ and $R_{\rm III}$}{Exponential decay of truncated correlations in R\_II and R\_III}}\label{sec:truncated}

Before starting the proof, we discuss the obstacles to adapting
the existing arguments to our setting. We focus on \(R_{\rm II}\), where adapting these arguments is more delicate.

A natural way to try to apply the arguments
of~\cite{DGR20,GPPS26} in $R_{\rm II}$ is to start with a finite-height
slab containing the ordered surface. For $(J,K)\in R_{\rm II}$, the bulk is subcritical,
while the enhanced surface interactions sustain long-range order.
Theorem~\ref{thm:slab-approximation} ensures that surface order persists
in a slab for some sufficiently large height $H$. 

The first obstacle is the effective dimension $d-1$ of the slab. Suppose that the slab analogue of the box-to-box connectivity
estimate of~\cite[Proposition~4.1]{DGR20} has been established, with disconnection probability bounded by
$e^{-cn^{d-2}}$ at scale $n$. The argument of~\cite{DGR20} uses a
surrounding scale $N=e^{n^\alpha}$. It requires $\alpha>1$ so that
the number of possible joining locations overcomes the $e^{Cn}$
cost of local current modifications, and $\alpha<d-2$ so that
the disconnection estimate survives union bounds over the surrounding
volume; see~\cite[Remark~5.5]{DGR20}. Thus this scale choice requires
$1<\alpha<d-2$, which is impossible when $d=3$.

The sprinkling argument of~\cite{GPPS26} faces a similar restriction.
It reserves independent open edges
for joining clusters. 
Suppose that the box-to-boundary estimate of~\cite[Proposition~3.2]{GPPS26}
holds in the slab with disconnection probability at most $e^{-c\ell_L^{d-2}}$, where $\ell_L$ is the grid radius. For the corresponding union bound in~\cite[proof of Theorem~1.1]{GPPS26} to tend to zero, we need
$\ell_L=\Omega((\log L)^{1/(d-2)})$,
whereas their joining argument in~\cite[Proposition~3.3]{GPPS26} requires $\ell_L=o(\log L)$.
Again, these requirements are incompatible for $d=3$.
Their alternative argument in dimension two uses planar duality;
see~\cite[Remark~1.2]{GPPS26}. It does not directly extend to the nonplanar slab.

Even for $d\ge4$, assuming that all the corresponding estimates
can be established for an isolated fixed-height slab, passing to
the half-space requires further work. Conditioning on the currents
outside the slab induces sources on its top face. A possible approach would be to increase the slab height and seek
bounds, based on subcritical bulk decay, on the influence of these
induced sources on double-current connections near the surface.
One would also need estimates for paths that leave the slab and return to it.
We do not pursue this extension here.

We first prove Theorem~\ref{thm:truncated} in $R_{\rm II}$, 
where the main difficulties lie, in 
Sections~\ref{subsec:fresh}--\ref{subsec:voting}.
In Section~\ref{subsec:bulk-ordered}, we sketch the proof in $R_{\rm III}$,
highlighting the additional subtleties that arise in this regime.

\subsection{Coarse graining}\label{subsec:fresh}

Throughout Sections~\ref{subsec:fresh}--\ref{subsec:voting}, we fix $(J,K)\in R_{\rm II}$.
Fix distinct $x,y\in\Sigma$, and let
$\Lambda_m=\{-m+1,\ldots,m\}^{d-1}\times\{0,\ldots,m\}$
contain both endpoints.
Put $r=|x-y|$. Let $\mathbf n_1,\mathbf n_2$ be independent currents
on the plus graph of $\Lambda_m$, with sources $\{x,y\}$ and
$\varnothing$, respectively. The switching lemma gives
\begin{equation}\label{eq:truncated}
 \langle\sigma_x;\sigma_y\rangle_{\Lambda_m;J,K}^+
 =\langle\sigma_x\sigma_y\rangle_{\Lambda_m;J,K}^+\,
 \PP^{+;\{x,y\},\varnothing}_{\Lambda_m}\bigl(x\not\leftrightarrow \mathbf g_{\Lambda_m}
 \text{ in }\mathbf n_1+\mathbf n_2\bigr).
\end{equation}
It therefore suffices to bound the ghost-disconnection probability by an exponentially decaying function of $r$, uniformly
in $m$.

We partition the surface into boxes. If $x$ does not reach the ghost, the source constraint gives an open $x$--$y$ path in
$\widehat{\mathbf n_1}$ inside $\Lambda_m$. We choose such a path
by a fixed rule and show that the probability that it visits many
boxes also visited by the ghost cluster in $\widehat{\mathbf n_1+\mathbf n_2}$,
while it remains disconnected from $\mathbf g_{\Lambda_m}$, decays exponentially in the number
of these boxes. This intuition is familiar from coarse graining in the FK model (see~\cite[Section~5.7, proof of Theorem~5.104]{Gri06}).

For an even integer $b\ge2$ we partition $\LL$ into
\emph{surface boxes}, of horizontal side $b$ and height $9.5b$,
\[
 B_{b,v}:=(v,0)+\{-b/2+1,\ldots,b/2\}^{d-1}\times \{0,\ldots,9.5b\},
 \qquad v\in b\ZZ^{d-1},
\]
and \emph{bulk boxes}, of side $b$ and centred at height $hb$,
\[
 B_{b,v,h}:=(v,hb)+\{-b/2+1,\ldots,b/2\}^d,
 \qquad v\in b\ZZ^{d-1},\ h\ge10.
\]
Throughout Sections~\ref{subsec:fresh}--\ref{subsec:voting} we take $m\ge9.5b$ with $2m/b$ odd, so $\Lambda_m$ can be partitioned into surface boxes and bulk boxes defined above.
A box is \emph{visited} by a set of vertices if it contains one of them.

\begin{lemma}\label{lem:fresh}
For $c>0$ and $r=|x-y|$, let $A_{r,c}$ be the event that there is a path $\gamma\subseteq\Lambda_m$ in
$\widehat{\mathbf{n}_1}$ from $x$ to $y$, such
that at most $cr$ surface boxes are visited both by $\gamma$ and by the
ghost cluster in $\widehat{\mathbf{n}_1+\mathbf{n}_2}$. Then
\[
 \PP^{+;\{x,y\},\varnothing}_{\Lambda_m}(x\not\leftrightarrow \mathbf g_{\Lambda_m})
 \le\PP^{+;\{x,y\},\varnothing}_{\Lambda_m}(A_{r,c})+c_0^{cr},
 \qquad
 c_0=1-\Bigl(1-\frac{1}{\cosh \min\{J,K\}}\Bigr)^{(d+8.5)b}<1.
\]
\end{lemma}

We first reveal $\mathbf n_1$, choose an open $x$--$y$ path $\gamma_0$ when the revealed current does not connect $x$ to $\mathbf g_{\Lambda_m}$, and then explore
$\widehat{\mathbf n_2}$ box by box, giving priority
to surface boxes already reached by the explored ghost cluster. Every
box visited both by the path and by the ghost cluster is
then explored while both are already present in it. The second current
on the internal edges of that box is still unread, so it supplies a
fresh chance of joining the two clusters.

Let us remark that the path-counting step of the energy--entropy argument uses only that $\gamma$ is a nearest-neighbour path. To control bulk excursions, however, we require that
$\gamma$ is open in $\widehat{\mathbf n_1}$.

\begin{proof}
Condition first on $\mathbf{n}_1$. If $x$ is connected to $\mathbf g_{\Lambda_m}$ in $\widehat{\mathbf{n}_1}$, the event $\{x\not\leftrightarrow \mathbf g_{\Lambda_m}\}$ is empty. Otherwise, since $\partial\mathbf{n}_1=\{x,y\}$, parity implies that $x$ and $y$ are connected by a path in $\Lambda_m$ open in $\widehat{\mathbf{n}_1}$; choose such a path $\gamma_0$ by a fixed deterministic rule. On $A_{r,c}^c$ more than $cr$ surface boxes are visited both by $\gamma_0$ and by the ghost cluster.   

We next reveal the values of $\mathbf n_2$. A box is called revealed once these values are known on every edge having an endpoint in the box. Initially reveal $\mathbf n_2$ on all edges having an endpoint in a bulk box and on all edges from $\Lambda_m$ to $\mathbf g_{\Lambda_m}$. Then reveal the surface boxes in $\Lambda_m$ one at a time. After $j$ surface boxes have been revealed, let $E_j$ be the set of revealed open edges, that is, all edges with $\mathbf{n}_1(e)>0$ together with the revealed edges with $\mathbf{n}_2(e)>0$, and let $\cC_j=\{z\in\Lambda_m:z\leftrightarrow\mathbf g_{\Lambda_m}\text{ in }E_j\}$. The next box $B_{b,v_{j+1}}$ is the first unrevealed surface box, in a fixed ordering, that contains a vertex of $\cC_j$; if there is no such box, it is the first unrevealed surface box. Let $\cF_j$ be the $\sigma$-algebra generated by $\mathbf{n}_1$ and by $\mathbf{n}_2$ on the edges revealed after $j$ steps. Then $E_j$, $\cC_j$ and $v_{j+1}$ are $\cF_j$-measurable, and so is the event \[  T_{j}=\{B_{b,v_{j+1}}\text{ contains a vertex of }\cC_j  \text{ and a vertex of }\gamma_0\}. \]  

Let $j_*$ be the first $j$ at which $\cC_j$ contains no vertex of an unrevealed surface box. $\cC_{j_*}$ cannot grow, and it is the intersection of $\Lambda_m$ with the ghost cluster of $\widehat{\mathbf{n}_1+\mathbf{n}_2}$; thus every surface box visited by the ghost cluster was revealed by step $j_*$. If a surface box visited by the ghost cluster is revealed at step $j+1$,
then $j<j_*$, so by the exploration rule the box already meets $\cC_j$.
On $A_{r,c}^c$, more than $cr$ of these boxes also meet $\gamma_0$,
so $T_j$ occurs for more than $cr$ values of $j$.

\phantomsection\label{par:fresh-trials} On $T_{j}$, choose, $\cF_j$-measurably, a vertex $u_1$ of $\cC_j$ and a vertex $u_2$ of $\gamma_0$ in $B_{b,v_{j+1}}$, and a path $\pi$ from $u_1$ to $u_2$ inside $B_{b,v_{j+1}}$ of length at most $(d+8.5)b$. If $\pi$ is open in $\widehat{\mathbf{n}_2}$, then $x$ is connected to $\mathbf g_{\Lambda_m}$. No edge of $\pi$ has yet been revealed. Conditional on $\cF_j$ and the edge parities of $\mathbf n_2$, the current values on these edges are independent. An odd edge is open and an even edge $e$ is open with probability $1-1/\cosh K_e$. Hence, on $T_j$, \[  \PP^{+;\{x,y\},\varnothing}_{\Lambda_m}\bigl(\pi\text{ is open in }  \widehat{\mathbf{n}_2}\bigm|\cF_j\bigr)  \ge\Bigl(1-\frac{1}{\cosh\min\{J,K\}}\Bigr)^{(d+8.5)b}=1-c_0. \]  \phantomsection\label{par:fresh-iteration} 

Let $S_k$ be the event that $T_j$ occurs for at least $k$ values of $j$ and that the paths $\pi$ chosen at the first $k$ of these steps all fail to be open. Then successive conditioning gives
\[  \PP^{+;\{x,y\},\varnothing}_{\Lambda_m}\bigl(\{x\not\leftrightarrow \mathbf g_{\Lambda_m}\}  \cap A_{r,c}^c\bigr)\le \PP^{+;\{x,y\},\varnothing}_{\Lambda_m}(S_{\lceil cr\rceil})\le c_0^{cr}.\qedhere \] \end{proof}
\subsection{Energy--entropy estimate}\label{subsec:energy-entropy}

In this subsection, we combine the control of ghost cluster visits to surface
boxes (Proposition~\ref{prop:ghost-certificate}) with bulk subcriticality to establish the
energy--entropy bound on $A_{r,c}$ (Theorem~\ref{thm:energy-entropy}).
At the end of the subsection, we use this bound to complete the proof of
Theorem~\ref{thm:truncated} in $R_{\rm II}$. The proof of Proposition~\ref{prop:ghost-certificate} is postponed
to Section~\ref{subsec:XOR}.

Put
\begin{equation}\label{eq:surface-grids}
 V_{b,m}=b\{-\lfloor m/b\rfloor,\ldots,\lfloor m/b\rfloor\}^{d-1},\quad
 \partial V_{b,m}=\{u\in V_{b,m}:|u|_\infty=b\lfloor m/b\rfloor\}.
\end{equation}
The surface boxes in $\Lambda_m$ are
$(B_{b,u})_{u\in V_{b,m}}$. On $V_{b,m}$, two sites $u,v$ are neighbours if $|u-v|_1=b$; we shall write $u\sim v$ in this case.
Let $\boldsymbol{\eps}=(\eps_i)_{i\in\Lambda_m}$ be a vector of i.i.d. uniform signs in $\{\pm1\}$, independent of the currents, and write
$\widehat\PP^{+;\{x,y\},\varnothing}_{\Lambda_m}$ for the joint law
of $(\mathbf n_1,\mathbf n_2,\boldsymbol{\eps})$. These signs will colour the
nonghost current clusters in Section~\ref{subsec:XOR}.

\begin{proposition}\label{prop:ghost-certificate}
There is a constant $C=C(d,J,K)$ such that, for every $\rho\in(0,1)$,
there are arbitrarily large even $b$ for
which the following holds. For every $m\ge9.5b$ with $2m/b$ odd and every pair of distinct
$x,y\in\Sigma\cap\Lambda_m$, there are deterministic functions
\[
 \mathcal J_u=\mathcal J_u(\mathbf n_1,\mathbf n_2,\boldsymbol{\eps})\in\{0,1\},
 \qquad u\in V_{b,m},
\]
defined in \eqref{eq:ghost-field-definition}, such that:
\begin{enumerate}[label=\textup{(\roman*)}]
\item for every deterministic $A\subseteq V_{b,m}$,
\begin{equation}\label{eq:energy-entropy-bad}
     \widehat\PP^{+;\{x,y\},\varnothing}_{\Lambda_m}
 (\mathcal J_u=0\text{ for all }u\in A)\le C\rho^{|A|};
\end{equation}
\item if $u$ is joined to $\partial V_{b,m}$ by a nearest-neighbour
path of sites $w$ with $\mathcal J_w=1$, then $B_{b,u}$ is visited by
the ghost cluster in $\widehat{\mathbf n_1+\mathbf n_2}$.
\end{enumerate}
\end{proposition}

Call a surface box $B_{b,u}$ \emph{good} when $\mathcal J_u=1$ and \emph{bad}
otherwise, and \emph{excellent} when it is joined to $\partial V_{b,m}$
by good surface boxes. Excellent boxes are visited by the ghost cluster.

The construction follows the usual coarse-graining idea: at a
sufficiently large scale, large local clusters should connect across
neighbouring boxes with high probability. A chain of good boxes reaching the
plus boundary therefore connects these clusters to $\mathbf g_{\Lambda_m}$. Connection to
$\mathbf g_{\Lambda_m}$ is a global event, whereas failures of local connectivity are local events and admit exponential bounds of the form in \textup{(i)}.

On $A_{r,c}$, a long path visits few excellent boxes. It can still
travel far by passing through non-excellent components near the
surface or making excursions into the bulk. A non-excellent component may
contain many good boxes, but its inner boundary consists of bad boxes
and its diameter is controlled by the size of that boundary. Thus, on \(A_{r,c}\), there must be either many bad surface boxes or crossings at many distinct bulk boxes. Bulk subcriticality bounds the probability of bulk crossings. An energy--entropy estimate then completes the proof.

\begin{theorem}\label{thm:energy-entropy}
There exist an even integer $b\ge2$ and constants $c,c_*,C>0$,
depending only on $d,J,K$, such that the following holds.
For distinct $x,y\in\Sigma$, let $r=|x-y|$.
For every $m$ with $2m/b$ odd and $m\ge |x|_\infty+2r+20b$, we have
\[
  \PP^{+;\{x,y\},\varnothing}_{\Lambda_m}(A_{r,c})
  \le Ce^{-c_*r},
\]
where $A_{r,c}$ is the event defined in Lemma~\ref{lem:fresh}.
\end{theorem}

\begin{proof}
Let $\rho\in(0,1)$ and a scale $b$ supplied by Proposition~\ref{prop:ghost-certificate} be chosen at the end of the proof. Take $c=1/(20db)$; it suffices to consider $r\ge20db$.

Index surface boxes by $(u/b,0)$ and bulk boxes $B_{b,u,h}$ by
$(u/b,h-9)$. This identifies all surface boxes and bulk boxes with
$\ZZ^{d-1}\times\ZZ_{\ge0}$; two boxes are adjacent if their indices are
nearest neighbours, and $*$-adjacent if their indices are at
$\ell^\infty$-distance one. Write $\mathsf d$ for the nearest-neighbour graph distance, i.e., the $\ell^1$-distance between the box indices.
Let $C_1,\ldots,C_k$ be the nearest-neighbour components of non-excellent
surface boxes indexed by $V_{b,m}$.
Let $\partial C_i$ be the inner vertex boundary of $C_i$ in the full surface
layer. $\partial C_i$ is $*$-connected and every box of $\partial C_i$ is bad.
Let $r_i=\diam_{\mathsf d}C_i$, and let
$B_{i,4},B_{i,5}\in C_i$ realize it. Clearly both lie in $\partial C_i$.

\proofstep{Step 1. Detouring along bad boundaries.}
On $A_{r,c}$, follow a witnessing $x$--$y$ path from $x$ until it first reaches a vertex $z$ with $|z-x|=r$. Denote this path by $\gamma$ and the box path it traces by $S_0$. $S_0$ visits at most $cr$ excellent boxes. We modify $S_0$ so that it detours along the boundaries of the clusters
$C_i$. The modifications preserve three properties:
\begin{enumerate}[label=\textup{(P\arabic*)}]
\item bulk boxes and excellent boxes may be removed but are never added;
\item the first and last boxes do not change;
\item consecutive boxes remain $*$-adjacent.
\end{enumerate}
First erase loops, so that the path is simple. Then, for $i=1,\ldots,k$
in turn, do nothing if the current path contains no box of $C_i$.
Otherwise let $B_{i,1}$ and $B_{i,2}$ be its first and last boxes in $C_i$,
and replace the portion between them by the concatenation of: a
$\mathsf d$-geodesic from $B_{i,1}$ to the nearest box $B_{i,3}$ of
$\partial C_i$; simple $*$-paths in $\partial C_i$ from $B_{i,3}$ to
$B_{i,4}$, from $B_{i,4}$ to $B_{i,5}$, and from $B_{i,5}$ to the box
$B_{i,6}$ of $\partial C_i$ nearest to $B_{i,2}$; and a
$\mathsf d$-geodesic from $B_{i,6}$ to $B_{i,2}$.
The
inserted portion visits each box at most five times, visits at most
$2r_i$ distinct boxes of $C_i\setminus\partial C_i$, and visits at least
$r_i/d+1$ distinct boxes of $\partial C_i$. Properties \textup{(P1)--(P3)} are preserved.

A later step removes or keeps the portion inserted for $C_i$ as a whole. Let $S$ be the final
path. Every box is visited at most five times by $S$, and, among the distinct
boxes of each $C_i$ visited by $S$, at least a fraction $1/(1+2d)$
belong to $\partial C_i$ and are bad.
Let $l$ be the number of boxes in $S$, counted with multiplicity. By \textup{(P2)--(P3)} and $|z-x|_\infty\ge r/d$,
\[
 l\ge r/(db)-10\ge r/(2db).
\]
Let $m_1,m_2,m_3,m_4$ be, respectively, the numbers of distinct excellent surface boxes, bad surface boxes,
non-excellent surface boxes, and bulk boxes visited by $S$. Then
$m_1+m_3+m_4\ge l/5$. By \textup{(P1)}, every excellent box of $S$
was visited by $\gamma$, and is visited by the ghost cluster, so
$m_1\le cr\le l/10$. Since $m_2\ge m_3/(1+2d)$,
\begin{equation}\label{eq:energy-entropy-certificate-size}
 (2d+1)m_2+m_4\ge l/5-cr\ge l/10.
\end{equation}

\proofstep{Step 2. Bounds for bulk crossings.}
For a bulk box $B=B_{b,u,h}$, define its doubled cube by
\begin{equation}\label{def:double}
     \widehat B=(u,hb)+\{-b+1,\ldots,b\}^d.
\end{equation}
By the choice of $m$, every bulk box $B$ visited by $\gamma$ has its doubled cube $\widehat B$ contained in $\Lambda_m$.
If $B$ is visited by $\gamma$, then the box $B$ is connected to
$\partial\widehat B$ inside $\widehat B$ in $\widehat{\mathbf n_1}$;
call this event $E_B$. Fix a set $A_2$ of bulk boxes whose doubled cubes
lie inside $\Lambda_m$. Splitting according to the parities of the
indices, some class $A_2'$ with $|A_2'|\ge|A_2|/2^d$ has pairwise
disjoint doubled cubes $\widehat B$.

The event $\bigcap_{B\in A_2'}E_B$ is increasing and depends only on
$\mathbf n_1$, a single current with sources $\{x,y\}$. By~\cite[Theorem~3.2]{ADTW19}, its trace is stochastically dominated by
the FK measure conditioned on the event $F_{xy}=\{x\leftrightarrow^{\mathbf g}y\}$. Since $x,y\in\Sigma$, 
$\Phi^+_{\Lambda_m;J,K}(F_{xy})
=\langle\sigma_x\sigma_y\rangle^+_{\Lambda_m;J,K}
\ge(\langle\sigma_0\rangle^+_{\LL;J,K})^2>0$. Hence
\begin{equation}\label{eq:current-fk-comparison}
 \widehat\PP^{+;\{x,y\},\varnothing}_{\Lambda_m}\Bigl(\bigcap_{B\in A_2'}E_B\Bigr)
 \le\Phi^+_{\Lambda_m;J,K}\Bigl(\bigcap_{B\in A_2'}E_B\Bigm|F_{xy}\Bigr)
 \le C\,\Phi^+_{\Lambda_m;J,K}\Bigl(\bigcap_{B\in A_2'}E_B\Bigr).
\end{equation}
By the domain Markov property and monotonicity in boundary conditions,
the last probability is at most the product of the wired probabilities
$\Phi^{\rm w}_{\widehat B;K}(E_B)$. Since $K<\Kc$, the Edwards--Sokal coupling and~\eqref{eq:bulk-two-point-decay} give
\begin{equation}\label{eq:wired-bulk-crossing}
 \Phi^{\rm w}_{\widehat B;K}(B\longleftrightarrow\partial\widehat B)\le |B|\Phi^{\rm w}_{\{-b/2,\cdots,b/2\}^d;K}(0\longleftrightarrow\partial\{-b/2,\cdots,b/2\}^d)\le Ce^{-cb}.
\end{equation}
For $b$ large, this gives
\begin{equation}\label{eq:energy-entropy-bulk}
 \widehat\PP^{+;\{x,y\},\varnothing}_{\Lambda_m}\Bigl(\bigcap_{B\in A_2}E_B\Bigr)
 \le C_K e^{-c_Kb|A_2|},\qquad c_K>0.
\end{equation}
$C_K, c_K$ only depend on $J,K,d$. 

\proofstep{Step 3. Path counting.}
The final path $S$ is a $*$-path of $l\ge r/(2db)$ boxes starting at the
box of $x$. Let $A_1$ be the set of distinct bad surface boxes on $S$ and $A_2$ the
set of distinct bulk boxes on $S$. By \textup{(P1)}, every box in $A_2$
was visited by $\gamma$, so $E_B$ occurs for every $B\in A_2$.
By \eqref{eq:energy-entropy-certificate-size},
$(2d+1)|A_1|+|A_2|\ge l/10$. Hence either $|A_1|\ge l/[20(2d+1)]$ or $|A_2|\ge l/20$.
There are at most $3^{dl}$ such paths with $l$ boxes, and at most $3^l$ possible choices of $(A_1,A_2)$ for each path.
We bound the probability that all boxes in $A_1$
are bad and all crossings in $A_2$ occur by the smaller of
\eqref{eq:energy-entropy-bulk} and \eqref{eq:energy-entropy-bad}. Summing over paths gives
\begin{equation}\label{eq:energy-entropy-count}
 \widehat\PP^{+;\{x,y\},\varnothing}_{\Lambda_m}(A_{r,c})
 \le C\sum_{l\ge r/(2db)} 3^{(d+1)l}
 \bigl[\rho^{l/[20(2d+1)]}+e^{-c_Kbl/20}\bigr].
\end{equation}
Choose $\rho$ so small that $3^{d+1}\rho^{1/[20(2d+1)]}\le1/2$.
Then use Proposition~\ref{prop:ghost-certificate} to choose $b$ so large
that $3^{d+1}e^{-c_Kb/20}\le1/2$ and~\eqref{eq:energy-entropy-bulk} holds.
The sum is at most $4C\,2^{-r/(2db)}$.
\end{proof}

\begin{proof}[Proof of Theorem~\ref{thm:truncated} in $R_{\rm II}$]
Fix the parameters of Theorem~\ref{thm:energy-entropy}. For distinct $x,y\in\Sigma$ and
$m$ with $2m/b$ odd and $m\ge|x|_\infty+2r+20b$,
\eqref{eq:truncated}, Lemma~\ref{lem:fresh}, and
Theorem~\ref{thm:energy-entropy} give
\[
 \langle\sigma_x;\sigma_y\rangle^+_{\Lambda_m;J,K}
 \le\PP^{+;\{x,y\},\varnothing}_{\Lambda_m}(x\not\leftrightarrow \mathbf g_{\Lambda_m}) \le\PP^{+;\{x,y\},\varnothing}_{\Lambda_m}(A_{r,c})+c_0^{cr}
 \le Ce^{-c_*r}+c_0^{cr}.
\]
Letting $m\to\infty$ gives
$\langle\sigma_x;\sigma_y\rangle^+_{J,K}\le C'e^{-c'|x-y|}$ for
$x,y\in\Sigma$.

Now let $x,y\in\LL$. Apply Lemma~\ref{lem:truncated-reduction} with
$V=\Lambda_m$ and use GKS and \eqref{eq:bulk-two-point-decay}.
Letting $m\to\infty$ and applying dominated convergence, we obtain
\[
 \langle\sigma_x;\sigma_y\rangle_{J,K}^{+}\le \langle\sigma_x\sigma_y\rangle_{\ZZ^d,K}^{\ff}+\sum_{a,b\in\Sigma}
 \langle\sigma_x\sigma_a\rangle_{\ZZ^d,K}^{\ff}\langle\sigma_y\sigma_b\rangle_{\ZZ^d,K}^{\ff}\langle\sigma_a;\sigma_b\rangle_{J,K}^{+}.
\]
By \eqref{eq:bulk-two-point-decay}, this readily proves Theorem~\ref{thm:truncated} in \(R_{\rm II}\). 
\end{proof}

\subsection{\texorpdfstring{From phase labels to ghost visits}{From phase labels to ghost visits}}\label{subsec:XOR}

Let us now define the good and bad surface boxes in Proposition~\ref{prop:ghost-certificate}. 

Fix an ordering of
$\Lambda_m$. Define $\mathscr H(\mathbf n_1,\mathbf n_2,\boldsymbol{\eps})\in\{\pm 1\}^{\Lambda_m}$ to be
$+1$ on the ghost cluster of $\widehat{\mathbf n_1+\mathbf n_2}$ and
$\eps_k$ on every other cluster, where $k$ is the first vertex of the cluster. Put
\[
 \xi^{\langle1\rangle}=\mathscr H(\mathbf n_1,\mathbf n_2,\boldsymbol{\eps}),
 \qquad
 \xi^{\langle2\rangle}=\mathscr H(\mathbf n_1,\mathbf n_2,-\boldsymbol{\eps}).
\]
These two colourings agree on the ghost cluster and are opposite everywhere
else. Under $\widehat{\PP}^{+;\{x,y\},\varnothing}_{\Lambda_m}$, write $\nu_{xy}$ for the common marginal law of $\xi^{\langle i\rangle}$ ($i=1,2$) on $\{\pm1\}^{\Lambda_m}$. 

Let $\Psi_{\Lambda_m}^+=\mu_{\Lambda_m;J,K}^+\otimes\mu_{\Lambda_m;J,K}^+$
be the law of two independent plus-boundary Ising configurations
$(\sigma^{(1)},\sigma^{(2)})$, and let $\nu_0$ be the law on $\{\pm1\}^{\Lambda_m}$ of their
pointwise product $\sigma^{(1)}\sigma^{(2)}$.

The identification of the XOR-Ising law with the colouring of a
sourceless double current is due to Lis in the planar case~\cite[Corollary~3.11 and Remark~3.12]{Lis22}. The version with sources, presented below,
is due to Hansen, Jiang and Klausen~\cite[Proposition~2.1 and Appendix~B.2]{HJK25}. Our observation is that positive magnetization implies that the Radon--Nikodym derivative is bounded.

\begin{lemma}[XOR-DRC coupling]\label{lem:XOR}
For distinct $x,y\in\Sigma\cap\Lambda_m$,
\begin{equation}\label{eq:radon}
 \frac{d\nu_{xy}}{d\nu_0}(\xi)
 =\frac{h_{xy}(\xi)}{\langle\sigma_x\sigma_y\rangle^+_{\Lambda_m;J,K}}
 \in[0, C],
 \qquad
 h_{xy}(\xi)=\Psi_{\Lambda_m}^+\bigl[
 \sigma_x^{(1)}\sigma_y^{(1)}\bigm|
 \sigma^{(1)}\sigma^{(2)}=\xi\bigr].
\end{equation}
Here $C>0$ depends only on $d,J,K$. 
\end{lemma}

\begin{proof}
The formula for the Radon--Nikodym derivative is given in~\cite[Proposition~2.1 and Appendix~B.2]{HJK25}.
To bound its numerator, substitute
$\sigma^{(2)}=\xi\sigma^{(1)}$ in the product Ising weight:
\[
 \Psi_{\Lambda_m}^+(\sigma^{(1)},\sigma^{(2)})\propto
 \exp\left(\sum_{\{u,v\}}K_{uv}\sigma_u^{(1)}\sigma_v^{(1)}
                         (1+\xi_u\xi_v)\right).
\]
The sum runs over $E^+(\Lambda_m)$, with
$\sigma_z^{(1)}=\sigma_z^{(2)}=\xi_z=1$ for $z\in \mathbf g_{\Lambda_m}$.
Given $\xi$, the first spin configuration $\sigma^{(1)}$ therefore has a plus-boundary
Ising law with nonnegative coupling constants $K_{uv}(1+\xi_u\xi_v)$.
GKS gives $0\le h_{xy}(\xi)\le1$. For surface $x,y$, the GKS inequalities give
$\langle\sigma_x\sigma_y\rangle_{\Lambda_m;J,K}^{+}
 \ge(\langle\sigma_0\rangle^+_{J,K})^2>0$,
proving the bound with $C=1/(\langle\sigma_0\rangle^+_{J,K})^2$. 
\end{proof}

For $u\in V_{b,m}$, let a \emph{local phase label} be a deterministic
function
\[
 F_u:\{\pm1\}^{B_{b,u}}\longrightarrow\{\pm1\},
 \qquad F_u(-\zeta)=-F_u(\zeta).
\]
We write $F_u(\xi)$ for the phase label assigned to the restriction of $\xi$ to $B_{b,u}$.
Intuitively, this label indicates which pure phase is suggested by the local spin configuration.
We will construct $F_u$ by choosing a set
$U\subseteq B_{b,u}$ of odd cardinality and setting
$ F_u(\xi):=\operatorname{sgn}\Bigl(\sum_{i\in U}\xi_i\Bigr)$. The key observation is
\begin{equation}\label{eq:observationcur}
 \{F_u(\xi^{\langle1\rangle})=+1\}\cap \{F_u(\xi^{\langle2\rangle})=+1\}
 \subseteq
 \{\mathbf g_{\Lambda_m}\longleftrightarrow B_{b,u}\text{ in }
          \widehat{\mathbf n_1+\mathbf n_2}\}.
\end{equation}
Indeed, if the ghost cluster misses $B_{b,u}$, the two colourings
are opposite on $B_{b,u}$, so locality and oddness make
their phase labels opposite. 

Define
\begin{equation}\label{eq:vote-consistency}
 \mathcal I_u(\xi)
 ={}\mathbf1\{F_u(\xi)=F_v(\xi)\text{ for every }v\sim u\} \times\mathbf1\{u\notin\partial V_{b,m}
                         \text{ or }F_u(\xi)=+1\}.
\end{equation}
In other words, $\mathcal I_u(\xi)=1$ if and only if
$F_u(\xi)$ agrees with all neighbouring phase labels and, when
$u\in\partial V_{b,m}$, equals $+1$. 
Along a path of sites with $\mathcal I=1$ that
reaches $\partial V_{b,m}$, all these phase labels are $+1$. 

The following proposition
provides phase labels, such that under the XOR measure, failures of
\eqref{eq:vote-consistency} are unlikely. Its proof is postponed to Section~\ref{subsec:voting}. 

\begin{proposition}\label{prop:reliable-votes}
For every $\eta\in(0,1)$, there are arbitrarily large even $b$ for which the following holds.
For every $m\ge9.5b$ with $2m/b$ odd, one can choose local phase labels $(F_u)_{u\in V_{b,m}}$ such that
\begin{equation}\label{eq:reliable-votes}
 \nu_0\bigl(\mathcal I_u(\xi)=0\text{ for all }u\in A\bigr)
 \le\eta^{|A|}, \qquad (\forall A\subseteq V_{b,m}).
\end{equation}
\end{proposition}

\begin{proof}[Proof of Proposition~\ref{prop:ghost-certificate}]
Given $\rho\in(0,1)$, choose $\eta\in(0,1)$ so that
$2\sqrt\eta\le\rho$, and take $b$ and the local phase labels supplied by
Proposition~\ref{prop:reliable-votes}. Define
\begin{equation}\label{eq:ghost-field-definition}
 \mathcal J_u(\mathbf n_1,\mathbf n_2,\boldsymbol{\eps})
 =\mathcal I_u(\xi^{\langle1\rangle})
  \mathcal I_u(\xi^{\langle2\rangle}),
 \qquad u\in V_{b,m}.
\end{equation}
Lemma~\ref{lem:XOR} and
\eqref{eq:reliable-votes} give, for $j=1,2$,
\[
 \widehat{\PP}^{+;\{x,y\},\varnothing}_{\Lambda_m}
 \bigl(\mathcal I_u(\xi^{\langle j\rangle})=0
       \text{ for all }u\in A\bigr)
 \le C\eta^{|A|}.
\]
To bound the probability that $\mathcal J=0$ on $A$, we sum over the $2^{|A|}$ choices of $A_0\subseteq A$, requiring
$\mathcal I(\xi^{\langle1\rangle})=0$ on $A_0$ and
$\mathcal I(\xi^{\langle2\rangle})=0$ on $A\setminus A_0$.
For each choice, the probability is at most
$C\min\{\eta^{|A_0|},\eta^{|A\setminus A_0|}\}
\le C\eta^{|A|/2}$; thus
\[
 \widehat{\PP}^{+;\{x,y\},\varnothing}_{\Lambda_m}
 (\mathcal J_u=0\text{ for all }u\in A)
 \le C(2\sqrt\eta)^{|A|}\le C\rho^{|A|}.
\]

For \textup{(ii)}, let $u=u_0,u_1,\ldots,u_k$ be a nearest-neighbour
path in $V_{b,m}$ with $\mathcal J_{u_i}=1$ for all $i$ and
$u_k\in\partial V_{b,m}$. By \eqref{eq:vote-consistency},
\(
 F_u(\xi^{\langle1\rangle})=F_u(\xi^{\langle2\rangle})=+1.
\)
Property \textup{(ii)} follows from \eqref{eq:observationcur}.
\end{proof}

\subsection{\texorpdfstring{Constructing local XOR phase labels}{Constructing local XOR phase labels}}\label{subsec:voting}

It remains to prove Proposition~\ref{prop:reliable-votes}, which concerns only the XOR law $\nu_0$.
Our construction is motivated by two classical features of
coarse graining for the homogeneous FK measure in the supercritical regime:
(1) a given large box typically contains a large FK component, and the large components of neighbouring good boxes connect to form a global cluster~\cite{Pis96};
(2) with high probability, the spin majority in a box agrees with the
common spin sign of its large FK component~\cite{Pis96,CP00}.

We couple $\xi\sim\nu_0$ to two independent FK--Ising pairs
$(\sigma^{(1)},\omega^{(1)})$ and $(\sigma^{(2)},\omega^{(2)})$,
each provided by the Edwards--Sokal coupling, so that 
$\xi=\sigma^{(1)}\sigma^{(2)}$.

We define a local success event for each box, with
two requirements:
\begin{itemize}
 \item[\textnormal{(a)}] the geometry is good in both FK copies, so the
selected local components connect across neighbouring successful boxes and reach $\mathbf g_{\Lambda_m}$ at the boundary;
 \item[\textnormal{(b)}] the phase label defined below agrees with the product of the signs of the large local components selected in the two FK copies.
\end{itemize}

Along a path of successful boxes to the plus
boundary, the selected FK components in both FK copies connect to $\mathbf g_{\Lambda_m}$ by (a)
and hence have sign $+1$, so the phase label is also $+1$ by (b). We shall construct the required geometry (requirement (a)) in Proposition~\ref{prop:surface-good-box} and deal with the reliability of these phase labels (requirement (b)) in Proposition~\ref{prop:surface-voting}.

We now specify the phase labels in our setting. For $M\ge4$ and an even
scale $a\ge2$, set $b=(2M+1)a$. For $u\in V_{b,m}$, put
\[
 U_u:=V_{a,m}\cap B_{b,u}=u+a\{-M,\ldots,M\}^{d-1},\qquad N_M:=|U_u|=(2M+1)^{d-1}.
\]
The sets $(U_u)_{u\in V_{b,m}}$ partition $V_{a,m}$. 
Throughout this subsection, we identify each horizontal site $v$
with the surface vertex $(v,0)$; in particular, $U_u$ is regarded as
a subset of $\Sigma$.
We call the vertices in
$\mathcal S:=\bigcup_{u\in V_{b,m}}U_u=V_{a,m}$ the sampling sites.
For $\xi\in\{\pm 1\}^{B_{b,u}}$, define
\[
 F_u(\xi)=\operatorname{sgn}\Bigl(\sum_{v\in U_u}\xi_v\Bigr).
\]
In other words, we label each local box by the majority sign of $(2M+1)^{d-1}$ well-separated spins on the surface.

The classical FK phase labels in~\cite[Section~2.3.3]{BIV00}
use the magnetization of the whole box together with local
FK geometry; see also~\cite{Pis96,CP00}. Here we use well-separated
sampling sites to simplify the XOR argument. Using all surface spins
would instead require additional overlap estimates and a
bounded-differences argument controlling the contributions of entire
clusters.

For $a\ge2$ and $m\ge1$ with $2m/a$ odd, set
\[
 U_{a,v}=\bigl((v+\{-3a,\ldots,3a\}^{d-1})\times\{0,\ldots,2a\}\bigr)\cap\Lambda_m,
 \qquad v\in V_{a,m}.
\]

Write $\widetilde{U_{a,v}}$ for the graph on $U_{a,v}$ and its neighbours in $\mathbf g_{\Lambda_m}$, with edge set
\[
 E_{\Lambda_m}(U_{a,v})=E(U_{a,v})\cup\{\{x,z\}:x\in U_{a,v},\ z\in\mathbf g_{\Lambda_m},\ x\sim z\}.
\]

We first state two propositions describing the geometry of the FK configuration.

\begin{proposition}
\label{prop:surface-good-box}
Fix $(J,K)\in R_{\rm II}$. For every $p\in(0,1)$, there are arbitrarily
large even $a$ for which the following holds for every $m$ with $2m/a$ odd.

For $\omega\in\{0,1\}^{E^+(\Lambda_m)}$, there are local indicators
$I_v=I_v(\omega)$ and, on $\{I_v=1\}$, $\leftrightarrow^{\mathbf g}$-clusters
$C_v=C_v(\omega)$ in $\widetilde{U_{a,v}}$, indexed by $v\in V_{a,m}$,
with the following properties:
\par
\begin{enumerate}[label=\textup{(\roman*)}]
 \item For every deterministic $A\subseteq V_{a,m}$,
 \begin{equation}\label{ac:prescribed}
 \Phi_{\Lambda_m;J,K}^{+}(I_v=0\text{ for all }v\in A)\le p^{|A|}.
 \end{equation}
 \item If $I_v=I_w=1$ and $|v-w|_1=a$, then $C_v\cap C_w\cap\Lambda_m\ne\varnothing$.
 \item If $I_v=1$ and $v$ has an open arm reaching sup-distance
 $r_a:=\lfloor a/64\rfloor$ in $\Lambda_m$, then $v\in C_v$.
 \item If $I_v=1$ and $v\in\partial V_{a,m}$, then $C_v$ meets $\mathbf g_{\Lambda_m}$.
\end{enumerate}
\end{proposition}

\begin{proof}
The construction uses standard FK connectivity arguments.
We first use Theorem~\ref{thm:slab-approximation} to obtain
$\langle\sigma_0\rangle_{\Slab_H;J,K}^{+}>0$ for some finite $H$.
We then adapt the surface-tension comparison argument of
Bodineau and Severo~\cite{Bod05,Severo24} to the present setting. 
We next construct the first-scale good boxes as follows.
For $d=3$, we use the dynamic renormalization of
Barsky--Grimmett--Newman~\cite{BGN91}, as developed for FK
percolation by Bodineau~\cite{Bod05}.
For $d\ge4$, we use the sprinkling method of
Benjamini--Tassion~\cite{BT17} in the form developed by
Severo~\cite{Severo24}. 
A final sprinkling step yields~\textup{(iii)}.
The full construction is given in Sections~\ref{sec:free-surface-connectivity}--\ref{ac:completion} of Appendix~\ref{sec:goodbox}.
\end{proof}

\begin{proposition}\label{prop:surface-free-arm}
Fix $(J,K)\in R_{\rm II}$. There exists a constant
$\alpha>0$ such that, for every sufficiently large integer $a$,
\begin{equation}\label{eq:probe-local-free}
 \Phi_{\Lambda_{2r_a};J,K}^{\ff}
 \bigl(0\longleftrightarrow\{x:|x|_\infty=\lfloor a/64\rfloor\}\bigr)\ge\alpha.
\end{equation}
\end{proposition}
\begin{proof}
We use the good boxes as in the proof of Proposition~\ref{prop:surface-good-box}.
A union bound gives a chain of good boxes whose open clusters connect the central cell to beyond distance $r_a$ with probability at least $1/2$.
Finite energy then connects $0$ to this path at a cost independent of $a$.
The full proof is given in Appendix~\ref{sec:surface-free-arm}.
\end{proof}

Let $\mathsf{ES}_{\Lambda_m;J,K}^{+}$ denote the Edwards--Sokal
coupling measure of $\mu_{\Lambda_m;J,K}^{+}$ and
$\Phi_{\Lambda_m;J,K}^{+}$.
We shall work under $(\mathsf{ES}_{\Lambda_m;J,K}^{+})^{\otimes2}$.
The marginal laws are
$\omega^{(i)}\sim\Phi_{\Lambda_m;J,K}^{+}$ and
$\sigma^{(i)}\sim\mu_{\Lambda_m;J,K}^{+}$.
Set
$I_v^{(i)}=I_v(\omega^{(i)})$ and
$C_v^{(i)}=C_v(\omega^{(i)})$ for $i=1,2$.
\par
Let $\mathcal{H}_u=1$ exactly when both of the following hold.
\begin{enumerate}[label=(\alph*)]
 \item The event $\mathcal G_u=\{I_v^{(1)}=I_v^{(2)}=1
 \text{ for every }v\in U_u\}$ holds.
 For each $i=1,2$, all $C_v^{(i)}$ with $v\in U_u$ are contained in a single global
$\leftrightarrow^{\mathbf g}$-cluster of $\omega^{(i)}$ by Proposition~\ref{prop:surface-good-box}\textup{(ii)}. Denote it by $\mathcal C_u^{(i)}$.
Write $\widehat{\sigma}_u^{(i)}$ for the spin sign of
$\mathcal C_u^{(i)}$.
 \item The local phase label at $u$, $F_u:=F_u(\xi)$, equals
 $\widehat{\sigma}_u^{(1)}\widehat{\sigma}_u^{(2)}$, where $\xi=\sigma^{(1)}\sigma^{(2)}$.
\end{enumerate}

\begin{proposition}\label{prop:surface-voting}
For every $\delta>0$, one can choose an integer $M\ge4$
such that, for arbitrarily large even $a$ and $b=(2M+1)a$, the indicators $\mathcal H_u$ defined above satisfy
\[
 (\mathsf{ES}_{\Lambda_m;J,K}^{+})^{\otimes2}(\mathcal{H}_u=0\text{ for all }u\in A)\le\delta^{|A|}
\]
for every $m\ge9.5b$ with $2m/b$ odd and every $A\subseteq V_{b,m}$.
\end{proposition}

As in~\cite{Pis96,CP00,GP26}, we separate the contribution of
the large FK components from the fluctuations of the remaining
cluster signs in the phase label $F_u(\xi)=\operatorname{sgn}\Bigl(\sum_{v\in U_u}\xi_v\Bigr)$. The key is to show that a positive fraction of the
sampling sites in $U_u$ belong to the selected large components in both FK copies. Their contribution to the spin sum has the correct
sign $\widehat{\sigma}_u^{(1)}\widehat{\sigma}_u^{(2)}$ and is of order $N_M$. 
Hoeffding's inequality~\cite{Hoe63} makes an opposing fluctuation
exponentially unlikely.

\begin{proof}
For $p\in (0,1)$ fixed at the end of the proof, choose $a$ provided by Proposition~\ref{prop:surface-good-box}.
\proofstep{Step 1. Controlling failures of condition \textup{(b)}.}
Condition on both FK configurations and on the signs
$\widehat{\sigma}_u^{(i)}$, $i=1,2$, for every $u$ such that
$\mathcal G_u$ holds. For a deterministic $B\subseteq V_{b,m}$,
on $\bigcap_{u\in B}\mathcal G_u$ we claim the following equality
in (conditional) distribution:
\begin{equation}\label{eq:chernoff}
 \begin{gathered}
 \left(\sum_{v\in U_u}\sigma_v^{(1)}\sigma_v^{(2)}\right)_{u\in B}
 \overset{\mathrm d}{=}
 \left(K_u\widehat\sigma_u^{(1)}\widehat\sigma_u^{(2)}
       +\sum_{j=1}^{N_M-K_u}\varepsilon_{u,j}\right)_{u\in B},\qquad
 K_u=|U_u\cap\mathcal C_u^{(1)}\cap\mathcal C_u^{(2)}|,
 \end{gathered}
\end{equation}
where the variables $\varepsilon_{u,j}$ are independent and
uniform on $\{\pm1\}$.

For $v\in U_u\cap\mathcal C_u^{(1)}\cap\mathcal C_u^{(2)}$, we have
$\sigma_v^{(1)}\sigma_v^{(2)}=
\widehat\sigma_u^{(1)}\widehat\sigma_u^{(2)}$.
The remaining sampling sites form
$\mathcal V=\bigcup_{u\in B}
\bigl(U_u\setminus(\mathcal C_u^{(1)}\cap\mathcal C_u^{(2)})\bigr)$. For $u\in B$ and
$v\in U_u\setminus(\mathcal C_u^{(1)}\cap\mathcal C_u^{(2)})$, choose $i_v$ so that $v\notin\mathcal C_u^{(i_v)}$.
Let $D_v^{(i)}$ be the global cluster of $\omega^{(i)}$ containing $v$. 
It suffices to show that, for each $v\in\mathcal V$, $D_v^{(i_v)}$ (1) is disjoint from $\mathbf g_{\Lambda_m}\cup(\mathcal S\setminus\{v\})$, and (2) differs from every
$\mathcal C_{u'}^{(i_v)}$ for which $\mathcal G_{u'}$ holds.
Indeed, conditional on all other cluster signs, the signs
$\sigma_v^{(i_v)}$, $v\in\mathcal V$, are independent and uniform
on $\{\pm1\}$ by the Edwards--Sokal coupling. This proves \eqref{eq:chernoff}.

Each sampling site is at least $a/2-1$ from $\partial_\LL\Lambda_m$,
so a connection to $\mathbf g_{\Lambda_m}$ would supply an open arm reaching sup-distance $r_a$ inside $\Lambda_m$.
Fix $v\in \mathcal V$. Since $I_v^{(i_v)}=1$ on $\bigcap_{u\in B}\mathcal G_u$, Proposition~\ref{prop:surface-good-box}\textup{(iii)}
therefore implies that $D_v^{(i_v)}$ is nonghost and has radius
less than $r_a$ about $v$;
otherwise $v\in C_v^{(i_v)}\subseteq\mathcal C_u^{(i_v)}$.
Distinct sampling sites are at least $a$ apart, so (1) follows.
For (2), every nonghost selected global component
$\mathcal C_{u'}^{(i_v)}$ has diameter at least $2a$, since it
meets both local boxes centred at $u'\pm4ae_1$.
It therefore cannot equal $D_v^{(i_v)}$, whose diameter is less
than $2r_a$. This proves the claim.
\par

We now bound $K_u$ from below. Fix $\alpha$ as in
Proposition~\ref{prop:surface-free-arm} and take $a$ sufficiently large.
For $v\in\mathcal S$, let $W_v=1$ when $v$ connects to $\{x:|x-v|_\infty=r_a\}$ inside $v+\Lambda_{2r_a}$ in both FK copies. $(v+\Lambda_{2r_a})_{v\in\mathcal S}$ are pairwise disjoint and lie in $\Lambda_m$.
By the domain Markov property and boundary monotonicity, the variables $W_v$ stochastically dominate
independent Bernoulli variables of parameter $\alpha^2$.
Put $N_u=\sum_{v\in U_u}W_v$. On $\mathcal G_u$, if $W_v=1$,
then $v$ belongs to both $\mathcal C_u^{(1)}$ and
$\mathcal C_u^{(2)}$ by
Proposition~\ref{prop:surface-good-box}\textup{(iii)}; hence $K_u\ge N_u$.

Hoeffding's inequality~\cite{Hoe63} and~\eqref{eq:chernoff}
bound the conditional probability of failures of condition
\textup{(b)} on $\bigcap_{u\in B}\mathcal G_u$ by
$\prod_{u\in B}f(K_u)$, where
$f(t)=\min\{1,2e^{-t^2/(2N_M)}\}$.
Since $f$ is decreasing and $K_u\ge N_u$ on $\mathcal G_u$,
averaging and dropping the restriction to $\bigcap_{u\in B}\mathcal G_u$ give
\[
 (\mathsf{ES}_{\Lambda_m;J,K}^{+})^{\otimes2}(\mathcal G_u\text{ and }
 F_u\ne\widehat\sigma_u^{(1)}\widehat\sigma_u^{(2)}
 \text{ for all }u\in B)
 \le(\mathsf{ES}_{\Lambda_m;J,K}^{+})^{\otimes2}\left[\prod_{u\in B}f(N_u)\right].
\]
The variables $N_u$ jointly dominate independent
$\mathrm{Bin}(N_M,\alpha^2)$ variables, thus
\begin{equation}\label{eq:vote-error}
 (\mathsf{ES}_{\Lambda_m;J,K}^{+})^{\otimes2}(\mathcal G_u\text{ and }F_u\ne\widehat\sigma_u^{(1)}\widehat\sigma_u^{(2)}\text{ for all }u\in B)
 \le \left(e^{-\alpha^2N_M/8}+2e^{-\alpha^4 N_M/8}\right)^{|B|}.
\end{equation}
Indeed, for $Z\sim\mathrm{Bin}(N_M,\alpha^2)$,
$\EE f(Z)\le\PP(Z<\alpha^2N_M/2)+2e^{-\alpha^4N_M/8}$.
We then use the binomial Chernoff bound $\PP(Z<\alpha^2N_M/2)\le e^{-\alpha^2N_M/8}$; see~\cite{Hoe63}.

\proofstep{Step 2. Controlling failures of condition (a).}
Fix a deterministic set $B_0\subseteq A$. On $\bigcap_{u\in B_0}\mathcal G_u^c$, choose
$v_u\in U_u$ and $i_u\in\{1,2\}$ with $I_{v_u}^{(i_u)}=0$
for each $u\in B_0$. There are at most $(2N_M)^{|B_0|}$ choices.
Proposition~\ref{prop:surface-good-box}\textup{(i)} and independence
of the two copies give
\begin{equation}\label{eq:geometry-error}
 (\mathsf{ES}_{\Lambda_m;J,K}^{+})^{\otimes2}(\mathcal G_u^c\text{ for all }u\in B_0)
 \le \left(2N_Mp\right)^{|B_0|}.
\end{equation}

\proofstep{Step 3. Conclusion.}
On the event that $\mathcal H_u=0$ for every $u\in A$, let
$B_0=\{u\in A:\mathcal G_u\text{ fails}\}$ and $B=A\setminus B_0$.
For every $u\in B$, $\mathcal G_u$ holds and
$F_u\ne\widehat\sigma_u^{(1)}\widehat\sigma_u^{(2)}$.
Using the minimum of \eqref{eq:vote-error} on $B$ and
\eqref{eq:geometry-error} on $B_0$ and summing over the $2^{|A|}$ choices of $B_0$ gives
\begin{equation}\label{eq:final-vote-bound}
 (\mathsf{ES}_{\Lambda_m;J,K}^{+})^{\otimes2}(\mathcal H_u=0\text{ for all }u\in A)
 \le\left(2\max\left\{\sqrt{e^{-\alpha^2 N_M/8}+2e^{-\alpha^4N_M/8}},\sqrt{2N_Mp}\right\}\right)^{|A|}.
\end{equation}
For $\delta>0$, first choose $M$ so that $e^{-\alpha^2N_M/8}+2e^{-\alpha^4 N_M/8}\le\delta^2/4$, and
then choose $p$ so that $2N_Mp\le\delta^2/4$. 
Finally Proposition~\ref{prop:surface-good-box} supplies
arbitrarily large even $a$ for this $p$.
\end{proof}

Finally we prove Proposition~\ref{prop:reliable-votes} and thereby complete the proof of Theorem~\ref{thm:truncated} in $R_{\rm II}$.

\begin{proof}[Proof of Proposition~\ref{prop:reliable-votes}]
Fix $\eta\in(0,1)$, choose $\delta\in(0,1)$ such
that $(2d-1)\delta^{1/(2d-1)}\le\eta$. Apply
Proposition~\ref{prop:surface-voting} with this $\delta$, and use the
local phase labels defined above. 

\phantomsection\label{par:voting-propagation}
If $u,v\in V_{b,m}$ are neighbours and
$\mathcal H_u=\mathcal H_v=1$, then $\widehat{\sigma}_u^{(i)}=\widehat{\sigma}_v^{(i)}$ for $i=1,2$ by Proposition~\ref{prop:surface-good-box}\textup{(ii)}. Condition \textup{(b)} therefore gives $F_u=F_v$.

If $u\in\partial V_{b,m}$ and $\mathcal H_u=1$, then $\mathcal C_u^{(i)}$ meets $\mathbf g_{\Lambda_m}$ for $i=1,2$ by Proposition~\ref{prop:surface-good-box}\textup{(iv)}, so $F_u=+1$.

For $u\in V_{b,m}$, let
\(
 N[u]=\{u\}\cup\{v\in V_{b,m}:|u-v|_1=b\}
\). Then
\[
 \{\mathcal I_u(\xi)=0\}
 \subseteq\bigcup_{w\in N[u]}\{\mathcal H_w=0\}.
\]
For a deterministic $A\subseteq V_{b,m}$, if $\mathcal I=0$ on
$A$, choose one $w(u)\in N[u]$ with $\mathcal H_{w(u)}=0$ for each $u\in A$.
There are at most $(2d-1)^{|A|}$ choices. Since any site can belong to at
most $2d-1$ of these neighbourhoods, Proposition~\ref{prop:surface-voting} gives
\begin{equation}\label{eq:consistency-bound}
 \nu_0\bigl(\mathcal I_u(\xi)=0\text{ for all }u\in A\bigr)
 \le (2d-1)^{|A|}\delta^{|A|/(2d-1)}\le\eta^{|A|}.
\end{equation}
With $M$ fixed, $a$ can be chosen to be arbitrarily large,
and hence $b=(2M+1)a$ can also be arbitrarily large. This proves the proposition.
\end{proof}

\subsection{\texorpdfstring{Truncated two-point functions in $R_{\rm III}$}{Truncated two-point functions in R III}}
\label{subsec:bulk-ordered}

Suppose now $(J,K)\in R_{\rm III}$. Let us first present the
bulk analogue of Proposition~\ref{prop:surface-good-box}.

For the bulk construction put $\Lambda_m^{\rm b}=\{-m,\ldots,m-1\}^{d-1}\times\{0,\ldots,m-1\}$. For $v\in\ZZ^d$ and $t\ge1$, set
\(
 Q_t(v)=v+\{-t,\ldots, t\}^d.
\)
Write
$\partial Q_t(v)=\{x\in Q_t(v):|x-v|_\infty=t\}$.
For even $a\ge2$ and $m\in a\mathbb N$, define
\begin{equation}\label{eq:bulk-fine-grid}
 V_{a,m}^{\mathrm b}
   =a\bigl(\ZZ+\tfrac12\bigr)^d\cap\Lambda_m^{\rm b}.
\end{equation}
Two sites of $V_{a,m}^{\mathrm b}$ are neighbours if they differ by $a$ in one coordinate and agree in all others. The boundary indices of $V_{a,m}^{\mathrm b}$ are
\[
 \partial V_{a,m}^{\mathrm b}
 =\bigl\{v\in V_{a,m}^{\mathrm b}:v+ae\notin V_{a,m}^{\mathrm b}
          \text{ for some }e\in\{\pm e_1,\ldots,\pm e_{d-1},e_d\}\bigr\}.
\]
Define $U_{a,v}^{\mathrm b}=Q_{3a}(v)\cap (\Lambda_m^{\rm b}\setminus\Sigma)$. Write $\widetilde{U_{a,v}^{\mathrm b}}$ for the graph on $U_{a,v}^{\mathrm b}$ and its neighbours in $\mathbf g_{\Lambda_m^{\rm b}}$ with edge set
\[
 E_{\Lambda_m^{\rm b}}(U_{a,v}^{\mathrm b})
 = E(U_{a,v}^{\mathrm b})\cup
 \bigl\{\{x,z\}:x\in U_{a,v}^{\mathrm b},\ z\in\mathbf g_{\Lambda_m^{\rm b}},\ x\sim z\bigr\}.
\] 
\begin{proposition}
\label{prop:bulk-good-box}
Fix $K>K_c(d)$ and $J\ge0$. There are constants $C,c>0$ such that, for every sufficiently
large $a\in4\ZZ_{>0}$ and every $m\in a\mathbb N$ with
$m\ge8a$, the following holds.
For $\omega\in\{0,1\}^{E^+(\Lambda_m^{\rm b})}$, there are
local indicators $I_v=I_v(\omega)$ and, on $\{I_v=1\}$,
open clusters $C_v=C_v(\omega)$ of the graph $\widetilde{U_{a,v}^{\mathrm b}}$,
indexed by $v\in V_{a,m}^{\mathrm b}$, with the following properties.
\begin{enumerate}[label=\textup{(\roman*)}]

 \item For every deterministic $A\subseteq V_{a,m}^{\mathrm b}$,
\begin{equation}\label{eq:bulk-good-prescribed}
 \Phi_{\Lambda_m^{\rm b};J,K}^{+}
    (I_v=0\text{ for every }v\in A)
 \le p(a)^{|A|},\qquad p(a)=Ce^{-ca}.
\end{equation}
\par
 \item If $I_v=I_w=1$ and $|v-w|_1=a$, then $C_v\cap C_w\cap\Lambda_m^{\rm b}\ne\varnothing$.
 \item If $I_v=1$ and an open path in $\Lambda_m^{\rm b}$
 from $v$ reaches sup-distance $r_a=\lfloor a/64\rfloor$, then $v\in C_v$.
 \item If $v\in\partial V_{a,m}^{\mathrm b}$ and $I_v=1$,
 then $C_v$ meets $\mathbf g_{\Lambda_m^{\rm b}}$.
\end{enumerate}
\end{proposition}

\begin{proof}
This is a consequence of Pisztora's classical coarse graining and
local-uniqueness estimates~\cite{Pis96}, which apply for every
$K>K_c(d)$ by Bodineau's slab-percolation theorem~\cite{Bod05}.
Section~\ref{sec:bulk-boxes} gives the short adaptation to our
setting.
\end{proof}

In the remainder of this subsection, we prove \textbf{(EXP$_{\mathrm{T}}$)} in $R_{\rm III}$.

\begin{proof}[Proof of Theorem~\ref{thm:truncated} in $R_{\rm III}$]
Fix distinct $x,y\in\LL$, put $r=|x-y|$, and take
$m\in b\mathbb N$ with $m\ge|x|_\infty+2r+20b$; the scale $b$ is
chosen below.

\proofstep{Step 1. Coarse Graining.}
This step follows the exploration argument in Section~\ref{subsec:fresh}. For an even integer $b\ge2$, use all centres $u\in b\bigl(\ZZ+\tfrac12\bigr)^d\cap\LL$
to partition the vertices of $\LL$ into the cells
\begin{equation}\label{eq:bulk-current-boxes}
 \mathscr B_{b,u}=u+\{-b/2,\ldots,b/2-1\}^d.
\end{equation}
The cells $(\mathscr B_{b,u})_{u\in V_{b,m}^{\mathrm b}}$ partition $\Lambda_m^{\rm b}$.

For $\delta>0$, let $A^{\mathrm b}_{r,\delta}$ be the event that an
$x$--$y$ path in $\Lambda_m^{\rm b}$, open in
$\widehat{\mathbf n_1}$, visits at most $\delta r$ cells in $(\mathscr B_{b,u})_{u\in V_{b,m}^{\mathrm b}}$ that are also visited by the ghost cluster in
$\widehat{\mathbf n_1+\mathbf n_2}$.
Repeat the exploration in Lemma~\ref{lem:fresh}, and note that
two vertices in one cell of $\Lambda_m^{\rm b}$ can be joined by at most $db$ edges of
coupling constant $K$. Hence
\begin{equation}\label{eq:bulk-fresh}
 \PP^{+;\{x,y\},\varnothing}_{\Lambda_m^{\rm b}}(x\not\leftrightarrow \mathbf g_{\Lambda_m^{\rm b}})
 \le\PP^{+;\{x,y\},\varnothing}_{\Lambda_m^{\rm b}}(A^{\mathrm b}_{r,\delta})
       +(1-\vartheta_b)^{\delta r},\qquad
 \vartheta_b=\bigl(1-1/\cosh K\bigr)^{db}>0.
\end{equation}

\proofstep{Step 2. Phase labels.}
This step adapts the phase-label construction in Section~\ref{subsec:voting}
and the ghost-visit argument in Section~\ref{subsec:XOR}.
Now take $b=(2M+1)a$, where $M\ge4$ and $a$ is a
scale as in Proposition~\ref{prop:bulk-good-box}.
For $u\in V_{b,m}^{\mathrm b}$, use
\begin{equation}\label{eq:bulk-voting-supports}
 U_u:=V_{a,m}^{\mathrm b}\cap\mathscr B_{b,u}=u+a\{-M,\ldots,M\}^d,\qquad N_M:=|U_u|=(2M+1)^d.
\end{equation}
For $\xi\in\{\pm1\}^{\Lambda_m^{\rm b}}$ and $u\in V_{b,m}^{\mathrm b}$, set
$F_u(\xi)=\operatorname{sgn}(\sum_{v\in U_u}\xi_v)$ and define
$\mathcal I_u(\xi)$ as in \eqref{eq:vote-consistency} on $V_{b,m}^{\mathrm b}$ with boundary $\partial V_{b,m}^{\mathrm b}$. 

Take two independent Edwards--Sokal pairs $(\omega^{(i)},\sigma^{(i)})$, $i=1,2$, with plus b.c. on $\Lambda_m^{\rm b}$. Write $(\mathsf{ES}_{\Lambda_m^{\rm b};J,K}^{+})^{\otimes2}$ for their joint law and set $\xi=\sigma^{(1)}\sigma^{(2)}$. Let $\mathcal G_u$ be the event that $I_v(\omega^{(i)})=1$ for every $v\in U_u$ and both $i$. On $\mathcal G_u$, let $\mathcal C_u^{(i)}$ be the global open cluster of $\omega^{(i)}$ containing every $C_v(\omega^{(i)})$ with $v\in U_u$, and let $\widehat\sigma_u^{(i)}$ be its sign. Define the indicator $\mathcal H_u$ to equal one exactly when $\mathcal G_u$ holds and $F_u(\xi)=\widehat\sigma_u^{(1)}\widehat\sigma_u^{(2)}$. Proposition~\ref{prop:bulk-good-box}\textup{(ii), (iv)} then gives $\mathcal C_u^{(i)}=\mathcal C_w^{(i)}$ for neighbouring $u,w$ on $\mathcal G_u\cap\mathcal G_w$, and $\widehat\sigma_u^{(i)}=+1$ on $\mathcal G_u$ for $u\in\partial V_{b,m}^{\mathrm b}$.

Condition on both FK configurations and on $\widehat\sigma_u^{(i)}$ for $i=1,2$ and all $u$ such that $\mathcal G_u$ holds. For every deterministic $B\subseteq V_{b,m}^{\mathrm b}$, on $\bigcap_{u\in B}\mathcal G_u$, we have the same conditional identity in distribution as in~\eqref{eq:chernoff}
\[
 \left(\sum_{v\in U_u}\xi_v\right)_{u\in B}
 \overset{\mathrm d}{=}
 \left(K_u\widehat\sigma_u^{(1)}\widehat\sigma_u^{(2)}
       +\sum_{j=1}^{N_M-K_u}\varepsilon_{u,j}\right)_{u\in B},
\]
where $K_u=|U_u\cap\mathcal C_u^{(1)}\cap\mathcal C_u^{(2)}|$ and the $\varepsilon_{u,j}$ are independent uniform signs. The argument of Step~1 in the proof of Proposition~\ref{prop:surface-voting} applies here by Proposition~\ref{prop:bulk-good-box}\textup{(iii)}.

To control $K_u$, we use the classical connectivity
estimate for the homogeneous FK measure with free b.c.~\cite[Theorem~3.2(i)]{Pis96}, whose slab-threshold assumption
holds for $K>K_c(d)$ by~\cite{Bod05}:
there are $\alpha>0$ and $a_1<\infty$, depending only on $d,K$, such
that, for every integer $a\ge a_1$,
\begin{equation}\label{eq:bulk-probe-free}
 \Phi_{Q_{r_a}(0);K}^{\ff}
  \bigl(0\longleftrightarrow\partial Q_{r_a}(0)
                        \bigr)\ge\alpha.
\end{equation}
The cubes $Q_{r_a}(v)$ around the sampling sites are disjoint and lie in $\Lambda_m^{\rm b}\setminus\Sigma$. Let $N_u$ count the sites $v\in U_u$ that are joined to $\partial Q_{r_a}(v)$ in both FK copies. Under $(\mathsf{ES}_{\Lambda_m^{\rm b};J,K}^{+})^{\otimes2}$, by \eqref{eq:bulk-probe-free} and the domain Markov property, $N_u$ jointly dominate independent $\mathrm{Bin}(N_M,\alpha^2)$ variables. On $\mathcal G_u$, Proposition~\ref{prop:bulk-good-box}\textup{(iii)} gives $K_u\ge N_u$.
For any $\varepsilon\in(0,1)$, first choose $M$ and then take $a\in4\ZZ_{>0}$ sufficiently large in \eqref{eq:bulk-good-prescribed}. The argument of \eqref{eq:final-vote-bound}, with $p=p(a)$, then gives
\begin{equation}\label{eq:epsilondelta}
     (\mathsf{ES}_{\Lambda_m^{\rm b};J,K}^{+})^{\otimes2}
 \bigl(\mathcal H_u=0\text{ for all }u\in A\bigr)\le\varepsilon^{|A|},
 \qquad \forall A\subseteq V_{b,m}^{\mathrm b}.
\end{equation}
For any $\eta\in(0,1)$, take $\varepsilon=(\eta/(2d+1))^{2d+1}$ in \eqref{eq:epsilondelta}. This gives the bulk analogue of Proposition~\ref{prop:reliable-votes}: 
\[
 \nu_0(\mathcal I_u=0\text{ for all }u\in A)\le\eta^{|A|},\qquad  \forall A\subseteq V_{b,m}^{\mathrm b}.
\]
where $\nu_0$ is the plus b.c. XOR law on
$\Lambda_m^{\rm b}$.

On
\[
 \widehat\PP^{+;\{x,y\},\varnothing}_{\Lambda_m^{\rm b}}=\PP^{+;\{x,y\},\varnothing}_{\Lambda_m^{\rm b}}\otimes
 \operatorname{Unif}\bigl(\{-1,+1\}^{\Lambda_m^{\rm b}}\bigr),
\]
construct $\xi^{\langle1\rangle},\xi^{\langle2\rangle}$ as in
Section~\ref{subsec:XOR}: both equal $+1$ on the ghost cluster of
$\widehat{\mathbf n_1+\mathbf n_2}$; on each other cluster, their values are
$\eps_k$ and $-\eps_k$, respectively, where $k$ is its first vertex in
some fixed ordering of $\Lambda_m^{\rm b}$.
Write $\nu_{xy}$ for their common marginal law.

For $K>K_c(d)$, the classical surface magnetization
result~\cite{FP87-1}, together with GKS, gives a constant $m_*=m_*(K)>0$ such that
\begin{equation}\label{eq:bulk-normalization}
 \langle\sigma_x\sigma_y\rangle^+_{\Lambda_m^{\rm b};J,K}
 \ge m_*^2\qquad(x,y\in\Lambda_m^{\rm b}).
\end{equation}
The coupling and the density identity of Hansen, Jiang and Klausen~\cite[Proposition~2.1]{HJK25}, together with
\eqref{eq:bulk-normalization}, give
$\nu_{xy}\le m_*^{-2}\nu_0$ for arbitrary $x,y\in \Lambda_m^{\rm b}$.
For each $u\in V_{b,m}^{\mathrm b}$, set
$\mathcal J_u=\mathcal I_u(\xi^{\langle1\rangle})
\mathcal I_u(\xi^{\langle2\rangle})$
as in \eqref{eq:ghost-field-definition}. 
The argument of Proposition~\ref{prop:ghost-certificate} gives
\begin{equation}\label{eq:bulk-ghost-defects}
 \widehat\PP^{+;\{x,y\},\varnothing}_{\Lambda_m^{\rm b}}(\mathcal J_u=0\text{ for all }u\in A)
 \le C(2\sqrt\eta)^{|A|},\qquad \forall A\subseteq V_{b,m}^{\mathrm b}.
\end{equation}
Call the cell $\mathscr B_{b,u}$ good if $\mathcal J_u=1$ and bad otherwise,
and excellent if $u$ is joined to $\partial V_{b,m}^{\mathrm b}$ through
good sites. The opposed-colouring argument of
Proposition~\ref{prop:ghost-certificate} shows that every excellent cell is visited by the ghost cluster in the double random current.

\proofstep{Step 3. Counting paths.}
This step follows the energy--entropy argument in Section~\ref{subsec:energy-entropy}.
On $A^{\mathrm b}_{r,\delta}$, apply the same path-modification procedure as in Step~1 of the proof of
Theorem~\ref{thm:energy-entropy} to the entire witnessing $x$--$y$ path.
One subtlety in applying this procedure here is that the inner vertex boundary of each non-excellent component is taken relative to the half-space. In particular, a bottom-layer cell of the component belongs to this boundary precisely when it has a nearest neighbour in the half-space outside the component.
This gives a $*$-path $S=(u_0,\ldots,u_{s-1})$ in $V_{b,m}^{\mathrm b}$ from the cell of $x$ to the cell of $y$, with $s\ge r/(db)$. Each cell appears in $S$ at most five times.
Let $N_{\mathrm g},N_{\mathrm b},N_{\mathrm e}$ count the distinct good,
bad and excellent cells visited by $S$, respectively. The procedure guarantees
\(
 N_{\mathrm g}+N_{\mathrm b}\ge s/5,
 N_{\mathrm e}\le\delta r,
 N_{\mathrm g}-N_{\mathrm e}\le2dN_{\mathrm b}.
\)
Thus, if $\delta\le1/(10db)$, then
\[
 (2d+1)N_{\mathrm b}\ge\frac{s}{5}-\delta r\ge\frac{s}{10}.
\]
Counting the possible paths as in Step~3 of the proof of
Theorem~\ref{thm:energy-entropy}, and using \eqref{eq:bulk-ghost-defects}, gives
\par
\begin{equation}\label{eq:bulk-energy-entropy}
 \PP^{+;\{x,y\},\varnothing}_{\Lambda_m^{\rm b}}(A^{\mathrm b}_{r,\delta})
 \le C\sum_{s\ge r/(db)}3^{(d+1)s}(2\sqrt\eta)^{s/[10(2d+1)]}
 \le Ce^{-cr}.
\end{equation}
Choose $\eta$ small enough for convergence, then $M,a$ as in Step 2,
and finally $0<\delta\le1/(10db)$.
Together with \eqref{eq:truncated} and \eqref{eq:bulk-fresh}, this yields
\[
 \langle\sigma_x;\sigma_y\rangle^+_{\Lambda_m^{\rm b};J,K}
 \le Ce^{-cr}+(1-\vartheta_b)^{\delta r}\le C'e^{-c'r},
\]
uniformly in $m,x,y$. Letting $m\to\infty$ proves
\textbf{(EXP$_{\mathrm{T}}$)} in $R_{\rm III}$.
\end{proof}

\begin{remark}\label{rem:homogeneous-truncated}
The same argument also yields exponential decay of the truncated two-point function under the Ising measure with plus b.c. on \(\mathbb Z^d\), \(d\ge3\), with translation-invariant finite-range ferromagnetic interactions and positive nearest-neighbour coupling constants, at zero field and for every \(\beta>\beta_c\), where \(\beta_c\) is the critical inverse temperature of the given interaction. The required FK geometric estimates, including the local free-boundary connectivity estimate, follow from the finite-range extension of Bodineau's slab-percolation theorem~\cite{Bod05} and the corresponding adaptation of Pisztora's coarse graining~\cite{Pis96}; see also~\cite[Remark~1.4]{Severo24}. The remaining steps apply after adapting the local geometry to the interaction range. This recovers the result of~\cite{DGR20}. 
\end{remark}

\appendix
\section{Surface and bulk good boxes}
\label{sec:goodbox}
We prove surface and bulk good-box estimates by classical coarse graining methods.
Sections~\ref{sec:free-surface-connectivity}--\ref{ac:completion} prove the surface good box estimate of Proposition~\ref{prop:surface-good-box}. Section~\ref{sec:surface-free-arm} proves the uniform arm bound of Proposition~\ref{prop:surface-free-arm}, and Section~\ref{sec:bulk-boxes} proves the bulk good box estimate of Proposition~\ref{prop:bulk-good-box}.

\subsection{Free surface tension}
\label{sec:free-surface-connectivity}

For $v\in\ZZ^{d-1}$ and integers $L,H\ge1$, define the slab box
\[
 B_L^H(v)=(v+\{-L,\ldots,L\}^{d-1})\times\{0,\ldots,H\}.
\]
For $0<\delta<1$, define
\[
 R_{L,\delta}^H=B_L^H(0)\cap\{|x_1|\le \lfloor\delta L\rfloor\},\qquad
 F_{L,\delta}^{\pm,H}=R_{L,\delta}^H\cap\{x_1=\pm \lfloor\delta L\rfloor\}.
\]

\begin{theorem}\label{thm:free-surface-connectivity}
Let $(J,K)\in R_{\rm II}$. There exist an integer $H\ge1$, $\delta\in(0,1)$
and $c>0$ such that, for all sufficiently large integers $L$,
\begin{equation}\label{ac:free-tension}
 \Phi^{\ff}_{R_{L,\delta}^H;J,K}
 \bigl(F_{L,\delta}^{-,H}\nleftrightarrow F_{L,\delta}^{+,H}\bigr)
 \le e^{-cL^{d-2}}.
\end{equation}
\end{theorem}

Choose $H$ by Theorem~\ref{thm:slab-approximation} so that $\Slab_H$ is
ordered at $(tJ,tK)$ for some $0<t<1$. The proof of~\eqref{ac:free-tension}
has two steps. First, we obtain positive wired surface tension in the
horizontal direction $e_1$ by adapting the argument of Lebowitz and
Pfister~\cite{LP81} for the homogeneous Ising model
(see also~\cite[proof of Theorem~A.1]{Severo24}). It suffices
to retain the surface bonds parallel to $e_1$ and integrate along
$(sJ,sK)$ from $s=t$ to $s=1$. Second, we interpolate from wired to free
b.c. and extend the crossing to the end faces by finite energy, following
Bodineau~\cite[Theorem~3.2 and Proposition~3.2]{Bod05}.
For the wall comparison, we use the spin formulation
in~\cite[proof of Proposition~3.1, Step~1]{Bod05}. At each site on the
wall perpendicular to $e_1$, take the field to be $\lambda K_e$, where $e$
is the bond crossing the wall at that site and $\lambda>0$ is common to all
layers. We adapt the strong-field comparison of Fr\"ohlich and
Pfister~\cite[Equations~(2.13) and~(2.21)]{FP87-2} to this half-slab and
use Lee--Yang analyticity as in~\cite[proof of Proposition~3.1,
Step~2, Equation~(3.7)]{Bod05} to obtain equality of the plus and free wall
magnetizations at each height for every $\lambda>0$.
Interpolation and finite energy then give~\eqref{ac:free-tension}.
We omit the details of the adaptation.

\subsection{The first-scale boxes}
\label{ac:small-boxes}

Fix $(J,K)\in R_{\rm II}$. By continuity of $J_c$, choose $\mu>0$ with
$(J-3\mu,K-3\mu)\in R_{\rm II}$ and set $j=J-2\mu$, $k=K-2\mu$.
Consider the multigraph $\LL^3$ with vertex set $\LL$ and edge set $E(\LL)\times\{\mathsf A,\mathsf B,\mathsf C\}$, i.e. each edge now has three copies. Write $\mathbf J=(J_e^i)_{e,i}$ for the coupling constants given by
\[
 (J_e^{\mathsf A},J_e^{\mathsf B},J_e^{\mathsf C})=
 \begin{cases}
 (j,\mu,\mu),&e\in E(\Sigma),\\
 (k,\mu,\mu),&e\notin E(\Sigma).
 \end{cases}
\]
For finite $V\subseteq\LL$ and a partition $\pi$ of $V$, define
$\boldsymbol\Phi^\pi_{V;\mathbf J}$ by~\eqref{eq:FK-definition}
on the multigraph with vertex set $V$, edge set
$E(V)\times\{\mathsf A,\mathsf B,\mathsf C\}$ and coupling constants given by $\mathbf J$. 
Write $\omega_e^i$ for the state of $(e,i)\in E(V)\times\{\mathsf A,\mathsf B,\mathsf C\}$. If the triple
$(\omega^{\mathsf A},\omega^{\mathsf B},\omega^{\mathsf C})$ has
joint law $\boldsymbol\Phi^\pi_{V;\mathbf J}$, its edgewise union
$\omega_e=\max_i\omega_e^i$ has the FK--Ising law $\Phi^\pi_{V;J,K}$ on
$(V,E(V))$ with the same partition. 

\begin{proposition}\label{ac:carrier}
There are integers $H\ge1$ and $R\ge3$ such that, for each $p_0\in(0,1)$,
one can choose arbitrarily large even $\ell>H$ and local indicator functions
\[
 W_z:\{0,1\}^{E(S_z)\times\{\mathsf A,\mathsf B\}}
       \longrightarrow\{0,1\},\qquad
 S_z=B_{R\ell}^H(\ell z),\quad z\in\ZZ^{d-1}.
\]
We call $S_z$ the \emph{test box} at $z$.
At each $z$ with $W_z=1$ there is a graph
$\mathcal K_z\subseteq S_z$, determined by the $\mathsf A$- and $\mathsf B$-edge
states in $S_z$, with the following properties:
\begin{enumerate}[label=\textup{(\alph*)}]
 \item $\mathcal K_z$ is connected and open in
 $\omega^{\mathsf A}\vee\omega^{\mathsf B}$, and meets the central cell
 \begin{equation}\label{def:d}
     D_z=\bigl(\ell z+\{-\ell/2+1,\ldots,\ell/2\}^{d-1}\bigr)\times\{0,\ldots,H\}.
 \end{equation}
 \item If $|z-z'|_1=1$ and $W_z=W_{z'}=1$, then
 $\mathcal K_z\cap\mathcal K_{z'}\ne\varnothing$.
 \item For every $z$, every vertex partition $\pi$ of $S_z$ and every subset $E\subseteq E(S_z)\times\{\mathsf A,\mathsf B,\mathsf C\}$,
 \begin{equation}\label{ac:one-small-box}
  \boldsymbol\Phi_{S_z;\mathbf J}^{\pi}\bigl(W_z=0\mid
       \omega_e^i=1\text{ for all }(e,i)\in E\bigr)
       \le p_0.
 \end{equation}
\end{enumerate}
\end{proposition}

\begin{proof}
We first prove \textup{(c)} for $E=\varnothing$, and discuss the case of general $E$ at the end of the proof. For a box $V\subseteq S_z$, condition under
$\boldsymbol\Phi_{S_z;\mathbf J}^{\pi}$ on all edges except the
$\mathsf A$-copies of $E(V)$. The conditional law dominates $\Phi_{V;j,k}^{\ff}$.
Paths in $V$ do not use the identifications prescribed by the boundary partition.
Given $\omega^{\mathsf A}$, each
unread $\mathsf B$-edge has conditional opening probability at least
$\tanh\mu$ by~\eqref{eq:FK-finite-energy}.

\proofcase{Case $d\ge4$.}
Take $H$ from Theorem~\ref{thm:free-surface-connectivity} at
$(j-\mu,k-\mu)$. Severo's density and sprinkling argument~\cite[Lemma~2.1, Proposition~2.2 and Lemma~2.5]{Severo24}, applied from $(j-\mu,k-\mu)$ to $(j,k)$, gives
$R\ge3$, $A\ge1$ and even scales $\ell\to\infty$ such that, with $s=\lceil A(\log\ell)^{1/(d-2)}\rceil$,
\begin{equation}\label{eq:slab-dense-component}
 \Phi^{\ff}_{B_{(R-1)\ell}^H(\ell u);j,k}\!\left(
     \text{an open component meets every box }
     B_s^H(x)\subseteq B_\ell^H(\ell u)
 \right)\ge 1-o(1).
\end{equation}
Whenever such an $\mathsf A$-component exists, select one by a fixed order
in $B_{(R-1)\ell}^H(\ell u)$.

Put $W_z=1$ precisely when both of the following hold.
First, the $\mathsf A$-component just described exists at $z$ and at each of its $2(d-1)$
neighbours. Second, for every $z'\sim z$, a $\mathsf B$-open path in
$B_\ell^H(\ell z)\cap B_\ell^H(\ell z')$ joins the two selected components.
Let $\mathcal K_z$ be the $(\omega^{\mathsf A}\vee\omega^{\mathsf B})$-open
component in $S_z$ containing the selected $\mathsf A$-component at $z$. Since $s<\ell/2$, the box $B_s^H(\ell z)$ lies in $D_z$, giving \textup{(a)}. If $z'\sim z$ and $W_z=W_{z'}=1$, the two graphs share a selected component, giving \textup{(b)}.

For $u=z$ or $u\sim z$, $B_{(R-1)\ell}^H(\ell u)\subseteq S_z$.
Since the event in~\eqref{eq:slab-dense-component} is increasing, the same lower bound holds for the $\mathsf A$-edges in this box, uniformly in $\pi$. For each $z'\sim z$, the overlap
contains at least $c(\ell/s)^{d-1}$ disjoint boxes $B_s^H(x)$. Given
$\omega^{\mathsf A}$ with both selections present, fix in each box a
coordinate path joining them, of length at most $2(d-1)s+H$. The conditional probability that none is $\mathsf B$-open is at most
$\exp\{-c(\ell/s)^{d-1}(\tanh\mu)^{2(d-1)s+H}\}=o(1)$, since $s=o(\log\ell)$.
A union bound over the $2d-1$ sites and $2(d-1)$ connections to neighbours gives (c) for $E=\varnothing$.

\proofcase{Case $d=3$.}
Fix $R=4$ and take $H$ from Theorem~\ref{thm:free-surface-connectivity}
at $(j,k)$. Apply the seed construction and the
steering rule as in~\cite[Proposition~3.4 and the proof of Theorem~4.1]{Bod05}. The seed uses interval times $\{0,\ldots,H\}$.
For each integer $r\ge2$ and $\eta>0$
this gives arbitrarily large even $n$ such that, with $\ell=8rn$, 
\begin{equation}\label{eq:stripestimate}
     \Phi^{\ff}_{\{-n,\textup{...},4\ell+n\}\times \{0,\textup{...},n\}\times\{0,\textup{...},H\};j,k}
 \bigl(\{0\}\hspace{-0.1cm}\times\hspace{-0.1cm} \{0,\textup{...},n\}\hspace{-0.1cm}\times\hspace{-0.1cm}\{0,\textup{...},H\} \nleftrightarrow \{4\ell\}\hspace{-0.1cm}\times\hspace{-0.1cm} \{0,\textup{...},n\}\hspace{-0.1cm}\times\hspace{-0.1cm}\{0,\textup{...},H\}\bigr)
 \le \eta.
\end{equation}
Indeed, this uses only $O_r(1)$ steps of seed stacking.

At even sites $z$ (those with
$z_1+z_2$ even), place $r$ disjoint horizontal strips of length $4\ell$
and width $n$ across $\ell z+\{-2\ell,\ldots,2\ell\}\times\{-\ell/4,\ldots,\ell/4\}$.
At odd sites use the same arrangement with the strips running in the $x_2$-direction.
Select a longitudinal $\mathsf A$-crossing in each strip that
has one, by a fixed order in that strip. 
By~\eqref{eq:stripestimate} and a union bound, all strips at $z$
and at its four neighbours have an $\mathsf A$-crossing with probability at least $1-5r\eta$.
Put $W_z=1$ precisely when all these $\mathsf A$-crossings exist and lie in one
$(\omega^{\mathsf A}\vee\omega^{\mathsf B})$-open component of $S_z$.
Take this component as $\mathcal K_z$. It meets the central cell and
intersects $\mathcal K_{z'}$ whenever $z'\sim z$ and $W_{z'}=1$. 

Fix $\omega^{\mathsf A}$ with all $5r$ crossings at $z$ and its neighbours present. 
For $W_z=1$ it suffices that, after sprinkling the $\mathsf B$-edges, (1) any two
distinct crossings at $z$ are joined through a common crossing at one fixed neighbour, and (2) for
every neighbour $z'\sim z$, each crossing at $z'$ is joined to a crossing at $z$. Condition (1) connects the crossings at $z$, and
(2) attaches every other crossing to them. The projections of a crossing at $z$ and a crossing at a
neighbour intersect. Opening at most $H$ vertical $\mathsf B$-edges above
an intersection point joins them.
A union bound gives
\[
 \boldsymbol\Phi_{S_z;\mathbf J}^{\pi}(W_z=0)
 \le 5r\eta+r(r-1)/2\bigl(1-(\tanh\mu)^{2H}\bigr)^r+4r\bigl(1-(\tanh\mu)^{H}\bigr)^r.
\]
Choose $r$, then $\eta$, to make this at most $p_0$.

With $E$ fixed open, the $\mathsf A$-layer in $V$ still dominates $\Phi_{V;j,k}^{\ff}$ by FKG. Each unread $\mathsf B$-edge has conditional opening probability at least $\tanh\mu$, so \eqref{ac:one-small-box} holds.
\end{proof}

\subsection{Assembling the good boxes}
\label{ac:completion}

\begin{proof}[Proof of Proposition~\ref{prop:surface-good-box}]
Take $H,R$ from Proposition~\ref{ac:carrier}. Set $a=n\ell$, where the even scale $\ell>H$ and $n\in16\mathbb N$ will be chosen below, and fix $m$ with $2m/a$ odd. Each bond $e\in E^+(\Lambda_m)$ has three copies $(e,i)$. Under $\boldsymbol\Phi^+_{\Lambda_m;\mathbf J}$, the edgewise union $\omega$ on $E^+(\Lambda_m)$ has law $\Phi^+_{\Lambda_m;J,K}$. To evaluate $W_z$ on test boxes crossing the boundary, extend each layer by declaring all bonds disjoint from $\Lambda_m$ open.

\emph{Step 1. Defining $I_v$.} We first define $I_v$ from $\omega$. Recall $r_a=\lfloor a/64\rfloor$. For $v\in V_{a,m}$, let $T_v$ consist of those $x\in B^H_{a/4}(v)$ with an $\omega$-open arm in $\Lambda_m$ reaching sup-distance $r_a$ from $x$. Set $I_v=1$ precisely when (1) $T_v\ne\varnothing$, (2) one $\leftrightarrow^{\mathbf g}$-cluster $C_v$ of $\widetilde{U_{a,v}}$ contains $T_v$ and all $T_w$ for $w\sim v$, and (3) $C_v$ meets $\mathbf g_{\Lambda_m}$ if $v\in\partial V_{a,m}$.

For adjacent $u,v$ with $I_u=I_v=1$, $\varnothing\ne T_v\subseteq C_u\cap C_v\cap\Lambda_m$, proving \textup{(ii)}. An arm from $v$ puts $v$ in $T_v$, giving \textup{(iii)}. Finally \textup{(iv)} holds by condition (3) in the definition of $I_v$.

\emph{Step 2. Constructing the good event $E_v$ from $W_z$.} The $\mathsf A$- and $\mathsf B$-layers determine all $W_z$ and, at the good sites ($W_z=1$), the graphs $\mathcal K_z$. For $v\in V_{a,m}$ put $Q_v=v/\ell+\{-2n,\ldots,2n\}^{d-1}$. The variables $(W_z)_{z\in Q_v}$ determine the event
\[
 E_v=\{\text{every bad $*$-component in $Q_v$ has sup-diameter less than $n/16$}\}.
\]
Define $Q_v'=v/\ell+\{-7n/4,\ldots,7n/4\}^{d-1}$. On $E_v$ all good paths from $Q_v'$ to $\partial Q_v$ lie in one component $\mathcal D_v\subseteq Q_v$. By Proposition~\ref{ac:carrier}(b), the vertices in $(\bigcup_{z\in\mathcal D_v}\mathcal K_z)\cap \Lambda_m$ belong to one $\leftrightarrow^{\mathbf g}$-cluster $\mathcal H_v$ of $\omega^{\mathsf A}\vee\omega^{\mathsf B}$ in $\widetilde{U_{a,v}}$.

\textbf{Claim.} Let $v\in V_{a,m}$. On $E_v$, if $T_v$ and every $T_w$ with $w\sim v$ lie in the $\leftrightarrow^{\mathbf g}$-cluster of $\omega$ in $\widetilde{U_{a,v}}$ containing $\mathcal H_v$, then $I_v=1$.

\textbf{Proof of Claim.} On $E_v$, $\mathcal D_v$ reaches all $2(d-1)$ faces of $Q_v$ and contains a site $z_v$ with $|z_v-v/\ell|_\infty\le n/16$.
By~\eqref{def:d}, $D_{z_v}\subseteq B^H_{a/4}(v)$ since $a/16+\ell/2\le a/4$. By Proposition~\ref{ac:carrier}(a), choose $x\in\mathcal K_{z_v}\cap D_{z_v}$. A path in $\bigcup_{z\in\mathcal D_v}\mathcal K_z$ from $x$ to a face cell reaches sup-distance $r_a$ from $x$ before leaving $\Lambda_m$. Hence $x\in T_v$, proving (1). The hypothesis of the claim gives (2). If $v\in\partial V_{a,m}$, choose $z\in\mathcal D_v$ on an outward face of $Q_v$. By Proposition~\ref{ac:carrier}(a), $\bigcup_{u\in\mathcal D_v}\mathcal K_u$ meets $D_z\subseteq\LL\setminus\Lambda_m$. This proves (3).

\emph{Step 3. Bounding the probability of $E_v^c$.} From any set $S\subseteq Q_v$ we can select at least $|S|/(2R+2)^{d-1}$ sites with disjoint test boxes, all contained in $B_{3a}^H(v)$. Applying Proposition~\ref{ac:carrier}(c) gives
\begin{equation}\label{eq:a3-prescribed-bad-sites}
 \boldsymbol\Phi^+_{\Lambda_m;\mathbf J}\!\left(
 W_z=0\text{ for all }z\in S
 \,\middle|\, \bigl(\omega_e^i\bigr)_{e\cap(\Lambda_m\setminus U_{a,v})\ne\varnothing,\,i\in\{\mathsf A,\mathsf B,\mathsf C\}}
 \right)\le p_0^{|S|/(2R+2)^{d-1}}.
\end{equation}
On $E_v^c$ there is a bad $*$-path of $n/16$ distinct sites. Summing~\eqref{eq:a3-prescribed-bad-sites} over such paths gives
\begin{equation}\label{eq:a3-bad-paths}
 \boldsymbol\Phi^+_{\Lambda_m;\mathbf J}\!\left(
 E_v^c\,\middle|\, \bigl(\omega_e^i\bigr)_{e\cap(\Lambda_m\setminus U_{a,v})\ne\varnothing,\,i\in\{\mathsf A,\mathsf B,\mathsf C\}}
 \right)\le (4n+1)^{d-1}
 \bigl(3^{d-1}p_0^{1/(2R+2)^{d-1}}\bigr)^{n/16}
 \le Ce^{-cn}.
\end{equation}
Choose $p_0$ so that $3^{d-1}p_0^{1/(2R+2)^{d-1}}\le 1/2$.
Then $C,c$ in~\eqref{eq:a3-bad-paths} depend only on $d$. 

\emph{Step 4. Attaching long arms on $E_v$.} Use the partition into surface boxes $B_{\ell,\ell z}$ and bulk boxes $B_{\ell,\ell z,h}$ preceding Lemma~\ref{lem:fresh}, with doubled bulk cubes defined in~\eqref{def:double}.
Fix $w\in V_{a,m}$ and $x\in B^H_{a/4}(w)$. If $x\in T_w$, follow an $\omega$-open path in $\Lambda_m$ from $x$ until it reaches sup-distance $r_a$. 
For $v=w$ or $v\sim w$, each visited surface box $B_{\ell,\ell z}$ satisfies $|\ell z-v|_\infty\le a+a/4+r_a+\ell/2\le7a/4$, so $z\in Q_v'$. Since $x_d\le H$ and $x$ is at least $a/4-1$ from $\partial_\LL\Lambda_m$, all visited boxes and the corresponding doubled bulk boxes lie in $U_{a,v}$ once $r_a+10\ell<a/4-1$. On $E_v$, we can then follow the proof of Theorem~\ref{thm:energy-entropy}. Using~\eqref{eq:a3-prescribed-bad-sites} and~\eqref{eq:wired-bulk-crossing} gives, for some $\varepsilon>0$,
\[
 \boldsymbol\Phi^+_{\Lambda_m;\mathbf J}\!\left(
 \begin{gathered}
 E_v; \text{some open path from }x\text{ to sup-distance }r_a\\
 \text{ visits}\le \varepsilon r_a/\ell\text{ distinct boxes }(B_{\ell,\ell z})_{z\in\mathcal D_v} 
 \end{gathered}
  \middle| \bigl(\omega_e^i\bigr)_{e\cap(\Lambda_m\setminus U_{a,v})\ne\varnothing,\,i\in\{\mathsf A,\mathsf B,\mathsf C\}}
 \right)\le Ce^{-cr_a/\ell}.
\]
Here we decrease $p_0$ if necessary in~\eqref{eq:a3-prescribed-bad-sites} to control the surface contribution, then choose a scale $\ell$ from Proposition~\ref{ac:carrier} large enough for the bulk crossing estimate~\eqref{eq:wired-bulk-crossing}.

Condition on $\omega^{\mathsf A},\omega^{\mathsf B}$, reveal $\omega^{\mathsf C}$ box by box by exploring the open cluster of $x$. This gives
\begin{multline}\label{eq:multiline}
 \boldsymbol\Phi^+_{\Lambda_m;\mathbf J}\!\left(
 E_v,\ x\in T_w,\ x\nleftrightarrow^{\mathbf g}\mathcal H_v\text{ in }\widetilde{U_{a,v}}
 \,\middle|\, \bigl(\omega_e^i\bigr)_{e\cap(\Lambda_m\setminus U_{a,v})\ne\varnothing,\,i\in\{\mathsf A,\mathsf B,\mathsf C\}}
 \right)\\
 \le Ce^{-cr_a/\ell}
   +\Bigl[1-(\tanh\mu)^{(d+8.5)\ell}\Bigr]^{\varepsilon r_a/\ell}.
\end{multline}
Since $\ell$ is fixed, combining~\eqref{eq:a3-bad-paths} with the sum of~\eqref{eq:multiline} over the $O(a^{d-1})$ candidate vertices $x$ yields
\begin{equation}\label{eq:tired}
     \boldsymbol\Phi^+_{\Lambda_m;\mathbf J}
 \left(I_v=0\,\middle|\,
 \bigl(\omega_e^i\bigr)_{e\cap(\Lambda_m\setminus U_{a,v})\ne\varnothing,\,i\in\{\mathsf A,\mathsf B,\mathsf C\}}
 \right)
 \le Ce^{-ca}.
\end{equation}
From any $A\subseteq V_{a,m}$ select at least $|A|/9^{d-1}$ sites with disjoint local edge sets $E(\widetilde{U_{a,v}})$. Iterating~\eqref{eq:tired} over these sites proves \textup{(i)} for $n\in16\mathbb N$ large enough that $(Ce^{-ca})^{1/9^{d-1}}\le p$.
\end{proof}

\subsection[A uniform arm bound]{A uniform arm bound}
\label{sec:surface-free-arm}

\begin{proof}[Proof of Proposition~\ref{prop:surface-free-arm}]
Let $p_0>0$ be chosen below. Take $H,R$, the indicators $W_z$ and a scale $\ell$ for $p_0$ from Proposition~\ref{ac:carrier}.
Set $N=\lfloor 3r_a/(2\ell)\rfloor$. Consider the square of indices $z=i e_1+j e_2$
with $i,j\in\{-N,\ldots,N\}$. Its boundary consists of the sites with $\max(|i|,|j|)=N$.
Recall that we call $z$ good if $W_z=1$.
For large $a$, all test boxes $S_z=B_{R\ell}^H(\ell z)$ with $z$ in the square lie in $\Lambda_{2r_a}$. Proposition~\ref{ac:carrier}(c) and a path count give
\[
 \boldsymbol\Phi^{\ff}_{\Lambda_{2r_a};\mathbf J}
 \bigl(\text{no good path in the square joins $0$ to its boundary}\bigr)
 \mathrel{\le} p_0+C\sum_{k\ge1} k^2 8^k p_0^{k/(2R+2)^{d-1}}.
\]

Choose $p_0$ so that the displayed bound is at most $1/2$, and fix a corresponding $\ell$. Along such a good path, consecutive graphs $\mathcal K_z$ intersect, so their union contains an $(\omega^{\mathsf A}\vee\omega^{\mathsf B})$-open path from $D_0$ to a boundary cell $D_z$. Its endpoint in $D_z$ has sup-norm at least $\ell N-\ell/2>r_a$ for all sufficiently large $a$. With $\ell$ fixed, the conditional probability of joining $0$ to this path by $\mathsf C$-edges in $D_0$ is bounded below by a positive constant independent of $a$. This proves~\eqref{eq:probe-local-free}.
\end{proof}

\subsection{Good bulk boxes}
\label{sec:bulk-boxes}

\begin{proof}[Proof of Proposition~\ref{prop:bulk-good-box}]

Define $I_v,C_v$ as in Step~1 of Section~\ref{ac:completion} using
$Q_{a/4}(w)$, $V_{a,m}^{\mathrm b}$ and $\widetilde{U_{a,v}^{\mathrm b}}$ instead of $B_{a/4}^H(w)$, $V_{a,m}$ and $\widetilde{U_{a,v}}$, respectively,
taking $C_v$ to be an open cluster and requiring $C_v$ to meet $\mathbf g_{\Lambda_m^{\rm b}}$ at boundary indices. The argument of Step~1 gives \textup{(ii)}--\textup{(iv)}.

Fix $v\in V_{a,m}^{\mathrm b}$. It suffices to show that
\begin{equation}\label{eq:finalone}
     \Phi^+_{\Lambda_m^{\rm b};J,K}\!\left(I_v=0\,\middle|\, \bigl(\omega_e\bigr)_{e\in E^+(\Lambda_m^{\rm b})\setminus E(\widetilde{U_{a,v}^{\mathrm b}})}\right) \le Ce^{-ca}.
\end{equation}
Iterating~\eqref{eq:finalone} over at least $|A|/7^d$ sites of $A$ with disjoint local edge sets gives~\eqref{eq:bulk-good-prescribed}.

Conditioning also on the edges from $U_{a,v}^{\mathrm b}$ to $\mathbf g_{\Lambda_m^{\rm b}}$ leaves the internal edges with law $\Phi^\xi_{U_{a,v}^{\mathrm b};K}$ for some b.c. $\xi$.
By Pisztora's estimates~\cite[Theorem~3.1, Equations~(3.6)--(3.7), with enlargement factor one]{Pis96}
and Bodineau's slab theorem~\cite[Theorem~2.1]{Bod05}, with probability at least $1-Ce^{-ca}$ uniformly in $\xi$, (1) an open path in $Q_{a/4}(v)$ joins its two faces perpendicular to $e_1$, and (2) one ordinary open cluster $D$ in $U_{a,v}^{\mathrm b}$ contains every open path there of sup-diameter at least $r_a$. Denote this event by $E_v$. On $E_v$, $T_v\ne\varnothing$ and $D$ contains $T_v$ and every $T_w$ with $w\sim v$.

At a boundary index choose a face $F$ of $U_{a,v}^{\mathrm b}$ on a side or the top of $\Lambda_m^{\rm b}$. Let $F'$ be the opposite face and $\widetilde F=F+\mathbf n$, where $\mathbf n$ is the outward unit vector normal to $F$. The same crossing estimate gives
\[
 \begin{aligned}
 &\Phi^+_{\Lambda_m^{\rm b};J,K}\!\left(
     \exists\,x\in F:\ F'\longleftrightarrow x\text{ in }U_{a,v}^{\mathrm b},\
     \omega_{\{x,x+\mathbf n\}}=1 \,\middle|\, \bigl(\omega_e\bigr)_{e\in E^+(\Lambda_m^{\rm b})\setminus E(\widetilde{U_{a,v}^{\mathrm b}})}\right)\\
 &\qquad\ge \Phi^\ff_{U_{a,v}^{\mathrm b}\cup\widetilde F;K}
       (F'\longleftrightarrow\widetilde F)\ge 1-Ce^{-ca}.
 \end{aligned}
\]
Before taking $\{x,x+\mathbf n\}$, the path crosses $U_{a,v}^{\mathrm b}$, so on $E_v$ it joins $D$ to $\mathbf g_{\Lambda_m^{\rm b}}$. The cluster of $\widetilde{U_{a,v}^{\mathrm b}}$ containing $D$ then satisfies the conditions defining $C_v$. This proves~\eqref{eq:finalone} and completes the proof.
\end{proof}

\end{document}